\documentclass[11pt,letterpaper]{article}

\usepackage[T1]{fontenc}
\usepackage[margin=1in]{geometry}
\usepackage{newtxtext}
\usepackage{mathtools,amsthm}
\usepackage{newtxmath,bm}
\usepackage{microtype}
\usepackage{graphicx,caption}
\usepackage{array,booktabs}
\usepackage{algorithm,algpseudocode}
\usepackage{csquotes}
\usepackage{natbib}
\usepackage[hidelinks]{hyperref}

\graphicspath{{figures/}}
\bibpunct[, ]{(}{)}{,}{a}{}{,}

\allowdisplaybreaks[2]
\DeclareMathOperator{\sgn}{sgn}

\newtheorem{theorem}{Theorem}
\newtheorem{proposition}{Proposition}
\newtheorem{lemma}{Lemma}
\newtheorem{corollary}{Corollary}
\theoremstyle{definition}
\newtheorem{assumption}{Assumption}
\newtheorem{definition}{Definition}
\newtheorem{example}{Example}

\hypersetup{
  pdftitle={The Value of First-Order Moment Information in Wasserstein Distributionally Robust Optimization},
  pdfauthor={Tianxiao Wang, Caihua Chen, Yinyu Ye},
  pdfkeywords={Distributionally robust optimization, moment information, Wasserstein distance, infimal convolution}
}

\title{The Value of First-Order Moment Information in\\[3pt]
    Wasserstein Distributionally Robust Optimization}
\author{Tianxiao Wang\textsuperscript{1}\qquad
    Caihua Chen\textsuperscript{1,}\footnotemark\qquad
    Yinyu Ye\textsuperscript{2}}
\date{}

\makeatletter
\renewcommand{\maketitle}{%
  \begingroup
  \renewcommand{\thefootnote}{\fnsymbol{footnote}}%
  \begin{center}
    {\LARGE\bfseries \@title\par}
    \vspace{1.15em}
    {\large \@author\par}
    \vspace{0.55em}
    {\small
      \textsuperscript{1}School of Management and Engineering, Nanjing University,
      Nanjing, 210093, Jiangsu, China\\[2pt]
      \textsuperscript{2}Institute for Computational and Mathematical Engineering (ICME),
      Stanford University, Stanford, California 94305\par}
  \end{center}%
  \footnotetext{Corresponding author\par
    \raggedright\setlength{\parindent}{1.8em}%
    \textit{Email addresses:}
    \href{mailto:txwang.opt@outlook.com}{\texttt{txwang.opt@outlook.com}} (Tianxiao Wang),
    \href{mailto:chchen@nju.edu.cn}{\texttt{chchen@nju.edu.cn}} (Caihua Chen),
    \href{mailto:yinyu-ye@stanford.edu}{\texttt{yinyu-ye@stanford.edu}} (Yinyu Ye)}%
  \endgroup
  \setcounter{footnote}{0}%
}
\makeatother

\begin{document}
\maketitle

\begin{abstract}
\noindent We study composite distributionally robust optimization over a Wasserstein ball intersected with first-order moment constraints under Gaussian-family and empirical nominal models. We establish out-of-sample optimality-gap bounds of order \(N^{-1/2}\) in probability for the Gaussian model and, up to logarithmic factors, with high probability for the empirical model. To analyze the effect of moment information, we derive two infimal-convolution representations that link the composite robust objective to these out-of-sample optimality-gap bounds. In the Gaussian model, the inner problem for convex Lipschitz losses admits an exact mean-shift convolution reformulation, identifying worst-case distributions and mean shifts. In the empirical model, robust regularization balances the moment penalty on a linear component against residual Wasserstein regularization. Through this link, the Moment-Gradient Efficiency index characterizes when moment constraints strictly tighten Wasserstein optimality-gap bounds in the Gaussian and empirical 1-Wasserstein models. For the latter, moment constraints preserve the recession-slope structure, enabling an Anderson-accelerated Recession-Geometry Primal-Dual Splitting (RG-PDS) method with saddle-point convergence and an \(O(1/K)\) ergodic gap rate. Experiments show that moment constraints can reduce portfolio tail risk, lower logistic loss, and tighten risk bounds over Wasserstein DRO, while RG-PDS attains the lowest mean solution time and an approximately 2.8-fold acceleration speedup at the largest sample size.

\end{abstract}

\section{Introduction}\label{sec:Intro}
Stochastic programming provides a standard framework for choosing a decision \ensuremath{x\in\mathcal X\subseteq\mathbb R^m} before observing a random vector \ensuremath{\xi\in\mathbb R^d}.  Given its distribution \ensuremath{\mathbb P_0}, the decision maker minimizes the expected loss \ensuremath{V_0(x):=\mathbb E_{\mathbb P_0}[f(x,\xi)]} \citep{dantzig1955linear,shapiro2021lectures}. However, in data-driven settings, $\mathbb{P}_{0}$ is typically unknown and only $N$ observations are available. Sample average approximation (SAA) replaces $\mathbb{P}_{0}$ with their empirical distribution $\mathbb{P}_N$ \citep{kleywegt2002sample,kim2014guide}. Although SAA is computationally attractive and asymptotically consistent, its solutions can exhibit poor out-of-sample performance, particularly with limited samples, leading to the \enquote{optimizer's curse}  \citep{smith2006optimizer}.

Distributionally robust optimization (DRO) seeks to mitigate the curse  by evaluating decisions under the worst case over a data-driven ambiguity set of distributions consistent with the available information rather than under \ensuremath{\mathbb{P}_N} alone. Two classes of ambiguity sets are particularly relevant here. The first is moment-based DRO, which restricts  distributional summaries, such as means and second moments, to remain close to their empirical counterparts \citep{delage2010distributionally,xu2018distributionally}. These moment restrictions are statistically interpretable, but low-order moments alone do not fully characterize the underlying distribution, potentially leaving the ambiguity set overly broad \citep{noyan2022distributionally}. Moreover, incorporating covariance information often leads to semidefinite reformulations that are computationally demanding in high dimensions \citep{cheramin2022computationally}. The second is Wasserstein DRO (WDRO), which measures distributional deviations through optimal transport and defines the ambiguity set as a Wasserstein  neighborhood of a nominal distribution \citep{mohajerin2018data,gao2023distributionally}. Under suitable assumptions, \citet{mohajerin2018data} use measure concentration to construct Wasserstein balls that contain the true distribution with high probability, while \citet{gao2023finite} and \citet{wu2026generalization} establish non-asymptotic finite-sample generalization guarantees for general losses and projection-structured risk models, respectively. \citet{gao2024wasserstein} establish a general connection between WDRO and variation regularization, encompassing Lipschitz and gradient regularization. Nevertheless, a standard Wasserstein ball controls mean shifts only indirectly through transportation cost, and it may therefore contain distributions whose means depart from reliable prior or empirical first-order information.

To capture transportation-based uncertainty and additional moment information without imposing covariance constraints, we intersect a Wasserstein ball with first-order moment constraints.
In finance, \citet{bernard2024robust} combine information on expected return and volatility with a Wasserstein constraint on the portfolio loss distribution. Composite ambiguity sets also arise in production--transportation planning \citep{cheramin2022computationally} and resource allocation \citep{luo2023wasserstein}.
Furthermore, several studies have established theoretical results in specific settings.
\citet{bernard2024robust} derive sharp bounds on distortion risk measures and characterize the corresponding extremal distributions. \citet{gao2017dependence} derive tractable reformulations for Wasserstein balls with second-moment constraints. \citet{li2022tikhonov} derive an equivalent Tikhonov-regularized formulation for linear least squares under martingale constraints and quadratic transport costs, while \citet{bartl2021sensitivity} characterize local zero-radius sensitivity under expectation equalities.
However, it remains unclear what finite-sample guarantees can be established for the general composite WDRO model and how first-order moment constraints affect its out-of-sample performance.

Another important part is the computational tractability of the composite model. Under suitable assumptions, WDRO admits finite-dimensional convex reformulations that can be solved by solvers directly \citep{mohajerin2018data}. However, these reformulations may introduce auxiliary variables and constraints, making large-scale problems computationally demanding.
Hence several studies exploit the structure of the WDRO model to develop specialized algorithms. \citet{liu2017primal} apply a primal--dual hybrid gradient method to a bilinear saddle-point reformulation of discretized WDRO. For Wasserstein robust logistic regression, \citet{li2019linearized} exploit its nonsmooth structure to develop an efficient first-order algorithm.
A natural question is then whether adding first-order moment constraints preserves the computational structure of WDRO and admits efficient first-order algorithms.

To address these questions, we study composite DRO in two settings. In the Gaussian model, the true, nominal, and candidate distributions are restricted to the Gaussian family. In the empirical model, we use the empirical distribution as the nominal distribution. Our main contributions are summarized below.

\begin{enumerate}
    \item We establish finite-sample bounds on the out-of-sample optimality gap for both models. In the Gaussian setting, the optimality gap is of order \(N^{-1/2}\) in probability. In the empirical setting, we obtain a high-probability bound of the same order up to logarithmic factors. We further construct a two-point example to show that the rate is tight in the Gaussian case and tight up to logarithmic factors in the empirical case.

    \item We derive two infimal-convolution representations that link the composite robust objective to the out-of-sample optimality-gap bounds and characterize how moment information affects worst-case distributions and these bounds.
    In the Gaussian model, the inner problem for convex Lipschitz losses admits an exact reformulation expressed through a mean-shift infimal convolution.
    In the empirical model, by contrast, the convolution decomposes robust regularization into a trade-off between the moment penalty on a linear component of the loss and Wasserstein regularization of the residual. Building on the Gaussian reformulation, we characterize a worst-case distribution and determine how moment constraints govern the magnitude and direction of its mean shift.
    Through this link, we introduce the Moment-Gradient Efficiency (MGE) index. For the Gaussian \ensuremath{2}-Wasserstein model and the empirical \(1\)-Wasserstein model, MGE characterizes when moment constraints strictly tighten the WDRO optimality-gap bound. Moreover, MGE can be computed, often in closed form, for a wide range of loss functions in machine learning, portfolio optimization, and inventory management.

    \item For the empirical \ensuremath{1}-Wasserstein model with finitely many recession slopes, we show that moment constraints preserve a saddle-point structure similar to WDRO, with a fixed number of norm constraints shared across all samples. Based on this structure, we develop Anderson-accelerated Recession-Geometry Primal-Dual Splitting (RG-PDS), prove convergence of the accepted iterates to a saddle point, and establish an \(\mathcal O(1/K)\) ergodic restricted primal--dual gap.

    \item We evaluate the out-of-sample performance of the composite models in portfolio selection and binary classification. Compared with standard WDRO, incorporating moment information can reduce average portfolio tail risk and yield both lower mean logistic loss and tighter risk bounds in binary classification.
    We further assess the computational efficiency and scalability of RG-PDS using binary classification problems of increasing sample sizes. RG-PDS achieves the lowest mean solution time among all five methods across six tested configurations. At the largest sample size, Anderson acceleration yields an approximately 2.8-fold speedup over the base method.
\end{enumerate}

\subsection{Notation and Organization}
The following general notation is used throughout the paper. For a positive integer \(n\), write \([n]:=\{1,\ldots,n\}\). We use \ensuremath{\mathbb R_+=[0,\infty)}. The ground norm appearing in the Wasserstein distance and its dual are denoted by \(\|\cdot\|\) and \(\|\cdot\|_*\), respectively. For any finite \ensuremath{p\ge1}, let \(\mathcal P_p(\Xi)\) denote the set of Borel probability measures on \(\Xi=\mathbb R^d\) with finite \(p\)-th moment. The vector \(e_j\) denotes the \(j\)-th standard basis vector of \ensuremath{\mathbb R^d} for \ensuremath{j\in[d]}. When needed, \(\|\cdot\|_q\) denotes the \(\ell_q\) norm for \(q\in[1,\infty]\). For a matrix \(A\), \(\|A\|\) and \ensuremath{\|A\|_{\rm F}} denote its spectral and Frobenius norms, respectively. If \(A\) is symmetric, \(\lambda_{\min}(A)\) and \ensuremath{\lambda_{\max}(A)} denote its smallest and largest eigenvalues, respectively. The induced operator norm is written \(\|A\|_{q\to s}:=\sup_{\|u\|_q\le1}\|Au\|_{s}\), where \ensuremath{q,s\in[1,\infty]}. For a symmetric positive semidefinite matrix \(A\), set \(\|z\|_A:=\sqrt{z^\top A z}\). This seminorm is a norm when \ensuremath{A\succ0}. The Dirac measure at a point \(z\) is denoted by \(\delta_z\). Given a data set \(\{\hat\xi_i\}_{i=1}^N\) with each \(\hat\xi_i\in\mathbb R^d\), the empirical distribution is \(\mathbb P_N:=\frac1N\sum_{i=1}^N\delta_{\hat\xi_i}\), and the associated sample mean and sample covariance are \(\hat\mu:=\frac1N\sum_{i=1}^N\hat\xi_i\) and \(\hat\Sigma:=\frac1N\sum_{i=1}^N(\hat\xi_i-\hat\mu)(\hat\xi_i-\hat\mu)^\top\), respectively. The positive part of a scalar \(a\in\mathbb R\) is \(a_+:=\max\{0,a\}\). For a function \(h:\Xi\to\mathbb R\), its Lipschitz modulus is \(\|h\|_{\rm Lip}:=\sup_{\xi,\eta\in\Xi,\,\xi\neq\eta}|h(\xi)-h(\eta)|/\|\xi-\eta\|\). For functions \ensuremath{a,b:\mathbb R^d\to\mathbb R}, their infimal convolution is defined by \ensuremath{(a\mathbin{\square}b)(z):=\inf_{\beta\in\mathbb R^d}\{a(z-\beta)+b(\beta)\}}. If \(\mathcal C\) is nonempty, closed, and convex, \(\Pi_{\mathcal C}(v):=\arg\min_{u\in\mathcal C}\|u-v\|_2\) denotes the Euclidean projection of \(v\) onto \(\mathcal C\).

The paper is organized as follows. Section \ref{sec:robust_regularization_and_guarantee} presents the composite DRO framework and derives robust regularization bounds and finite-sample guarantees for the Gaussian and empirical models. Section \ref{subsec:strict_improvement_condition} develops the Gaussian and empirical infimal-convolution representations, characterizes worst-case Gaussian distributions, and establishes conditions for strict optimality-gap bound improvement. Section \ref{sec:recession_algorithm} develops the RG-PDS algorithm and establishes its convergence properties. Section \ref{sec:numerical experiments} evaluates the performance of the empirical model and RG-PDS through portfolio selection and binary classification experiments. Section \ref{sec:conclusion} concludes with a discussion of future research directions. All proofs are deferred to the electronic companion.

\section{Robust Regularization Bounds and Finite-Sample Guarantees}\label{sec:robust_regularization_and_guarantee}
In this section, we first formulate the composite DRO model and derive a unified robust regularization bound. We then establish uniform out-of-sample guarantees and optimality-gap bounds for the Gaussian and empirical models.

\subsection{Model Formulation and Robust Regularization Bounds}\label{sec:ModelFormulation}\label{subsec:unified_regularization}
We seek to minimize the worst-case expected loss over all distributions that simultaneously satisfy Wasserstein and first-order moment constraints.
Throughout this paper, we focus on Wasserstein distances of order \ensuremath{1\le p\le2}. Given a nominal distribution \ensuremath{\mathbb Q\in\mathcal P_p(\Xi)} and a radius \ensuremath{\varepsilon>0}, we define the Wasserstein ball of order \ensuremath{p} by
\[\mathbb B_{\varepsilon}(\mathbb Q):=\{\mathbb P\in\mathcal P_p(\Xi):W_p(\mathbb P,\mathbb Q)\le\varepsilon\},\]
where \ensuremath{W_p(\mathbb P,\mathbb Q):=\bigl(\inf_{\pi\in\Pi(\mathbb P,\mathbb Q)}\mathbb E_{(\xi,\eta)\sim\pi}[\|\xi-\eta\|^p]\bigr)^{1/p}}, and \ensuremath{\Pi(\mathbb P,\mathbb Q)} contains all couplings of \ensuremath{\mathbb P} and \ensuremath{\mathbb Q}.

To incorporate mean information, let \ensuremath{\Delta:=\mathbb E_{\mathbb P}[\xi]-\mathbb E_{\mathbb Q}[\xi]} denote the mean shift from \ensuremath{\mathbb Q} to \ensuremath{\mathbb P}. We measure this shift using a norm \ensuremath{g:\mathbb R^d\to[0,\infty)}. The marginal moment (MM) and ellipsoidal moment (EM) constraints correspond to the following choices of \ensuremath{g}:
\begin{equation}\label{moment}
\text{(MM):}\quad g(\Delta) = \|\Delta\|_{\infty},\qquad \text{(EM):}\quad g(\Delta) = \| \hat{\Sigma}^{-\frac{1}{2}} \Delta\|_{2}.
\end{equation}
For a moment radius \ensuremath{\delta\ge0}, we impose \ensuremath{g(\Delta)\le\delta}. Under MM, each coordinate of the mean can deviate from its nominal value by at most \ensuremath{\delta}. Under EM, we restrict the mean to an ellipsoid centered at \ensuremath{\mathbb E_{\mathbb Q}[\xi]} with shape determined by \ensuremath{\hat\Sigma}. When EM uses the sample covariance, we assume that \ensuremath{\hat\Sigma\succ0} almost surely. Imposing either constraint on the Wasserstein ball gives the composite ambiguity set
\begin{equation}
\label{eq:mean_constraint_general}
    \mathcal{P}_{\varepsilon, \delta}(\mathbb{Q}) := \left\{ \mathbb{P} \in \mathbb B_{\varepsilon}(\mathbb Q) :
     g(\Delta) \leq \delta \right\}.
\end{equation}
In the Gaussian model, we take \ensuremath{\mathbb Q=\mathcal N(\hat\mu,\hat\Sigma)} and restrict the candidate distributions to the Gaussian family. The resulting ambiguity set is
\[\mathcal P^{\mathrm G}_{\varepsilon,\delta}(\mathbb Q):=\mathcal P_{\varepsilon,\delta}(\mathbb Q)\cap\left\{\mathcal N(\mu,\Sigma):\mu\in\mathbb R^d,\ \Sigma\succeq0\right\}.\] In the empirical model, we set \ensuremath{\mathbb Q=\mathbb P_N}.

We use \(\mathcal M:=\{\mathrm C,\mathrm W,\mathrm G\}\) to index the general composite model, the Wasserstein model, and the Gaussian model, respectively. The corresponding ambiguity sets are \(\mathcal A_{\mathrm C}=\mathcal P_{\varepsilon,\delta}(\mathbb Q)\), \(\mathcal A_{\mathrm W}=\mathbb B_{\varepsilon}(\mathbb Q)\), and \(\mathcal A_{\mathrm G}=\mathcal P^{\mathrm G}_{\varepsilon,\delta}(\mathbb Q)\).
Let \ensuremath{f_x(\xi):=f(x,\xi)} denote the loss associated with decision \ensuremath{x\in\mathcal X}. For each \ensuremath{\mathfrak m\in\mathcal M}, we define the optimal value and the worst-case expected loss at \ensuremath{x} as
\begin{equation}
\label{eq:obj of DRO}
F_{\mathbb Q}^{\mathfrak m}:=\inf_{x\in\mathcal X}\sup_{\mathbb P\in\mathcal A_{\mathfrak m}}\mathbb E_{\mathbb P}[f_x(\xi)],\qquad V_{\mathbb Q}^{\mathfrak m}(x;\varepsilon,\delta):=\sup_{\mathbb P\in\mathcal A_{\mathfrak m}}\mathbb E_{\mathbb P}[f_x(\xi)].
\end{equation}
To quantify the cost of distributional robustness, we define the robust regularization as
\begin{equation}
\label{eq:robust_regularization}
\bar{\mathcal R}^{\mathfrak m}_{\mathbb Q,p}(\varepsilon,\delta;f_x)
:=\frac{V_{\mathbb Q}^{\mathfrak m}(x;\varepsilon,\delta)-V_{\mathbb Q}(x)}{\varepsilon},
\quad \mathfrak m\in\mathcal M,
\end{equation}
where \(V_{\mathbb Q}(x):=\mathbb E_{\mathbb Q}[f_x(\xi)]\) is the nominal expected loss.  For WDRO, we omit \ensuremath{\delta} from \ensuremath{V_{\mathbb Q}^{\mathrm W}(x;\varepsilon)} and \ensuremath{\bar{\mathcal R}^{\mathrm W}_{\mathbb Q,p}(\varepsilon;f_x)}.
To bound the robust regularization, we impose a uniform Lipschitz condition on the loss class \ensuremath{\mathcal F:=\{f_x:x\in\mathcal X\}}.
\begin{assumption}[Lipschitz continuity]
\label{ass:smoothness}
There exists \(L_{\mathcal F}>0\) such that every \(f_x\in\mathcal F\) satisfies
\[
|f_x(\tilde{\xi})-f_x(\xi)|\le L_{\mathcal F}\Vert\tilde{\xi}-\xi\Vert,\qquad\forall\xi,\tilde{\xi}\in\Xi.
\]
\end{assumption}

For standard WDRO, \citet[Theorem~5]{kuhn2019wasserstein} bound the robust regularization by the Lipschitz modulus \ensuremath{B_{\mathrm W}(f_x):=\|f_x\|_{\rm Lip}}. This bound remains valid for the composite model but does not account for the additional moment information. To refine this bound, we introduce the robustness cost ratio \(\gamma:=\delta/\varepsilon\) and define
\begin{equation}
\label{eq:Bg}
B_g(f_x,\gamma)
:=\inf_{\beta\in\mathbb R^d}\bigl\{\rho(\beta;f_x)+\gamma\omega_g(\beta)\bigr\},
\end{equation}
where \(\rho(\beta;f_x):=\|f_x-\langle\beta,\cdot\rangle\|_{\rm Lip}\) and \(\omega_g(\beta):=\sup_{g(u)\le1}\langle\beta,u\rangle\) is the dual norm of \(g\) (\(\omega_{\rm MM}(\beta)=\|\beta\|_1\) and \(\omega_{\rm EM}(\beta)=\|\hat\Sigma^{1/2}\beta\|_2\)).

The following proposition establishes \ensuremath{B_g} as an upper bound on the composite regularization and compares it with \ensuremath{B_{\mathrm W}}.

\begin{proposition}[Regularization bound]
\label{prop:regularization bound}
Let \(\mathbb Q\in\mathcal P_p(\Xi)\). Under Assumption~\ref{ass:smoothness}, for all \(\varepsilon>0\), \(\delta\ge0\) and \(\mathfrak m\in\{\mathrm C,\mathrm G\}\) with \ensuremath{\mathbb Q\in\mathcal A_{\mathfrak m}},
\begin{equation}
\label{eq:unified_regularization_comparison}
0\le\bar{\mathcal R}^{\mathfrak m}_{\mathbb Q,p}(\varepsilon,\delta;f_x)\le B_g(f_x,\gamma)\le B_{\mathrm W}(f_x).
\end{equation}
\end{proposition}

The bound in Proposition~\ref{prop:regularization bound} relies on a decomposition of \(f_x\) into a linear component \(\ell_\beta(\xi)=\langle\beta,\xi\rangle\) and a residual \ensuremath{f_x-\ell_\beta}. Since the change in the expectation of \ensuremath{\ell_\beta} depends only on the mean shift, the moment constraint bounds this change by \ensuremath{\delta\omega_g(\beta)}. The Wasserstein constraint bounds the increase in the expected residual loss by \ensuremath{\varepsilon\rho(\beta;f_x)}. Taking the infimum over all such decompositions and normalizing by \ensuremath{\varepsilon} yields \(B_g(f_x,\gamma)\).  In Section~\ref{subsec:convolution_representations}, we use this decomposition to express \ensuremath{B_g} as an infimal convolution.
We next investigate when the composite regularization bound is exact.
\begin{assumption}[Convexity]
\label{ass:convex_uncertainty}
For every \(x\in\mathcal X\), the loss \(f_x\) is convex in \(\xi\).
\end{assumption}

\begin{corollary}[Exact regularization for \(p=1\)]
\label{cor:exact_w1_regularization}
 Let \(p=1\) and \(\mathbb Q\in\mathcal P_1(\Xi)\). Suppose Assumptions~\ref{ass:smoothness} and~\ref{ass:convex_uncertainty} hold. Then, for every \(\varepsilon>0\) and \(\delta\ge0\),
\[
\bar{\mathcal R}^{\mathrm C}_{\mathbb Q,1}(\varepsilon,\delta;f_x)=B_g(f_x,\gamma).
\]
\end{corollary}

\subsection[Finite-Sample Guarantees for the Gaussian Model]{Finite-Sample Guarantees for the Gaussian Model}\label{subsec:Gaussian}
We now apply the general regularization bound to the Gaussian model with \(p=2\) and the Euclidean ground norm. This choice is standard in the Gaussian WDRO literature \citep{nguyen2022distributionally,nguyen2023bridging}.
Throughout this subsection, we impose Assumption~\ref{ass:smoothness}.

Let \ensuremath{d_{\rm B}} denote the Bures distance between covariance matrices. The squared \(2\)-Wasserstein distance between Gaussian distributions admits the following closed-form expression \citep{shafieezadeh2018wasserstein}
\[
W_2^2\bigl(\mathcal N(\mu,\Sigma),\mathbb Q\bigr)
=\|\Delta\|_2^2+d_{\rm B}^2(\Sigma,\hat\Sigma),
\qquad
d_{\rm B}^2(\Sigma,\hat\Sigma)
=\operatorname{tr}\bigl[\Sigma+\hat\Sigma-2(\hat\Sigma^{1/2}\Sigma\hat\Sigma^{1/2})^{1/2}\bigr].
\]
Writing \(\Phi_f(x;\mu,\Sigma):=\mathbb E_{Z\sim\mathcal N(0,I_d)}[f(x,\mu+\Sigma^{1/2}Z)]\), the inner problem reduces to the finite-dimensional program
\begin{equation}
\label{eq:gaussian_reformulation_value}
V_{\mathbb Q}^{\mathrm G}(x;\varepsilon,\delta)=
\begin{array}[t]{@{}c@{\quad}l@{}}
\displaystyle\sup_{\Delta\in\mathbb R^d,\,\Sigma\succeq0}
&\displaystyle\Phi_f(x;\hat\mu+\Delta,\Sigma)\\[3pt]
\text{s.t.}\vphantom{\displaystyle\sup_{\Delta\in\mathbb R^d,\,\Sigma\succeq0}}
&\displaystyle\|\Delta\|_2^2+d_{\rm B}^2(\Sigma,\hat\Sigma)\le\varepsilon^2,\\[3pt]
\vphantom{\displaystyle\sup_{\Delta\in\mathbb R^d,\,\Sigma\succeq0}}&g(\Delta)\le\delta.
\end{array}
\end{equation}
If \((\Delta^*,\Sigma^*)\) attains the supremum, then \(\mathbb P^*=\mathcal N(\hat\mu+\Delta^*,\Sigma^*)\) is a worst-case Gaussian distribution. The Wasserstein budget is shared between mean shifts and covariance changes, while the moment constraint acts only on the mean shift.

For the finite-sample analysis of~\eqref{eq:gaussian_reformulation_value}, suppose that the observations are i.i.d. from \ensuremath{\mathbb P_0=\mathcal N(\mu_0,\Sigma_0)}, with \ensuremath{0\prec\Sigma_0\preceq\bar\sigma^2I_d} for a given \ensuremath{\bar\sigma>0}. Assume \(N\ge d+1\).   For \ensuremath{\eta_W,\eta_M>0} with \ensuremath{\eta_W+\eta_M<1}, choose the radii as
\begin{equation}\label{eq:gaussian_radius_calibration}
\begin{gathered}
\delta_N^{\rm MM}:=\bar\sigma\sqrt{\frac{2\log(2d/\eta_M)}{N}},\qquad
\delta_N^{\rm EM}:=\frac{\bar\sigma\bigl(\sqrt d+\sqrt{2\log(1/\eta_M)}\bigr)}{\sqrt{N\lambda_{\min}(\hat\Sigma)}},\\
s_N:=\bar\sigma\sqrt d\left[\frac{\sqrt d+\sqrt{2\log(2/\eta_W)}}{\sqrt N}+\frac1N\right],\qquad
\varepsilon_N:=\sqrt{\kappa_g^2\delta_N^2+s_N^2}.
\end{gathered}
\end{equation}
Here, \ensuremath{\delta_N} is the corresponding MM or EM radius. The factor \ensuremath{\kappa_g:=\sup_{g(u)\le1}\|u\|_2} equals \ensuremath{\sqrt d} for MM and \ensuremath{\sqrt{\lambda_{\max}(\hat\Sigma)}} for EM. We set \ensuremath{\gamma_N:=\delta_N/\varepsilon_N}. For sets centered at \(\mathbb P_0\), we retain the same realized moment norm \(g\), including the sample covariance \(\hat\Sigma\) under EM.

\begin{proposition}[Pointwise out-of-sample guarantee for the Gaussian model]\label{prop:gaussian_pointwise_guarantee}
Fix \ensuremath{x\in\mathcal X} independently of the sample. With the radii in~\eqref{eq:gaussian_radius_calibration}, the following inequalities hold with probability at least \ensuremath{1-\eta_W-\eta_M}:
\[V_0(x)\le V_{\mathbb Q}(x)+\varepsilon_N\bar{\mathcal R}^{\mathrm G}_{\mathbb P_0,2}(\varepsilon_N,\delta_N;-f_x)\le V_{\mathbb Q}(x)+\varepsilon_N B_g(f_x,\gamma_N).\]
\end{proposition}

The event controlling the estimation errors of the sample mean and covariance does not depend on \ensuremath{x}. The resulting uniform guarantee allows us to bound the optimality gap of a minimizer of the Gaussian model.

\begin{theorem}[Uniform guarantee and optimality gap for the Gaussian model]\label{thm:unified_gaussian_guarantee}
With probability at least \ensuremath{1-\eta_W-\eta_M}, both inequalities in Proposition~\ref{prop:gaussian_pointwise_guarantee} hold simultaneously for every \ensuremath{x\in\mathcal X}. Moreover, on the same event,
\[\parbox{0.8\linewidth}{\centering \ensuremath{0\le V_{\mathbb Q}^{\mathrm G}(x;\varepsilon_N,\delta_N)-V_0(x)\le2\varepsilon_N B_g(f_x,\gamma_N),\quad \forall x\in\mathcal X.}}\]
 Furthermore, suppose that \ensuremath{\mathcal X} is nonempty and compact, and \(f(\cdot,\xi)\) is continuous for every \(\xi\in\mathbb R^d\). Then both \(V_0\) and \(V_{\mathbb Q}^{\mathrm G}\) attain their minima. Fix \ensuremath{x_0\in\arg\min_{x\in\mathcal X}V_0(x)}. On the same event, every minimizer \ensuremath{x_{\mathbb Q}^{\mathrm G}} of the Gaussian model satisfies
\[V_0(x_{\mathbb Q}^{\mathrm G})-V_0(x_0)\le2\varepsilon_NB_g(f_{x_0},\gamma_N).\]
For fixed dimension, problem parameters, and confidence levels, the calibrated radius and the optimality gap are both \(\mathcal O_{\mathbb P}(N^{-1/2})\).
\end{theorem}

We next examine whether the \(N^{-1/2}\) rate can be improved by any decision rule based on the same observations. In Appendix~\ref{ec:subsec:statistical_order_sharpness}, we construct two Gaussian distributions that are statistically difficult to distinguish but yield opposite optimal decisions. This construction leads to the following result.

\begin{corollary}[Tightness of the Gaussian rate]\label{cor:gaussian_rate_tightness}
The \(N^{-1/2}\) rate for the out-of-sample optimality gap in Theorem~\ref{thm:unified_gaussian_guarantee} is tight.
\end{corollary}

\subsection[Finite-Sample Guarantees for the Empirical Model]{Finite-Sample Guarantees for the Empirical Model}\label{subsec:Empirical}
For the empirical specialization of~\eqref{eq:mean_constraint_general}, we use the subscript $N$ for the corresponding values and decisions. For a fixed decision \ensuremath{x}, we first bound how much the sample average loss \ensuremath{V_N(x)} can underestimate the true expected loss \ensuremath{V_0(x)}. We then bound the optimality gap of any minimizer of the empirical model.

\begin{assumption}[Transport inequality, growth, and sub-exponential Lipschitz modulus]\label{ass: growth and sub-ex}\leavevmode
\begin{itemize}
\item[(i)] The observations \ensuremath{\hat\xi_1,\ldots,\hat\xi_N} are i.i.d. samples from the true distribution \ensuremath{\mathbb P_0\in\mathcal P_p(\Xi)}. The distribution \ensuremath{\mathbb P_0} satisfies \ensuremath{T_p(\tau)} for some \ensuremath{\tau>0}, that is, \ensuremath{W_p(\mathbb P,\mathbb P_0)\le\sqrt{\tau H(\mathbb P\Vert\mathbb P_0)}} for every \ensuremath{\mathbb P\in\mathcal P_p(\Xi)}, where \ensuremath{H} denotes relative entropy.
\item[(ii)] There exist constants \ensuremath{M,L>0} such that \ensuremath{|f_x(\xi)|\le M+L\|\xi\|^p} for every \ensuremath{(x,\xi)\in\mathcal X\times\Xi}.
\item[(iii)] There exist a measurable function \ensuremath{\kappa:\Xi\to\mathbb R_+} and constants \ensuremath{\kappa_M,\kappa_T,\kappa_L\ge0} such that, for all \ensuremath{x,y\in\mathcal X} and \ensuremath{\xi\in\Xi},
\[
\begin{aligned}
|f_x(\xi)-f_y(\xi)|\le\kappa(\xi)\|x-y\|_{\mathcal X},\quad
\kappa(\xi)\le\kappa_M+\kappa_T\|\xi\|+\kappa_L\|\xi\|^p.
\end{aligned}
\]
Here \ensuremath{\|\cdot\|_{\mathcal X}} is a fixed decision-space norm, and \ensuremath{\kappa(\xi)} is sub-exponential under \ensuremath{\mathbb P_0}, with sub-exponential norm \ensuremath{K_\kappa:=\inf\{t>0:\mathbb E_{\mathbb P_0}[\exp(\kappa(\xi)/t)]\le2\}}.
\end{itemize}
\end{assumption}

Part (i) controls sampling fluctuations, and part (ii) ensures that expected losses are finite. Part (iii) bounds how the loss varies with the decision \ensuremath{x}. For a fixed decision, let \ensuremath{\eta_W,\eta_M\in(0,1)} with \ensuremath{\eta_W+\eta_M<1} denote the failure probabilities assigned to loss concentration and mean estimation, respectively. We choose the corresponding Wasserstein and moment radii as follows.
\begin{equation}\label{eq:empirical_radii}
\begin{aligned}
\varepsilon_N(\eta_W)&:=\sqrt{\frac{\tau\log(1/\eta_W)}{N}},\\
\delta_N^{\rm MM}(\eta_M)&:=\left(\max_{j\in[d]}\|e_j\|_*\right)\sqrt{\frac{\tau\log(2d/\eta_M)}{N}},\\
\delta_N^{\rm EM}(\eta_M)&:=2\left(\sup_{\|u\|_2\le1}\|\hat\Sigma^{-1/2}u\|_*\right)\sqrt{\frac{\tau[d\log5+\log(2/\eta_M)]}{N}}.
\end{aligned}
\end{equation}
Write \ensuremath{\delta_N(\eta_M)} for the corresponding MM or EM radius. In this subsection we suppress the arguments of the pointwise radii \ensuremath{\varepsilon_N(\eta_W)} and \ensuremath{\delta_N(\eta_M)} when the failure probabilities are fixed.

\begin{proposition}[Pointwise out-of-sample guarantee for the empirical model]\label{pro:general_guarantee}
Fix \ensuremath{x\in\mathcal X} independently of the sample. Suppose that parts (i) and (ii) of Assumption \ref{ass: growth and sub-ex} hold. Choose the radii in \eqref{eq:empirical_radii} for either MM or EM. Then, with probability at least \ensuremath{1-\eta_W-\eta_M},
\[
V_0(x)\le V_N(x)+\varepsilon_N\bar{\mathcal R}^{\mathrm C}_{\mathbb P_0,p}(\varepsilon_N,\delta_N;-f_x).
\]
\end{proposition}

Proposition~\ref{pro:general_guarantee} applies to a decision fixed independently of the sample. However, the optimal decision of the empirical model depends on the observed data. We therefore establish a uniform guarantee over all feasible decisions using a finite cover of \ensuremath{\mathcal X}. For a totally bounded decision set \(\mathcal X\), let \(\mathcal N_N:=\mathcal N(1/N;\mathcal X,\|\cdot\|_{\mathcal X})\) denote the covering number, which is the minimum number of balls of radius \(1/N\) centered in \(\mathcal X\) needed to cover it. We then set
\begin{equation}\label{eq:empirical_uniform_radii}
\bar\varepsilon_N:=\varepsilon_N(\eta_W/(3\mathcal N_N)),\qquad
\bar\delta_N:=\delta_N(\eta_M),\qquad
\bar\gamma_N:=\bar\delta_N/\bar\varepsilon_N.
\end{equation}
The size of the cover affects the Wasserstein radius \ensuremath{\bar\varepsilon_N}. The distance from any decision to its nearest center is at most \ensuremath{1/N}, so extending the guarantee from the centers to all decisions incurs an approximation error bounded by
\begin{equation}\label{eq:covering_remainder}
\epsilon_N^\dagger:=\frac{3\mathbb E_{\mathbb P_0}[\kappa]+\Delta_\kappa+\bar\kappa}{N},
\end{equation} where \ensuremath{\Delta_\kappa} controls how far the sample average of \ensuremath{\kappa} can exceed its mean, and \ensuremath{\bar\kappa} bounds its expectation over the composite ambiguity set centered at \ensuremath{\mathbb P_0}. For a universal constant \ensuremath{C_{\rm B}>0}, we set
\[\begin{aligned}
\Delta_\kappa:=C_{\rm B}K_\kappa\left(\sqrt{\frac{\log(3/\eta_W)}{N}}+\frac{\log(3/\eta_W)}{N}\right),\qquad
\bar\kappa:=\sup_{\mathbb Q\in\mathcal P_{\bar\varepsilon_N,\bar\delta_N}(\mathbb P_0)}\mathbb E_{\mathbb Q}[\kappa].
\end{aligned}\] For fixed dimensions, problem parameters, and confidence levels, \ensuremath{\log\mathcal N_N=\mathcal O(\log N)} and \ensuremath{\epsilon_N^\dagger=\mathcal O(N^{-1})}.

\begin{theorem}[Uniform guarantee and optimality gap for the empirical model]\label{thm:unified_empirical_uniform}\label{thm:unified_empirical_gap}
Suppose \ensuremath{\mathcal X} is totally bounded and Assumptions~\ref{ass:smoothness} and~\ref{ass: growth and sub-ex} hold. Use the uniform radii in~\eqref{eq:empirical_uniform_radii}. With probability at least \ensuremath{1-\eta_W-\eta_M}, the following bound holds simultaneously for every \ensuremath{x\in\mathcal X}:
\[
\begin{aligned}
V_0(x)\le V_N(x)+\bar\varepsilon_N\bar{\mathcal R}^{\mathrm C}_{\mathbb P_0,p}(\bar\varepsilon_N,\bar\delta_N;-f_x)+\epsilon_N^\dagger
\le V_N(x)+\bar\varepsilon_N B_g(f_x,\bar\gamma_N)+\epsilon_N^\dagger.
\end{aligned}
\]
For the optimality-gap bound, assume that \ensuremath{V_0} attains its minimum. Fix \ensuremath{x_0\in\arg\min_{x\in\mathcal X}V_0(x)}. On the same event, every minimizer \ensuremath{x_N^{\mathrm C}} of the empirical model~\eqref{eq:obj of DRO}, if one exists, satisfies
\[
\begin{aligned}
V_0(x_N^{\mathrm C})-V_0(x_0)\le\bar\varepsilon_N\left[B_g(f_{x_N^{\mathrm C}},\bar\gamma_N)+B_g(f_{x_0},\bar\gamma_N)\right]
+\epsilon_N^\dagger+L_{\mathcal F}\sqrt{\frac{\tau\log(3/\eta_W)}{N}}.
\end{aligned}
\]
For fixed problem dimensions, parameters, and confidence levels, the optimality-gap bound is \ensuremath{\tilde{\mathcal O}(N^{-1/2})}, where \ensuremath{\tilde{\mathcal O}} suppresses logarithmic factors.
\end{theorem}

The optimality-gap bound in Theorem~\ref{thm:unified_empirical_uniform} involves \ensuremath{B_g} evaluated at both the empirical solution \ensuremath{x_N^{\mathrm C}} and the true optimal decision \ensuremath{x_0}. For \(p=1\), the exact regularization formula in Corollary~\ref{cor:exact_w1_regularization} allows us to derive a tighter bound that involves \ensuremath{B_g} only at \ensuremath{x_0}.

\begin{corollary}[Empirical 1-Wasserstein  optimality-gap bound]\label{cor:w1_empirical_gap_comparison}
Under the conditions of Theorem~\ref{thm:unified_empirical_uniform}, suppose further that \(p=1\) and Assumption~\ref{ass:convex_uncertainty} holds.  Then, with probability at least \ensuremath{1-\eta_W-\eta_M},
\begin{equation}\label{eq:w1_empirical_gap_comparison}
\begin{aligned}
V_0(x_N^{\mathrm C})-V_0(x_0)
\le\bar\varepsilon_N B_g(f_{x_0},\bar\gamma_N)+a_N.
\end{aligned}
\end{equation} where \ensuremath{a_N:=\epsilon_N^\dagger+L_{\mathcal F}\sqrt{\tau\log(3/\eta_W)/N}}.
\end{corollary}

The refined bound retains the \ensuremath{\tilde{\mathcal O}(N^{-1/2})} rate of Theorem~\ref{thm:unified_empirical_uniform}. To examine whether this rate can be improved, we revisit the two-point Gaussian construction in Lemma~\ref{ec:lem:two_point_gap}. This construction also satisfies the assumptions of the empirical setting. The same lower bound therefore applies.

\begin{corollary}[Tightness of the empirical rate]\label{cor:empirical_rate_tightness}
The optimality-gap rate in Theorem~\ref{thm:unified_empirical_uniform} and Corollary~\ref{cor:w1_empirical_gap_comparison} is tight up to logarithmic factors.
\end{corollary}

\section[Effects of Moment Information on Worst-Case Distributions and Optimality-Gap Bounds]{Effects of Moment Information on Worst-Case\\Distributions and Optimality-Gap Bounds}\label{subsec:strict_improvement_condition}
The optimality-gap bounds for both models in Section~\ref{sec:robust_regularization_and_guarantee} depend on \ensuremath{B_g(f_x,\gamma)}. We first express \ensuremath{B_g} as an infimal convolution and relate this structure to the robust objective in both cases. We then characterize worst-case Gaussian distributions and determine when moment information strictly tightens the optimality-gap bounds in the Gaussian model and the empirical \ensuremath{1}-Wasserstein model.

\subsection[Moment-Induced Infimal Convolutions]{Moment-Induced Infimal Convolutions}\label{subsec:convolution_representations}
By the symmetry of the dual norm \(\omega_g\), we can rewrite \eqref{eq:Bg} as
\[
B_g(f_x,\gamma)=\inf_{\beta\in\mathbb R^d}\bigl\{\rho(\beta;f_x)+\gamma\omega_g(\beta)\bigr\}
=\bigl[\rho(\cdot;f_x)\mathbin{\square}
(\gamma\omega_g)\bigr](0).
\]

In the Gaussian model, the moment penalty \ensuremath{\gamma\omega_g} is paired with the support function of a Euclidean ball. For a feasible covariance \ensuremath{\Sigma} in~\eqref{eq:gaussian_reformulation_value}, the radius available for the mean shift is \ensuremath{\varepsilon r_\Sigma}, where \ensuremath{r_\Sigma:=\sqrt{1-d_{\rm B}^2(\Sigma,\hat\Sigma)/\varepsilon^2}}. The feasible mean shifts form the set \ensuremath{\varepsilon C_g(r_\Sigma,\gamma)}, with
\[
C_g(r,\gamma):=\{w:\|w\|_2\le r,\ g(w)\le\gamma\},\qquad r\in[0,1].
\]
For \ensuremath{v\in\mathbb R^d}, the support function of \ensuremath{C_g(r,\gamma)} gives the largest attainable value of \ensuremath{v^\top w} over feasible normalized mean shifts, namely
\[
\rho_g(v;r,\gamma):=\max_{w\in C_g(r,\gamma)}v^\top w
=\bigl[(r\|\cdot\|_2)\mathbin{\square}(\gamma\omega_g)\bigr](v).
\] At a fixed covariance \ensuremath{\Sigma}, the largest increase in the expected linear loss \ensuremath{\ell_v} due to a mean shift is therefore \ensuremath{\varepsilon\rho_g(v;r_\Sigma,\gamma)}. Moreover, for  each feasible covariance matrix \ensuremath{\Sigma}, let \ensuremath{q_{x,\Sigma}(u):=\Phi_f(x;\hat\mu+u,\Sigma)} and denote its Fenchel conjugate by \ensuremath{q_{x,\Sigma}^*}.

In the empirical model, by contrast, the same moment penalty \ensuremath{\gamma\omega_g} is paired with the Wasserstein regularization of the residual loss \ensuremath{f_x-\ell_\beta}. For a nominal distribution \ensuremath{\mathbb Q\in\mathcal P_p(\Xi)}, denote this regularization by
\begin{equation}\label{eq:residual_wasserstein_increment}
H_{\mathbb Q,p}(\beta;\varepsilon,f_x):=\bar{\mathcal R}^{\mathrm W}_{\mathbb Q,p}\bigl(\varepsilon;f_x-\langle\beta,\cdot\rangle\bigr).
\end{equation}
For \ensuremath{\mathbb Q=\mathbb P_N}, replacing \ensuremath{\rho(\cdot;f_x)} by \ensuremath{H_{\mathbb P_N,p}(\cdot;\varepsilon,f_x)} in the convolution gives the exact normalized regularization of the empirical model.

The following proposition relates both convolutions to \ensuremath{B_g} and gives conditions under which the regularization bound is exact.
\begin{proposition}[Infimal convolution in the  Gaussian and empirical models]\label{prop:moment_duality}
Let \(g\) be a norm on \(\mathbb R^d\). Fix \(\varepsilon>0\) and \(\delta\ge0\).

\textup{(i)} \textbf{Gaussian model.} Let \ensuremath{p=2} and use the Euclidean ground norm.  Suppose that \ensuremath{f_x} is convex and Lipschitz continuous. The Gaussian objective satisfies
\begin{equation}\label{eq:gaussian_worstcase_radius}
\begin{aligned}
V_{\mathbb Q}^{\mathrm G}(x;\varepsilon,\delta)
=\max_{\substack{\Sigma\succeq0,\ v\in\mathbb R^d\\d_{\rm B}(\Sigma,\hat\Sigma)\le\varepsilon}}\bigl\{\varepsilon\bigl[(r_\Sigma\|\cdot\|_2)\mathbin{\square}(\gamma\omega_g)\bigr](v)-q_{x,\Sigma}^*(v)\bigr\}\le V_{\mathbb Q}(x)+\varepsilon B_g(f_x,\gamma).
\end{aligned}
\end{equation}
The upper bound in \eqref{eq:gaussian_worstcase_radius} is exact if \ensuremath{f_x} is linear in \ensuremath{\xi}.

\textup{(ii)} \textbf{Empirical model.} Let \ensuremath{f_x} be a finite Lipschitz loss. For every \ensuremath{\mathbb Q\in\mathcal P_p(\Xi)} and \ensuremath{\beta\in\mathbb R^d}, we have \ensuremath{H_{\mathbb Q,p}(\beta;\varepsilon,f_x)\le\rho(\beta;f_x)}. The empirical objective satisfies
\begin{equation}\label{eq:objective_infimal_convolution}
V_N^{\mathrm C}(x;\varepsilon,\delta)
=V_N(x)+\varepsilon\bigl[H_{\mathbb P_N,p}(\cdot;\varepsilon,f_x)\mathbin{\square}(\gamma\omega_g)\bigr](0)
\le V_N(x)+\varepsilon B_g(f_x,\gamma).
\end{equation}
The upper bound in~\eqref{eq:objective_infimal_convolution} is exact if \ensuremath{p=1} and \ensuremath{f_x} is convex.
\end{proposition}

These representations show that intersecting a Wasserstein ball with first-order moment constraints induces a common infimal-convolution structure across both models, with the robustness cost ratio governing the trade-off between moment control and transportation cost.

\subsection[Worst-Case Distributions in the Gaussian Model]{Worst-Case Distributions in the Gaussian Model}\label{subsec:gaussian_value}
Returning to Proposition~\ref{prop:moment_duality}\textup{(i)}, we characterize worst-case Gaussian distributions under Assumptions~\ref{ass:smoothness} and~\ref{ass:convex_uncertainty}.

\begin{lemma}[Worst-case Gaussian distribution]\label{ec:lem:gaussian_joint_attainment}
For every \(x\in\mathcal X\), \(\varepsilon>0\), and \(0\le\delta<\infty\), the maximum in \eqref{eq:gaussian_worstcase_radius} is attained. Given any maximizer \ensuremath{(\Sigma_g^*,v_g^*)}, a worst-case Gaussian distribution is
\[
\mathbb P_g^*=\mathcal N(\hat\mu+\varepsilon w_g^*,\Sigma_g^*),
\]
where \(w_g^*=w_g(v_g^*;r_{\Sigma_g^*},\gamma)\) and \ensuremath{w_g(v;r,\gamma)\in\arg\max_{w\in C_g(r,\gamma)}v^\top w}.
\end{lemma}

The optimal covariance \ensuremath{\Sigma_g^*} determines how much of the Wasserstein budget remains for the mean shift. Among the feasible shifts, we choose one with the largest inner product with \ensuremath{v_g^*}. Under MM, individual coordinates can reach their limits \ensuremath{\pm\gamma} as the available radius grows. Under EM, the ellipsoidal constraint can change the direction of the maximizing shift. We first identify the saturated coordinates under MM.

\begin{definition}[MM saturation index]\label{def:mm_saturation_index}
For \(r\in[0,1]\) and \(\gamma\ge0\), order \(|v_1|\ge\cdots\ge|v_d|\) and set \(v_{d+1}=0\). Define the saturation index by
\[
K_v(r,\gamma):=\min\Bigl\{k\in\{0,\ldots,d\}:r^2\ge k\gamma^2,\
(r^2-k\gamma^2)v_{k+1}^2\le\gamma^2\sum_{j>k}v_j^2\Bigr\}.
\]
\end{definition}

\begin{corollary}[MM worst-case mean]\label{cor:closed-form of MM}
Under MM, let \ensuremath{k=K_{v}(r,\gamma)} be the saturation index in Definition~\ref{def:mm_saturation_index}. In the same coordinate order, the normalized mean shift can be chosen as
\[
\bigl(w_{\rm MM}(v;r,\gamma)\bigr)_i=
\begin{cases}
\gamma\sgn({v}_i), & i\le k,\\
\displaystyle
\frac{\sqrt{r^2-k\gamma^2}\,{v}_i}
{\left(\sum_{j>k}{v}_j^2\right)^{1/2}},
& i>k,\ \sum_{j>k}{v}_j^2>0,\\
0, & i>k,\ \sum_{j>k}{v}_j^2=0.
\end{cases}
\]
\end{corollary}

\begin{corollary}[EM worst-case mean]\label{cor:closed-form of EM}
Under EM with  \ensuremath{\gamma\ge0} and \ensuremath{{v}\ne0}, define
\[
\begin{gathered}
\gamma_{\rm high}({v}):=\sqrt{\frac{{v}^\top \hat\Sigma^{-1} {v}}{\|{v}\|_2^2}},\qquad
\gamma_{\rm low}({v}):=\sqrt{\frac{{v}^\top\hat\Sigma {v}}{{v}^\top\hat\Sigma^2{v}}},\qquad
B_{v}(\tau):=(\tau I+\hat\Sigma^{-1})^{-1}{v},\tau\ge0.
\end{gathered}
\]
For \ensuremath{r>0}, take
\[
w_{\rm EM}(v;r,\gamma)=
\begin{cases}
r {v}/\|{v}\|_2, & \gamma/r\ge\gamma_{\rm high}({v}),\\
\gamma\hat\Sigma {v}/\sqrt{{v}^\top\hat\Sigma {v}}, & \gamma/r\le\gamma_{\rm low}({v}),\\
r B_{v}(\tau^*)/\|B_{v}(\tau^*)\|_2, & \gamma_{\rm low}({v})<\gamma/r<\gamma_{\rm high}({v}).
\end{cases}
\]
In the intermediate regime, \ensuremath{\tau^*>0} is the unique solution of
\begin{equation}\label{eq:em_support_multiplier}
\frac{B_{v}(\tau^*)^\top\hat\Sigma^{-1}B_{v}(\tau^*)}{B_{v}(\tau^*)^\top B_{v}(\tau^*)}=\left(\frac{\gamma}{r}\right)^2.
\end{equation} The left-hand side is strictly increasing in this regime, so the solution can be computed by bisection. Set \ensuremath{w_{\rm EM}(v;r,\gamma)=0} if \ensuremath{r=0} or \ensuremath{v=0}.
\end{corollary}

The following example shows how, for a fixed decision \ensuremath{\bar x}, these constraints shape the direction of the worst-case mean shift.

\begin{figure}[!htbp]
\centering
\includegraphics[width=0.75\textwidth]{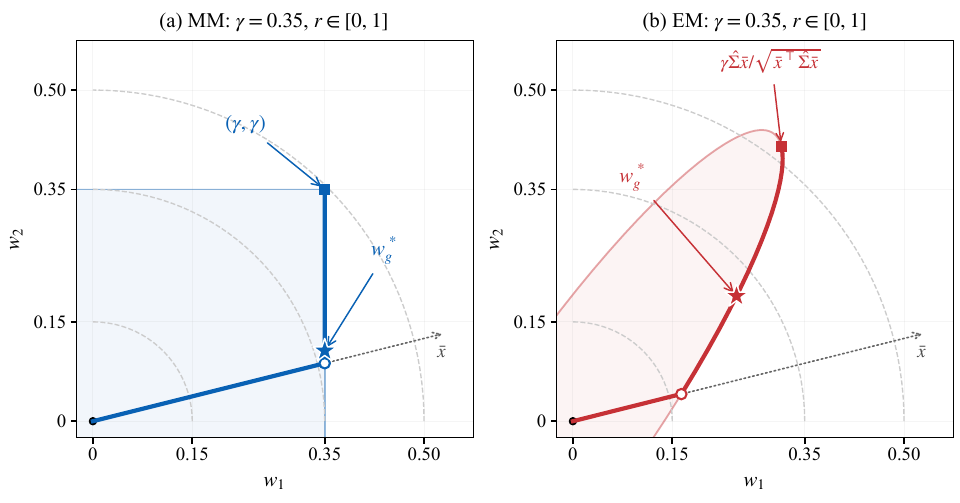}
\caption{\textbf{Normalized mean shifts under MM and EM.} Solid curves trace \ensuremath{w_g(\bar x;r,\gamma)} as \ensuremath{r} increases from 0 to 1. Shading indicates the moment regions. Dotted arrows show \ensuremath{\bar x}, and dashed arcs mark contours of \ensuremath{\|w\|_2}. Open circles mark first contact with the moment boundary. Squares mark the path endpoints and stars the normalized worst-case shifts \ensuremath{w_g^*}. Parameters are given in Example~\ref{ex:gaussian_worstcase_geometry}.}\label{fig:gaussian-bound-comparison}
\end{figure}

\begin{example}[Worst-case mean shifts]\label{ex:gaussian_worstcase_geometry}
Consider the piecewise-affine loss
\[
f(x,\xi)=\max\{-x^\top\xi,\ 0.5x^\top\xi+0.1,\ 2x^\top\xi-0.2\},\qquad \mathcal X=\{x\in\mathbb R^2:\|x\|_2=1\}.
\]
Fix \ensuremath{\bar x=(1,0.25)^\top/\|(1,0.25)\|_2}, \ensuremath{\varepsilon=0.35}, and \ensuremath{\gamma=0.35}. A single sample of size \ensuremath{N=160} gives the sample mean and covariance \ensuremath{\hat\mu\approx(0.079,-0.252)^\top} and \ensuremath{\hat\Sigma\approx\bigl(\begin{smallmatrix}0.819&1.023\\1.023&1.578\end{smallmatrix}\bigr)}.

For fixed \ensuremath{\Sigma}, the expected loss is convex in the projected mean \ensuremath{\bar x^\top\mu}. It therefore attains its maximum at an endpoint of the feasible interval. By symmetry, the two endpoints correspond to the shifts \ensuremath{\pm\varepsilon w_g(\bar x;r_\Sigma,\gamma)} given by Corollaries~\ref{cor:closed-form of MM}~and~\ref{cor:closed-form of EM}. We solve~\eqref{eq:gaussian_reformulation_value} by jointly optimizing the mean and covariance. In this example, the upper endpoint is optimal under both MM and EM.

Figure~\ref{fig:gaussian-bound-comparison} shows that both paths initially follow \ensuremath{\bar x}. Once the moment constraint binds, MM fixes \ensuremath{w_1} at \ensuremath{\gamma} while \ensuremath{w_2} continues to increase. Under EM, the ellipsoidal constraint allows for a trade-off between the two components of the mean shift. The shift moves along the ellipse until the projected mean is maximized. In each panel, the worst-case shift (star) lies on the moment boundary but falls short of the path endpoint (square). Moving farther along the path would increase the projected mean but leave less of the Wasserstein budget for changes in covariance.
\end{example}

\subsection[Moment-Gradient Efficiency and Optimality-Gap Bounds]{Moment-Gradient Efficiency and Optimality-Gap Bounds}\label{subsec:mge_value}
We now compare the optimality-gap bounds derived in Section~\ref{sec:robust_regularization_and_guarantee} with their Wasserstein counterparts.  The Wasserstein benchmarks for the Gaussian model and the empirical \ensuremath{1}-Wasserstein model rely on the Lipschitz regularization bound of~\citet[Theorem~5]{kuhn2019wasserstein} and the exact regularization formula of~\citet[Theorem~6.3]{mohajerin2018data}, respectively. Let \ensuremath{x_{\mathbb Q}^{\mathrm W}} and \ensuremath{x_N^{\mathrm W}} denote minimizers of the corresponding Wasserstein models. Under the respective conditions of Theorem~\ref{thm:unified_gaussian_guarantee} and Corollary~\ref{cor:w1_empirical_gap_comparison}, the Wasserstein radii in~\eqref{eq:gaussian_radius_calibration} and~\eqref{eq:empirical_uniform_radii} yield the following optimality-gap bounds:
\[
V_0(x_{\mathbb Q}^{\mathrm W})-V_0(x_0)\le 2\varepsilon_N B_{\mathrm W}(f_{x_0}),\qquad
V_0(x_N^{\mathrm W})-V_0(x_0)\le\bar\varepsilon_N B_{\mathrm W}(f_{x_0})+a_N.
\]
In each setting, both bounds hold on the same event of probability at least \ensuremath{{1-\eta_W-\eta_M}} and differ only in their regularization factors, so strict improvement reduces to \(B_g(f_{x_0},\gamma)<B_{\mathrm W}(f_{x_0})\) (with \(\gamma=\gamma_N\) or \(\bar\gamma_N\)). By~\eqref{eq:Bg}, this gain reflects a trade-off between reducing the residual Lipschitz modulus and incurring the moment penalty:
\[
B_{\mathrm W}(f_x)-B_g(f_x,\gamma)=\sup_{\beta\in\mathbb R^d}\Bigl\{\underbrace{B_{\mathrm W}(f_x)-\rho(\beta;f_x)}_{\text{residual Lipschitz reduction}}-\underbrace{\gamma\omega_g(\beta)}_{\text{moment penalty}}\Bigr\}.
\]
To quantify this trade-off, we introduce the following efficiency index.

\begin{definition}[Moment-Gradient Efficiency]\label{def:mge}
For a Lipschitz loss \(f_x\) and a moment norm \(g\), the Moment-Gradient Efficiency (MGE) index is defined by
\begin{equation}\label{eq:eccentricity}
\eta_g(f_x):=\sup_{\beta\in\mathbb R^d\setminus\{0\}}\frac{B_{\mathrm W}(f_x)-\rho(\beta;f_x)}{\omega_g(\beta)}.
\end{equation}
\end{definition}

\begin{theorem}[MGE and strict optimality-gap bound improvement]\label{prop:Strictly improvement condition}
For any fixed Lipschitz loss \(f_x\) and \(\gamma\ge0\),
\[
B_g(f_x,\gamma)<B_{\mathrm W}(f_x)\quad\text{if and only if}\quad\gamma<\eta_g(f_x).
\]
\end{theorem}

MGE therefore describes how precise moment information needs to be to yield a tighter optimality-gap bound. Under both MM and EM, MGE can be computed for common loss functions in machine learning, portfolio optimization, and inventory management. Table~\ref{tab:mge_applications_mm_em} in the electronic companion gives the corresponding formulas, many of which are in closed form.

We next examine how the geometry of the loss function determines whether MGE is positive. Let \ensuremath{\mathcal G_{f_x}} denote the closure of \ensuremath{\{\nabla_\xi f_x(\xi):\xi\in\mathbb R^d\}} for a differentiable Lipschitz loss, or of \ensuremath{\bigcup_{\xi\in\mathbb R^d}\partial_\xi f_x(\xi)} for a finite convex Lipschitz loss. In either case, the residual Lipschitz constant admits the representation
\[
\rho(\beta;f_x)=\sup_{\zeta\in\mathcal G_{f_x}}\|\zeta-\beta\|_*.
\]
Geometrically, \ensuremath{\rho(\beta;f_x)} is the radius of the smallest dual-norm ball centered at \ensuremath{\beta} that contains \ensuremath{\mathcal G_{f_x}}, with \ensuremath{B_{\mathrm W}(f_x)=\rho(0;f_x)} corresponding to the center at the origin. Thus, MGE is positive exactly when shifting the center can reduce the covering radius. The following corollary characterizes this possibility through the gradients farthest from the origin, which we call maximal gradients.

\begin{corollary}[Maximal gradients and MGE]\label{cor:mge_maximal_gradients}
Let \ensuremath{f_x:\mathbb R^d\to\mathbb R} be a nonconstant, globally Lipschitz function that is differentiable or convex, and let \ensuremath{g} be a norm on \ensuremath{\mathbb R^d}. Use the \ensuremath{\ell_q} ground norm with \ensuremath{1<q<\infty}. Define the maximal-gradient set by
\[\mathcal A_{f_x}=\{\zeta\in\mathcal G_{f_x}:\|\zeta\|_*=B_{\mathrm W}(f_x)\}.\]
Write \ensuremath{\nabla\|\cdot\|_*(\zeta)} for the gradient of the dual norm at \ensuremath{\zeta}. Exactly one of the following cases holds.
\begin{enumerate}
\item[(I)] \textbf{Unique maximal gradient.} If \ensuremath{|\mathcal A_{f_x}|=1}, then \ensuremath{\eta_g(f_x)>0}.
\item[(II)] \textbf{Multiple maximal gradients with a common improving shift.} If \ensuremath{|\mathcal A_{f_x}|>1} and there exists \ensuremath{v\in\mathbb R^d} such that \ensuremath{\langle\nabla\|\cdot\|_*(\zeta),v\rangle>0} for every \ensuremath{\zeta\in\mathcal A_{f_x}}, then \ensuremath{\eta_g(f_x)>0}.
\item[(III)] \textbf{Balanced maximal gradients.} The condition \ensuremath{0\in\operatorname{conv}\{\nabla\|\cdot\|_*(\zeta):\zeta\in\mathcal A_{f_x}\}}  holds if and only if \ensuremath{\eta_g(f_x)\le0}. In this case, \ensuremath{B_g(f_x,\gamma)=B_{\mathrm W}(f_x)} for every \ensuremath{\gamma\ge0}.
\end{enumerate}
\end{corollary}

In case (III), the origin already minimizes the covering radius. The next example compares the thresholds for the robustness cost ratio in cases (I) and (II).

\begin{example}[Loss geometry and parameter selection]\label{cor:mge_loss_classes}
Under the Euclidean ground norm, consider the two bivariate convex losses
\[
\begin{gathered}
f_x^{(1)}(\xi_1,\xi_2)=\log(1+e^{3\xi_1})+\log(1+e^{3\xi_2}),\quad
f_x^{(2)}(\xi_1,\xi_2)=2(\xi_1-x_1)_++(x_1-\xi_1)_++|\xi_2-x_2|.
\end{gathered}
\]
Their closed gradient or subgradient sets are symmetric about nonzero centers, yet their maximal-gradient configurations differ.
\begin{itemize}
    \item[(i)] \textbf{Class (I): separable softplus.} The first loss has closed gradient set \([0,3]^2\), centered at \((3/2,3/2)^\top\). It possesses a unique maximal gradient \((3,3)^\top\), attained as a gradient limit. Under MM one obtains \(\eta_{\rm MM}(f_x^{(1)})=1/\sqrt{2}\).
    \item[(ii)] \textbf{Class (II): mixed-cost newsvendor.} The second loss has subgradient set \([-1,2]\times[-1,1]\), centered at \((1/2,0)^\top\). Its two maximal gradients \((2,1)^\top\) and \((2,-1)^\top\) share the common improving direction \(e_1\). Under MM one obtains \(\eta_{\rm MM}(f_x^{(2)})=2/\sqrt{5}\).
\end{itemize}
\end{example}

\begin{figure}[!htbp]
\centering
\includegraphics[width=0.98\textwidth]{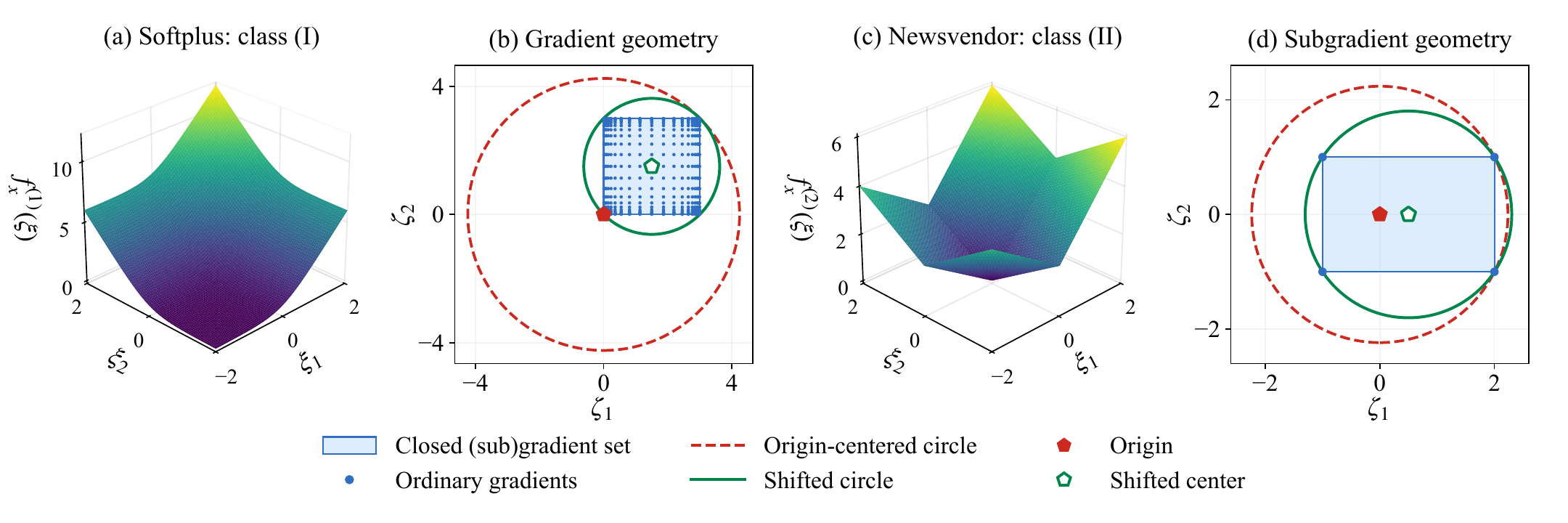}
\caption{\textbf{Geometric interpretation of MGE.} Euclidean ground norm and losses from Example~\ref{cor:mge_loss_classes}, with \(x=(0,0)^\top\) for the newsvendor surface. Blue marks denote sampled gradients in (b) and ordinary gradients in (d). Shaded regions represent the closed gradient set in (b) and the full subgradient set in (d). Red dashed and green solid circles are centered at the origin and at the set center, respectively.}\label{fig:shifted-center}
\end{figure}

Figure~\ref{fig:shifted-center} contrasts the softplus loss (panels (a)--(b)) with the newsvendor loss (panels (c)--(d)). The former exhibits continuously varying gradients, while the latter takes only four ordinary gradient values. Despite this difference, both losses admit a strictly smaller covering circle after recentering at the respective set centers, thereby reducing the residual Lipschitz constant. The associated MM thresholds confirm that either a unique maximal gradient or several maximal gradients sharing a common improving shift can produce a strictly tighter optimality-gap bound.

\section{Recession-Geometry Primal-Dual Splitting}\label{sec:recession_algorithm}
In data-driven WDRO, the empirical distribution often serves as the nominal distribution. We therefore focus on tractable computation for the empirical \(1\)-Wasserstein model.
Section~\ref{subsec:recession_structure} shows that first-order moment constraints preserve a saddle-point reformulation with a fixed number of norm constraints shared across all observations, coupled to the moment penalty through a single vector of moment multipliers. Section~\ref{subsec:smooth_algorithm_guarantees} then develops RG-PDS for this formulation and establishes its convergence.

\subsection{General Framework}
\label{subsec:recession_structure}
For a convex Lipschitz loss \ensuremath{f_x}, the upper bound \ensuremath{V_N(x)+\varepsilon B_g(f_x,\gamma)} in~\eqref{eq:objective_infimal_convolution} is exact. Computing \ensuremath{B_g(f_x,\gamma)} directly, however, can be difficult because the covering radius \ensuremath{\rho(\beta;f_x)} in Section~\ref{subsec:mge_value} involves a supremum over a potentially infinite set of subgradients. We next show when this supremum reduces to a finite maximum.

By convexity, \ensuremath{\rho(\beta;f_x)} also equals the largest asymptotic growth rate of the residual \ensuremath{f_x(\xi)-\beta^\top\xi} over all unit directions. In direction \ensuremath{v}, this rate is \ensuremath{f_x^\infty(v)-\beta^\top v}, where \ensuremath{f_x^\infty} is the recession function of \ensuremath{f_x}. For any starting point \ensuremath{\xi_0\in\mathbb R^d},
\begin{equation}\label{eq:exact_recession}
f_x^\infty(v)=\lim_{t\to\infty}\frac{f_x(\xi_0+tv)-f_x(\xi_0)}{t},\qquad v\in\mathbb R^d.
\end{equation}

\begin{assumption}[Convexity and recession geometry]\label{ass:recession_structure}
 Let \ensuremath{\mathcal X\subseteq\mathbb R^m} be nonempty, closed, and convex. The loss \(f:\mathcal X\times\mathbb R^d\to\mathbb R\) is convex in \ensuremath{x} for fixed \ensuremath{\xi} and in \ensuremath{\xi} for fixed \ensuremath{x}. For each \ensuremath{x\in\mathcal X}, the recession function is the maximum of finitely many linear functions of \ensuremath{v},
\begin{equation}\label{eq:recession_finite_slopes}
f_x^\infty(v)=\max_{j\in[J]}a_j(x)^\top v,\qquad
a_j(x)=B_jx+c_j,
\end{equation}
where \(J<\infty\). The matrices \(B_j\in\mathbb R^{d\times m}\)  and vectors \(c_j\in\mathbb R^d\) are fixed.
\end{assumption}

Throughout this section, we use the \ensuremath{\ell_q} ground norm. Under Assumption~\ref{ass:recession_structure}, the residual Lipschitz modulus satisfies
\[\rho(\beta;f_x)=\sup_{\|v\|_q\le1}\bigl\{f_x^\infty(v)-\beta^\top v\bigr\}=\max_{j\in[J]}\|a_j(x)-\beta\|_*.\] For example, the logistic loss \ensuremath{f_x(z)=\log(1+\exp(-x^\top z))} has recession function \ensuremath{f_x^\infty(v)=\max\{0,-x^\top v\}}. Thus, the two slopes \ensuremath{0} and \ensuremath{-x} determine the radius \ensuremath{\rho(\beta;f_x)=\max\{\|\beta\|_*,\|x+\beta\|_*\}} for any sample size.

Introducing an upper bound \ensuremath{\lambda} on \ensuremath{\rho(\beta;f_x)} yields \ensuremath{J} norm constraints shared across all observations. For convex piecewise-affine losses, standard WDRO imposes \ensuremath{\|a_j(x)\|_*\le\lambda} \citep[Remark~6.6]{mohajerin2018data}. In the composite model, these constraints become \ensuremath{\|a_j(x)-\beta\|_*\le\lambda} for \ensuremath{j\in[J]}. The center \ensuremath{\beta} of the ball containing all \ensuremath{J} slopes is now a decision variable. The following saddle-point reformulation balances the cost \ensuremath{\varepsilon\lambda} of covering these slopes against the penalty \ensuremath{\delta\omega_g(\beta)} for shifting the center.

\begin{proposition}[Saddle-point reformulation]\label{prop:recession_shared}
Under Assumption~\ref{ass:recession_structure}, suppose $V_N(x)=r_N(x)+\frac{1}{N}\sum_{i=1}^N \ell_i(A_i x+b_i)$. Here \ensuremath{r_N} is proper, closed, and convex. Each \ensuremath{\ell_i\colon\mathbb R^{p_i}\to\mathbb R} is a convex function, and the coefficients \ensuremath{A_i\in\mathbb R^{p_i\times m},\,b_i\in\mathbb R^{p_i}} are fixed.
\begin{itemize}
\item[(i)] Let $w=(x,\lambda,\beta)\in\mathcal X\times\mathbb R_+\times\mathbb R^d$, with Wasserstein multiplier \ensuremath{\lambda} and moment multiplier \ensuremath{\beta}. The empirical problem has the following constrained and composite formulations
\begin{equation*}\begin{aligned}
\inf_{x\in\mathcal X}V_N^{\mathrm C}(x;\varepsilon,\delta)&=\inf_w\bigl\{V_N(x)+\varepsilon\lambda+\delta\omega_g(\beta):\|a_j(x)-\beta\|_*\le\lambda,\ j\in[J]\bigr\}
\\&=\inf_w\{\varphi(w)+g_s(w)+h(K_sw+d_s)\}.
\end{aligned}\end{equation*}
The function \ensuremath{\varphi} is smooth and convex. Both \ensuremath{g_s} and \ensuremath{h} are proper closed convex functions. The matrix $K_s\in\mathbb R^{n_y\times(m+1+d)}$ and vector $d_s\in\mathbb R^{n_y}$ are fixed. Here \ensuremath{n_y} denotes the output dimension of the affine map \(K_sw+d_s\).

\item[(ii)] For the dual variable \(y\in\mathbb R^{n_y}\), let \(h^*(y):=\sup_{v\in\mathbb R^{n_y}}\{\langle v,y\rangle-h(v)\}\) be the conjugate of \(h\). The problem then admits the saddle-point formulation
\begin{equation}\label{eq:smooth_saddle}
\inf_w\sup_y\mathscr L_s(w,y),\quad \mathscr L_s(w,y)=\varphi(w)+g_s(w)+\langle K_sw+d_s,y\rangle-h^*(y).
\end{equation}
\end{itemize}
\end{proposition}

In our construction, the affine map \ensuremath{K_sw+d_s} contains the \ensuremath{J} pairs \ensuremath{(a_j(x)-\beta,-\lambda)} associated with the norm constraints. The block for the moment penalty is \ensuremath{\beta} under MM and \ensuremath{\hat\Sigma^{1/2}\beta} under EM. Explicit reformulations under MM and EM are provided in Appendix~\ref{ec:subsec:recession_shared}.

\subsection{Algorithm Design and Convergence Analysis}\label{subsec:smooth_algorithm_guarantees}
RG-PDS exploits the structure of~\eqref{eq:smooth_saddle} by updating the dual variables associated with the norm constraints and the moment penalty separately. The primal step combines their contributions when updating the common multiplier \ensuremath{\beta}.
\begin{assumption}[Curvature and solvability]\label{ass:smooth_splitting}
The function $\varphi$ is finite-valued, convex, and twice continuously differentiable. There exists a fixed symmetric matrix \(Q_s\succeq0\) such that
\begin{equation}\label{eq:rgpds_function_curvature}
0\preceq\nabla^2\varphi(w)\preceq Q_s,\quad\forall w.
\end{equation}
We further assume that \eqref{eq:smooth_saddle} admits a saddle point. Let \ensuremath{Z_s^*} denote the set of saddle points.
\end{assumption}

When the finite-sum term satisfies~\eqref{eq:rgpds_function_curvature}, we incorporate it into \ensuremath{\varphi} and evaluate its gradient directly. Otherwise, we include the sample losses in \ensuremath{h} and handle them through the dual update.
We choose the step-size matrices according to the curvature of \ensuremath{\varphi} and the coupling induced by \ensuremath{K_s}. Let \ensuremath{T_0} and \ensuremath{S_0} be fixed positive definite block-diagonal matrices. For a diagonal matrix \ensuremath{H_s\succeq Q_s} and \ensuremath{0<\chi<2}, define the step-size matrices \ensuremath{T,S} and the metric matrix \ensuremath{P} by
\begin{equation}\label{eq:smooth_steps}
\begin{aligned}
T^{-1}=T_0^{-1}+H_s/\chi,\qquad S^{-1}=S_0^{-1},\qquad
P=\begin{pmatrix}T^{-1}&-K_s^\top\\-K_s&S^{-1}\end{pmatrix}.
\end{aligned}
\end{equation}

The basic update combines a gradient step on \ensuremath{\varphi} with proximal steps for \ensuremath{g_s} and \ensuremath{h^*} \citep[cf.][Algorithm~3.1]{condat2013primal}. We write
\[\operatorname{prox}_{g_s}^{T}(v)=\arg\min_u\bigl\{g_s(u)+\tfrac12\|u-v\|_{T^{-1}}^2\bigr\}\]
and use the same convention for \ensuremath{\operatorname{prox}_{h^*}^S}.  At \(\zeta=(w,y)\), the  update \(\mathcal R\zeta=(w^+,y^+)\)  takes the form
\begin{equation}\label{eq:smooth_base_map}
\begin{aligned}
w^+=\operatorname{prox}^{T}_{g_s}\{w-T[\nabla\varphi(w)+K_s^\top y]\},\quad
y^+=\operatorname{prox}^{S}_{h^*}\{y+S[K_s(2w^+-w)+d_s]\}.
\end{aligned}
\end{equation}

At iteration \(k\), let \(v_k^0=\mathcal R\zeta^{k-1}\) denote the unaccelerated iterate and \(r_k^0=\zeta^{k-1}-v_k^0\) its fixed-point residual.
To reduce the number of iterations required to reach a prescribed accuracy, RG-PDS uses safeguarded Anderson acceleration \citep{zhang2020globally} to construct a candidate from recent iterates and their residuals.

To safeguard convergence under acceleration, we impose an acceptance criterion on the candidate. Assume that \(\mathcal D=\operatorname{dom}g_s\times\operatorname{dom}h^*\) is nonempty, closed, and convex. Let \(\mathcal F_s(w,y)=\varphi(w)+g_s(w)+h^*(y)\). For a tolerance \(e_k\ge0\), we accept the candidate only if it belongs to
\begin{equation}\label{eq:rgpds_final_acceptance}
\mathcal A_k=\{\zeta\in\mathcal D:\|\zeta-v_k^0\|_{P}\le e_k,\ \mathcal F_s(\zeta)\le\mathcal F_s(v_k^0)+e_k\}.
\end{equation}
Otherwise, we retain \ensuremath{v_k^0}. The tolerance \ensuremath{e_k} bounds both the deviation from the basic update and  any increase in \ensuremath{\mathcal F_s}. The following conditions ensure that \ensuremath{P} is positive definite and that the deviations from the basic updates are summable.

\begin{assumption}[Metric and acceleration parameters]\label{ass:rgpds_execution}
The step-size matrices in~\eqref{eq:smooth_steps} satisfy \ensuremath{\rho_s:=\|S_0^{1/2}K_sT_0^{1/2}\|<1}. The  tolerances satisfy \ensuremath{e_k\ge0} and \ensuremath{\sum_{k\ge1}e_k<\infty}. The acceleration parameters used to form the Anderson candidate (Appendix~\ref{ec:subsec:rgpds_implementation}) satisfy \ensuremath{c_r,s_0\in(0,1)},  \ensuremath{\vartheta\in(0,2)}, and  \ensuremath{\eta_k>0}.
\end{assumption}

In Algorithm~\ref{alg:smooth_recession}, \ensuremath{\mathcal K_{\rm a}} and \ensuremath{\mathcal K_{\rm b}} index the iterations at which we attempt acceleration and evaluate the upper and lower objective bounds \(\overline U_k\) and \(\underline D_k\), respectively.  Appendix~\ref{ec:subsec:rgpds_implementation} details the step sizes and candidate selection. Appendix~\ref{ec:subsec:rgpds_bounds_and_stopping} defines the feasible decision \ensuremath{x_{\rm f}(w)} and derives the stopping rule.

\begin{algorithm}[H]
\caption{Recession-Geometry Primal-Dual Splitting}\label{alg:smooth_recession}
\small
\algrenewcommand{\algorithmicindent}{1em}
\begin{algorithmic}[1]
\State \textbf{Input:} Initial point \ensuremath{\zeta^0=(w^0,y^0)\in\mathcal D}, step-size parameters \ensuremath{T_0,S_0,H_s,\chi}, index sets \ensuremath{\mathcal K_{\rm a},\mathcal K_{\rm b}\subseteq\mathbb N}, memory depth \ensuremath{\bar\ell\in\{1,2,\ldots\}}, acceleration parameters \ensuremath{c_r,s_0,\vartheta,(\eta_k)_{k\ge1}}, perturbation tolerances \ensuremath{(e_k)_{k\ge1}}, and stopping tolerances \ensuremath{e_{\rm abs},e_{\rm rel}\ge0}.\label{algline:rgpds_init}
\State Compute \ensuremath{T,S,P} using \eqref{eq:smooth_steps}.\label{algline:rgpds_steps}
\State Initialize  \ensuremath{\bar\zeta_0\leftarrow0}, \ensuremath{\overline U_0\leftarrow+\infty}, \ensuremath{\underline D_0\leftarrow-\infty}, \ensuremath{\widetilde x_0\leftarrow x_{\rm f}(w^0)}, and an empty Anderson history.
\For{\ensuremath{k=1,2,\ldots}}
\State Compute \ensuremath{v_k^0\leftarrow\mathcal R\zeta^{k-1}} using \eqref{eq:smooth_base_map}.\label{algline:rgpds_primal_dual}
\State Set \ensuremath{r_k^0\leftarrow\zeta^{k-1}-v_k^0} and \ensuremath{\zeta^k\leftarrow v_k^0}.\label{algline:rgpds_base_residual}
\State If \ensuremath{k\in\mathcal K_{\rm a}}, update the history and select a candidate \ensuremath{\zeta^k} using \eqref{eq:rgpds_history}--\eqref{eq:rgpds_halfspace_correction}.\label{algline:rgpds_history}
\State If \ensuremath{\zeta^k\notin\mathcal A_k}, set \ensuremath{\zeta^k\leftarrow v_k^0}.\label{algline:rgpds_extrapolation_end}
\State Update \ensuremath{\bar\zeta_k\leftarrow\frac{k-1}{k}\bar\zeta_{k-1}+\frac1k\zeta^k}.\label{algline:rgpds_average}
\State If \ensuremath{k\in\mathcal K_{\rm b}}, update \ensuremath{\overline U_k,\underline D_k,\widetilde x_k} by \eqref{eq:rgpds_bound_update}. Otherwise, retain their previous values.\label{algline:rgpds_stopping}
\State If both bounds are finite and \eqref{eq:recession_stop} holds, return \ensuremath{\widetilde x_k} and \ensuremath{(\underline D_k,\overline U_k)}.
\EndFor
\end{algorithmic}
\end{algorithm}

We now establish convergence of the accepted iterates and  bound the restricted primal--dual gap of their averages.
Fix a bounded comparison set \(\mathcal C=\mathcal W\times\mathcal Y\subseteq\mathcal D\) that contains a saddle point. For \(v=(v_w,v_y)\), define the restricted primal--dual gap by
\begin{equation}\label{eq:rgpds_restricted_gap}
\mathcal G_{\mathcal C}(v)=\sup_{(w,y)\in\mathcal C}\bigl\{\mathscr L_s(v_w,y)-\mathscr L_s(w,v_y)\bigr\}.
\end{equation}

\begin{theorem}[Ergodic gap]\label{thm:smooth_global}
 Under Assumptions~\ref{ass:smooth_splitting} and~\ref{ass:rgpds_execution}, the average \ensuremath{\bar\zeta_K} of the accepted iterates generated by Algorithm~\ref{alg:smooth_recession} satisfies
\begin{equation}\label{eq:rgpds_ergodic_gap}
0\le\mathcal G_{\mathcal C}(\bar\zeta_K)\le\frac{C_{\mathcal C}}{K},\qquad K\ge1,
\end{equation}
where \ensuremath{C_{\mathcal C}<\infty} is independent of \ensuremath{K}. Moreover, the accepted iterates converge to a saddle point.
\end{theorem}

With summable tolerances \ensuremath{e_k}, the acceptance rule preserves the \ensuremath{\mathcal O(1/K)} rate \citep[cf.][]{chambolle2016ergodic} for the restricted primal--dual gap of the averaged iterates. Moreover, the suboptimality of the returned feasible decision \(\widetilde x_k\) is bounded by the gap \(\overline U_k-\underline D_k\) monitored in the stopping rule~\eqref{eq:recession_stop}. The complete proof, together with an explicit expression for \(C_{\mathcal C}\), is given in Appendix~\ref{ec:subsec:smooth_base}.

\section{Numerical Experiments}\label{sec:numerical experiments}
We examine the effectiveness of the composite model in portfolio selection and binary classification. The classification experiments also assess the computational performance of RG-PDS. Both applications use the empirical \(1\)-Wasserstein model with ground norm \(\|\cdot\|_q\), taking \(q\in\{1,2\}\) in portfolio selection and \(q=2\) in binary classification. The comparison includes three ambiguity-set specifications:
\begin{itemize}
\item \textbf{Wasserstein-only (WO):} standard Wasserstein DRO.
\item \textbf{Wasserstein + Marginal Moment (MM)} and \textbf{Wasserstein + Ellipsoidal Moment (EM):} the two moment specifications of the composite model introduced in Section \ref{sec:ModelFormulation}.
\end{itemize}

To assess the scalability of RG-PDS, we compare solution times  as the training sample size increases. The benchmarks include Base (RG-PDS without Anderson acceleration), the standard primal--dual hybrid gradient method with constant primal and dual step matrices (PDHG) \citep{chambolle2011first}, the primal--dual line-search method (PDAL) \citep{malitsky2018first}, and the conic solver MOSEK. All five methods solve identical instances at prescribed radii and are assessed under common objective-accuracy and feasibility criteria. In addition, we examine the decay of the restricted primal--dual gap in \eqref{eq:rgpds_restricted_gap} to assess its consistency with the ergodic rate established in Theorem~\ref{thm:smooth_global}.

\subsection{Portfolio Selection}\label{subsec:smooth_reproduction_models}

We first consider portfolio selection with \(d=5\) equities (AAPL, AMD, AMZN, NVDA, and TSLA).  We use a common 30-observation rolling training window, the 2017--2019 validation period, and the same 756 test trading days over 2020--2022. The observations are daily open-to-close log returns \(\xi_{s,j}=\log(C_{s,j}/O_{s,j})\), where \(O_{s,j}\) and \(C_{s,j}\) denote the opening and closing prices of asset \(j\) on day \(s\). Let \(\xi\in\mathbb R^d\) be the asset-return vector and let $x\in\mathcal{X}:=\{x\in\mathbb{R}_+^d:\sum_{i=1}^d x_i=1\}$ denote portfolio weights.

\begin{figure}[!htbp]
\centering
\includegraphics[width=0.95\textwidth]{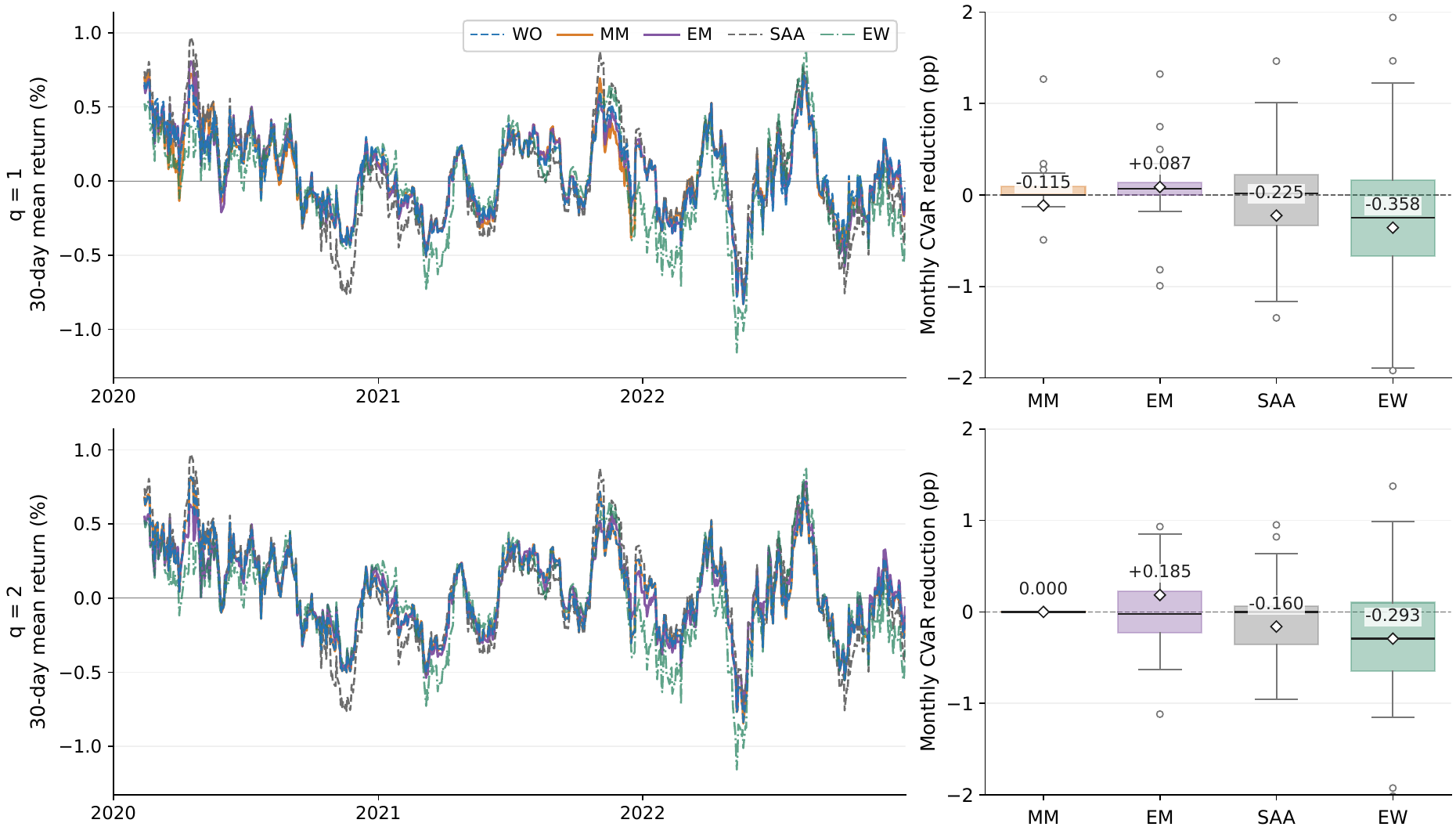}
\caption{\textbf{Out-of-sample portfolio performance under joint parameter selection.} The left panels show 30-day moving averages of realized returns. The solid gray lines mark zero average return. The right panels show monthly reductions in 95\% CVaR in percentage points (pp), calculated as WO minus each method. Values above the dashed horizontal lines indicate lower monthly CVaR than WO. Boxes span the interquartile range, with a line at the median. Whiskers reach the outermost observations within 1.5 interquartile ranges of the box. Open circles mark more extreme values. Diamonds and labels give means over all 36 months, including observations outside the displayed range.}\label{fig:portfolio_joint_oos}
\end{figure}

\begin{figure}[!htbp]
\centering
\includegraphics[width=0.95\textwidth]{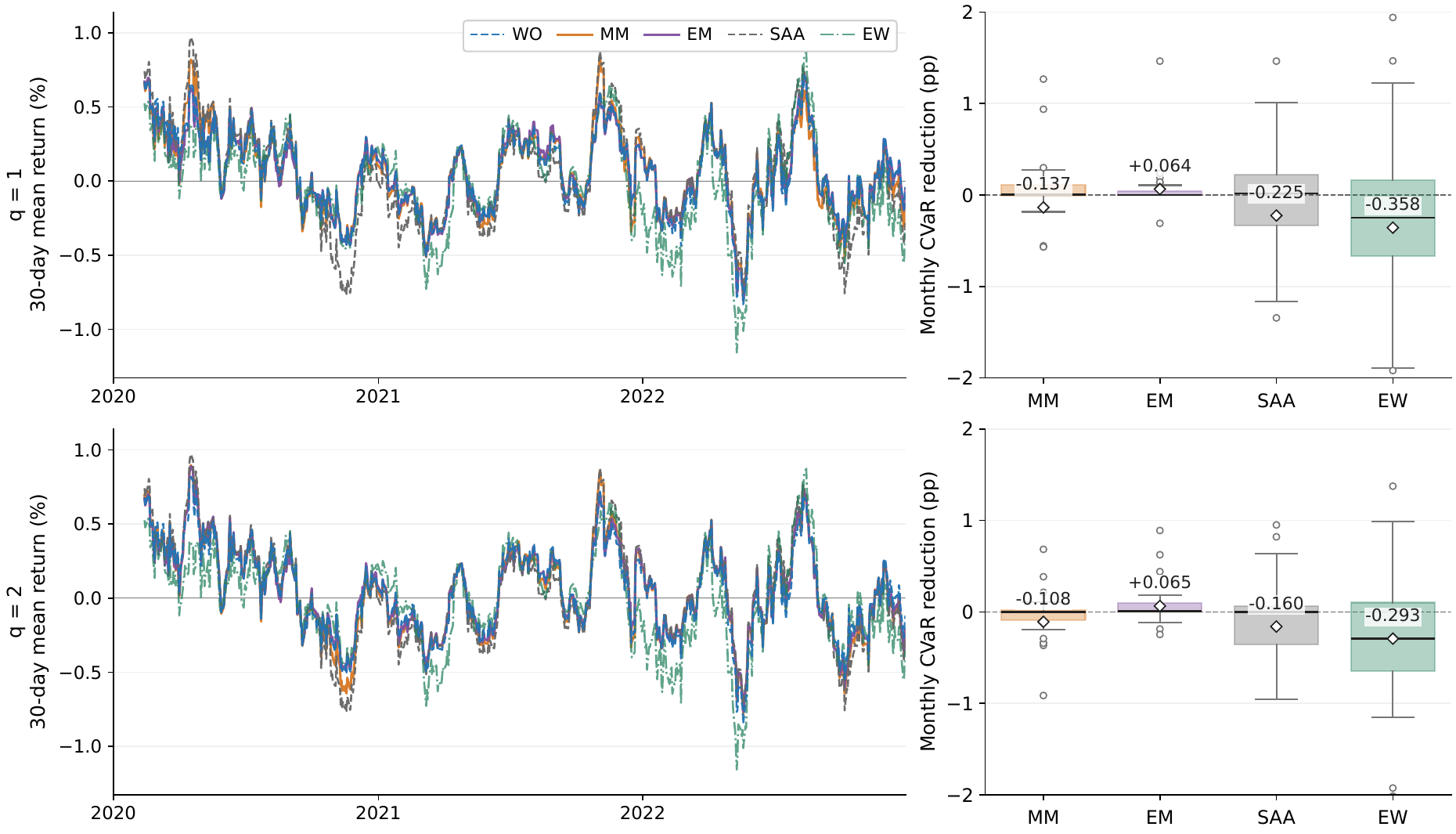}
\caption{\textbf{Value of moment information under a fixed Wasserstein radius.} The return curves and CVaR boxplots follow the conventions of Figure~\ref{fig:portfolio_joint_oos}. WO, MM, and EM share the WO-selected Wasserstein radius \ensuremath{\varepsilon_{\rm WO}^*(q)}.}\label{fig:portfolio_common_epsilon_oos}
\end{figure}

We measure portfolio return by $x^\top \xi$. The SAA and equally weighted (EW) portfolios serve as non-DRO benchmarks in Figures~\ref{fig:portfolio_joint_oos} and~\ref{fig:portfolio_common_epsilon_oos}. Following \citet{mohajerin2018data}, the model employs a risk-averse objective that combines expected loss with tail risk measured by conditional value-at-risk (CVaR):
\begin{equation}
\min_{x \in \mathcal{X}} \sup_{\mathbb{P} \in \mathcal{P}_{\varepsilon,\delta}(\mathbb{P}_N)} \left\{ \mathbb{E}_{\mathbb{P}}[-x^\top\xi] + \rho_{\mathrm R} \times \operatorname{CVaR}_\alpha^{\mathbb{P}}(-x^\top\xi) \right\},
\end{equation}
where $\rho_{\mathrm R} \ge 0$ is the risk-aversion coefficient and \ensuremath{\alpha\in(0,1)} is the confidence level. We set $\rho_{\mathrm R}=0.5$ and $\alpha=0.95$. For computation, we introduce the CVaR threshold \ensuremath{t\in\mathbb R} and use the loss
\[
f_{x,t}(\xi)=-x^\top\xi+\rho_{\mathrm R}t+\frac{\rho_{\mathrm R}}{1-\alpha}[-x^\top\xi-t]_+.
\]
Minimizing its worst-case expectation over \ensuremath{(x,t)} recovers the same optimal value.

\textbf{Parameter selection.}
We use two selection rules to assess whether any reduction in tail risk persists at a common Wasserstein radius. In both cases, we minimize the mean next-day loss \(f_{x,t}\) over the 2017--2019 validation period. Under joint selection, we tune \ensuremath{(\varepsilon,\delta)} for MM and EM and \ensuremath{\varepsilon} for WO. In the fixed-radius comparison, all three DRO specifications use the WO-selected radius \ensuremath{\varepsilon_{\rm WO}^*(q)}, while MM and EM tune only \ensuremath{\delta}. For each ground norm, we use 24 base Wasserstein radii in \([0,0.15]\), the smallest positive value being \(10^{-6}\).
For each \ensuremath{\varepsilon>0}, we set \ensuremath{\delta=\gamma\varepsilon}. The base grid for \ensuremath{\gamma} is \ensuremath{\{0,0.5\}} for MM.  For EM, because the moment norm scales mean shifts by \(\hat\Sigma^{-1/2}\), the validation-calibrated grids are \ensuremath{\{0,45.20,90.41\}} for \ensuremath{q=1} and \ensuremath{\{0,48.28,96.56\}} for \ensuremath{q=2}, rounded to two decimal places. The joint search also includes additional values of \ensuremath{\delta} in \ensuremath{{[5\times10^{-6},0.05]}} for MM and \ensuremath{[2.5\times10^{-4},1.5]} for EM, depending on \ensuremath{q} and \ensuremath{\varepsilon}. The selected radii remain fixed throughout the test period.

\textbf{Out-of-sample performance.} Figure~\ref{fig:portfolio_joint_oos} shows closely aligned 30-day moving-average return paths for WO, MM, and EM over 2020--2022. Under joint selection, EM reduces monthly CVaR by an average of \(0.087\) percentage points for \ensuremath{q=1} and \(0.185\) for \ensuremath{q=2}. The latter mean largely reflects the November 2021 reduction of 6.421 percentage points, which falls outside the plotted range. For MM, average monthly CVaR is higher than for WO at \ensuremath{q=1}. At \ensuremath{q=2}, the MM box is indistinguishable from the zero line because all 36 monthly differences are close to zero. EM also attains a lower full-period CVaR than WO under both ground norms. One possible explanation is that EM accounts for comovement in asset returns when restricting shifts in the mean vector.

\textbf{Value of moment information.}  Figure~\ref{fig:portfolio_common_epsilon_oos} shows that the reduction in tail risk persists when the Wasserstein radius is held fixed at the WO-selected value \(\varepsilon=\varepsilon_{\rm WO}^*(q)\). At the common radius, the return paths of WO, MM, and EM remain close. EM reduces monthly CVaR relative to WO by an average of \(0.064\) percentage points for \ensuremath{q=1} and \(0.065\) for \ensuremath{q=2}. For MM, average monthly CVaR increases relative to WO by \(0.137\) and \(0.108\) percentage points, respectively. In November 2021, MM's CVaR exceeded that of WO by 6.756 and 2.570 percentage points, respectively. Both observations fall outside the displayed range. EM also achieves a higher full-period mean return than WO under both ground norms. Thus, at the common WO-selected radius, EM exhibits a more favorable empirical return--risk tradeoff on this data set. Moreover, under both ground norms and both selection schemes, EM yields a lower average next-day objective loss \(f_{x,t}\) than WO at the fitted CVaR threshold.

\subsection{Binary Classification}\label{subsec:smooth_reproduction_computation}

We next study the predictive performance of robust logistic regression in the \(1\)-Wasserstein setting with \(q=2\). Following the simulation designs of~\citet{sur2019modern} and~\citet{zhao2022asymptotic}, we generate a baseline data set of 600 independent observations with 20 features. For each observation, we draw \(\xi_i\sim\mathcal N(0,\Sigma_0)\), where \((\Sigma_0)_{jk}=0.5^{|j-k|}\). Conditional on the features, the labels \ensuremath{y_i\in\{-1,+1\}} are sampled independently using a coefficient vector \ensuremath{\beta_0\in\mathbb R^{20}} according to
\[
\mathbb P(y_i=+1\mid\xi_i)=(1+\exp(-\beta_0^\top\xi_i))^{-1}.
\]
The nonzero entries of \(\beta_0\) occur at coordinates \(\{1,3,5,7,10,13,16,19\}\) and alternate in sign. We scale \ensuremath{\beta_0} so that \(\beta_0^\top\Sigma_0\beta_0=5\).

Let \ensuremath{a\in\mathbb R^{20}} and \ensuremath{b\in\mathbb R} denote the regression coefficients and intercept, respectively. Write \(x=(a^\top,b)^\top\) and define the signed observations \(z_i=y_i(\xi_i^\top,1)^\top\). The Wasserstein and moment constraints apply to distributions of \ensuremath{z\in\mathbb R^{21}}. Let \(\mathbb P_N\) denote the empirical distribution of these signed observations. For MM and EM, the empirical model~\eqref{eq:obj of DRO} becomes
\begin{equation*}
\min_x\sup_{\mathbb P\in\mathcal P_{\varepsilon,\delta}(\mathbb P_N)}
\mathbb E_{\mathbb P}\bigl[\log\bigl(1+\exp(-x^\top z)\bigr)\bigr].
\end{equation*}
 The fitted classifier predicts a positive label when the estimated probability \ensuremath{(1+\exp(-(a^\top\xi+b)))^{-1}} is at least \ensuremath{0.5}. We evaluate predictive performance using test logistic loss, classification accuracy, and the area under the ROC curve (AUC).

\textbf{Parameter selection.} We randomly assign half of the observations in each class to the training set and the rest to the test set. Each set contains 151 positive and 149 negative observations. We repeat this procedure 20 times, using the same splits for WO, MM, and EM.   For each split, five-fold cross-validation on the training set determines the radii that minimize the mean validation logistic loss for each model. Each model is then refitted on the full training set and evaluated on the corresponding test set.
The initial Wasserstein-radius grid for MM and EM is $\{c10^k:c\in\{1,2,5\},\ k=-6,\ldots,2\}\cap[2\times10^{-6},200]$. Initial moment grids are $\{10^k:k=-8,\ldots,2\}$ for MM and $\{10^k:k=-7,\ldots,3\}$ for EM, followed by local grid refinement.

\begin{figure}[!htbp]
\centering
\includegraphics[width=0.98\textwidth]{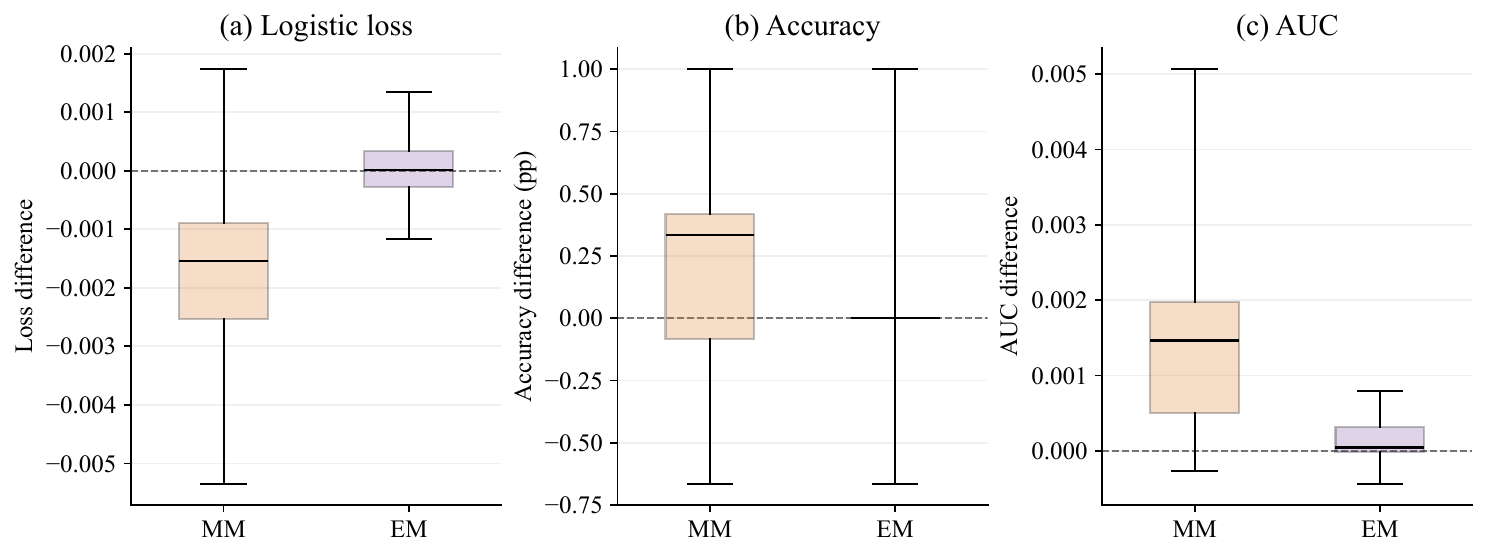}
\caption{\textbf{Paired classification performance differences relative to WO.} Each boxplot summarizes 20 paired differences, computed as MM or EM minus WO on the same split. Boxes span the middle 50\% of differences, with a black line at the median. Whiskers extend to the minimum and maximum. Dashed lines mark zero difference. Accuracy differences are in percentage points.}\label{fig:r9_classification_distributions}
\end{figure}

\textbf{Out-of-sample performance.} Figure~\ref{fig:r9_classification_distributions} reports paired differences in test logistic loss, accuracy, and AUC relative to WO across the 20 splits. Negative loss differences and positive accuracy and AUC differences favor the corresponding moment specification. MM achieves lower test logistic loss than WO on 19 of the 20 splits. EM and WO have similar mean test losses. In panel (b), EM and WO have identical accuracy on 17 splits, so the EM box collapses to a line at zero. Both moment specifications achieve slightly higher average accuracy and AUC than WO.

\begin{figure}[!htbp]
\centering
\includegraphics[width=0.98\textwidth]{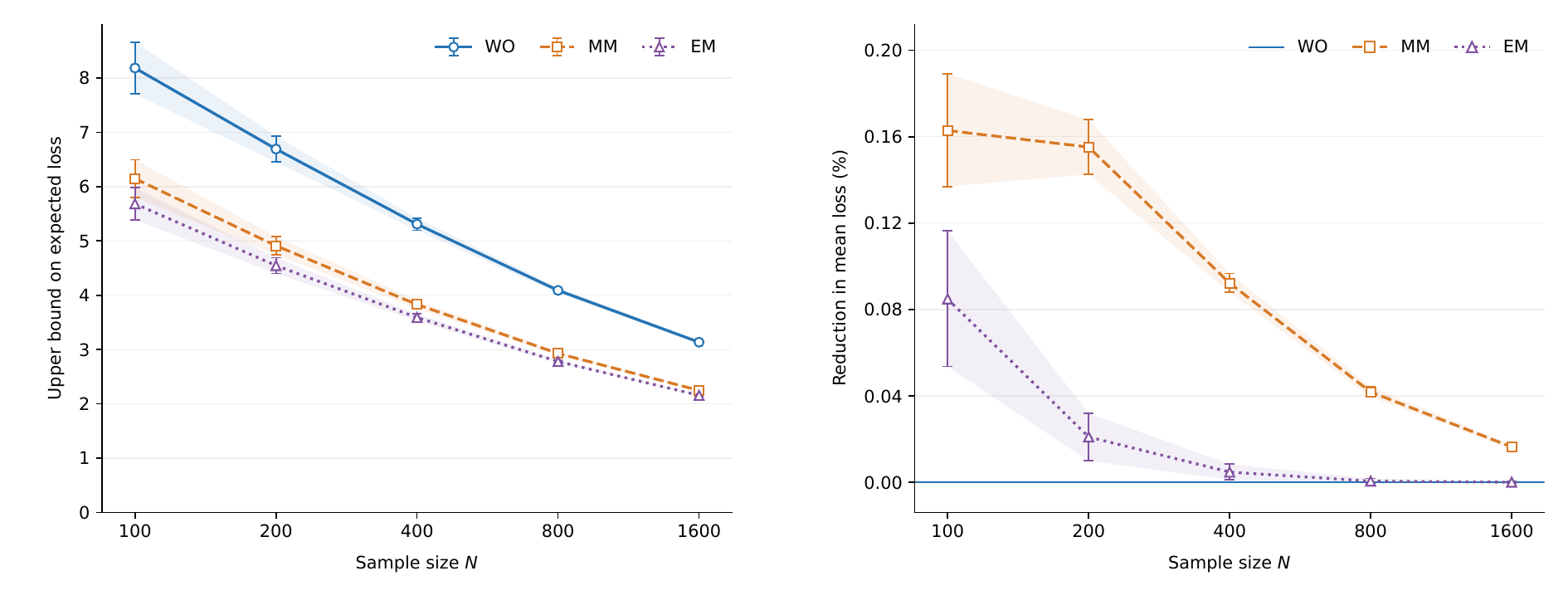}
\caption{\textbf{Tighter mean upper bounds and lower mean population loss relative to WO.} The training sample size doubles between successive markers. The left panel shows the mean upper bound on expected logistic loss across 100 replications. Each bound is evaluated at the corresponding method's fitted classifier. The right panel shows the percentage reduction in mean expected logistic loss relative to WO. Markers above the horizontal zero line indicate lower mean expected loss than WO. Error bars show pointwise 95\% confidence intervals. Shading connects their endpoints.}\label{fig:classification_mge_sample_size}
\end{figure}

\textbf{Expected loss and its upper bound.} We next examine how first-order moment information affects expected logistic loss and its upper bound.  For each \(N\in\{100,200,400,800,1{,}600\}\), we draw 100 independent training samples from the baseline distribution. All three methods use the same training sample in each replication. For each fitted classifier, we evaluate its expected logistic loss under the data-generating distribution by numerical integration and refer to this quantity as the population loss. Figure~\ref{fig:classification_mge_sample_size} shows the mean upper bounds and the percentage reductions in mean expected loss relative to WO. We use data-driven training radii to fit the classifiers and theoretically calibrated radii to evaluate the upper bounds. Within each replication, the three bounds share the same Wasserstein radius and approximation error term \(\epsilon_N^\dagger\).  The bounds for MM and EM follow from the uniform guarantee in Theorem~\ref{thm:unified_empirical_uniform}. For WO, the coefficient is \(B_{\mathrm W}(f_x)=\|x\|_2\).

At each of the five sample sizes, both MM and EM yield a tighter mean upper bound and a lower mean population loss than WO. Across these ten comparisons with WO, the mean upper bound falls by 24.9\% to 32.4\%. The reductions in mean population loss are smaller, reaching 0.163\% at most. The pointwise 95\% confidence intervals for the loss reductions exclude zero except for EM at \ensuremath{N=800} and \ensuremath{N=1{,}600}. To check the MGE criterion in Theorem~\ref{prop:Strictly improvement condition}, we hold the WO classifier fixed in each replication. At the evaluation radii, both MM and EM satisfy the strict improvement condition and yield smaller regularization coefficients than WO in all 500 replications (100 per sample size). When each method fits its own classifier, both composite models also yield a lower computed upper bound than WO in all 500 replications.

\textbf{A signal in a low-variance direction.} EM restricts mean shifts more tightly in directions of lower variance. To examine the predictive value of this restriction, we let the probability of a positive label depend on the difference between two highly correlated features. In the 20-dimensional feature space, we set \ensuremath{\Sigma_{\rm X}=I_{20}+r_{\rm X}(e_1e_2^\top+e_2e_1^\top)} with \ensuremath{r_{\rm X}=0.9}, and let
\[
\beta_0=\sqrt{\frac{5}{2(1-r_{\rm X})}}(e_1-e_2).
\]
For each replication, independent feature vectors \ensuremath{\xi_i\sim\mathcal N(0,\Sigma_{\rm X})} are drawn and labels are sampled with \ensuremath{\mathbb P(y_i=+1\mid\xi_i)=(1+\exp(-\beta_0^\top\xi_i))^{-1}}. The difference between these features has variance 0.2, while \ensuremath{\beta_0^\top\Sigma_{\rm X}\beta_0=5} keeps the signal strength unchanged.

\begin{figure}[!htbp]
\centering
\includegraphics[width=0.98\textwidth]{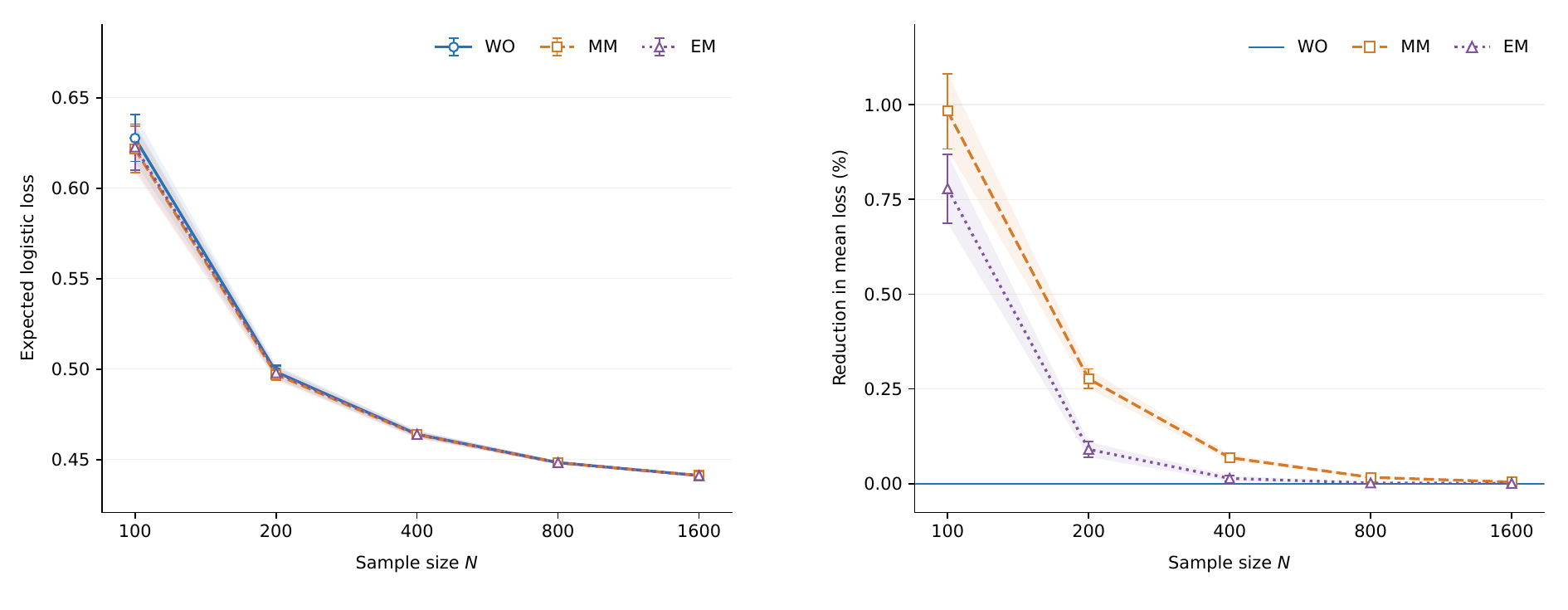}
\caption{\textbf{Logistic loss across sample sizes with a sparse contrast signal.} The left panel shows mean expected logistic loss over 100 replications per sample size. The right panel shows its percentage reduction relative to WO. Markers above the horizontal zero line indicate lower mean expected loss than WO. As in Figure~\ref{fig:classification_mge_sample_size}, the sample size doubles between successive markers. Error bars and shading show pointwise 95\% confidence intervals.}\label{fig:classification_em_mixed_direction}
\end{figure}

Figure~\ref{fig:classification_em_mixed_direction} shows that, with the signal in a low-variance direction, both MM and EM have lower mean expected loss than WO at all five sample sizes. At \ensuremath{N=100}, the estimated reduction for EM rises from 0.085\% in Figure~\ref{fig:classification_mge_sample_size} to 0.779\%.  The gains diminish as the sample size increases. The 95\% confidence interval for EM includes zero at \ensuremath{N=800}. These results illustrate the potential value of ellipsoidal moment constraints when the signal lies in a low-variance direction.

\textbf{Algorithmic performance.} We now examine how solution time grows with the training sample size and how much Anderson acceleration reduces it. We then assess the ergodic convergence of RG-PDS.

\begin{figure}[!htbp]
\centering
\includegraphics[width=0.98\textwidth]{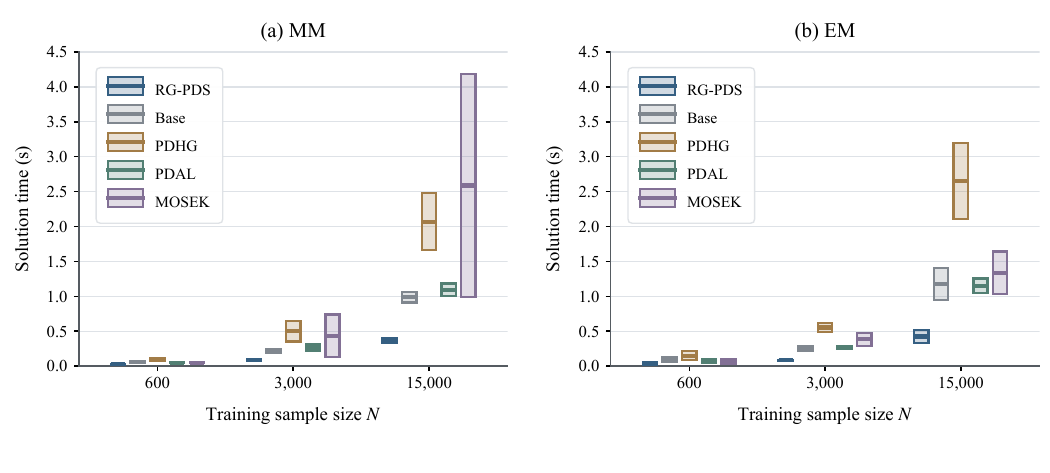}
\caption{\textbf{Solution time as the training sample size increases, with 20 features.} The horizontal segment in each rectangle marks the mean solution time across five independent instances. Rectangles extend one sample standard deviation above and below the mean.}\label{fig:r9_scale_time}
\end{figure}

\textit{Computation time.} For these experiments, we return to the original covariance and sparse-signal specification. We consider MM and EM instances with \(N\in\{600,3{,}000,15{,}000\}\), \(q=2\), \(\varepsilon=0.2\), and \(\delta=0.01\). All methods use common absolute primal--dual gap and feasibility tolerances of \(10^{-6}\) and \(10^{-8}\), respectively. Figure~\ref{fig:r9_scale_time} reports solution times for MM and EM. For each method and sample size, we average three runs on each of five independent instances. We then compute the mean and sample standard deviation of the five averages.

RG-PDS has the shortest mean solution time in all six configurations (three sample sizes under MM and EM). The reductions range from approximately 43\% to 69\% relative to PDAL, the fastest external first-order benchmark. Relative to MOSEK, mean solution time falls by about 40\% at \(N=600\) and by 85.7\% for MM and 68.2\% for EM at \(N=15{,}000\). Compared with Base, which omits Anderson acceleration, RG-PDS reduces mean solution time by approximately 51\% to 66\%. Its mean solution time is lower on all 30 paired instances. For EM at the largest sample size, RG-PDS achieves an approximately 2.8-fold speedup over Base.
\begin{figure}[!htbp]
\centering
\includegraphics[width=0.98\textwidth]{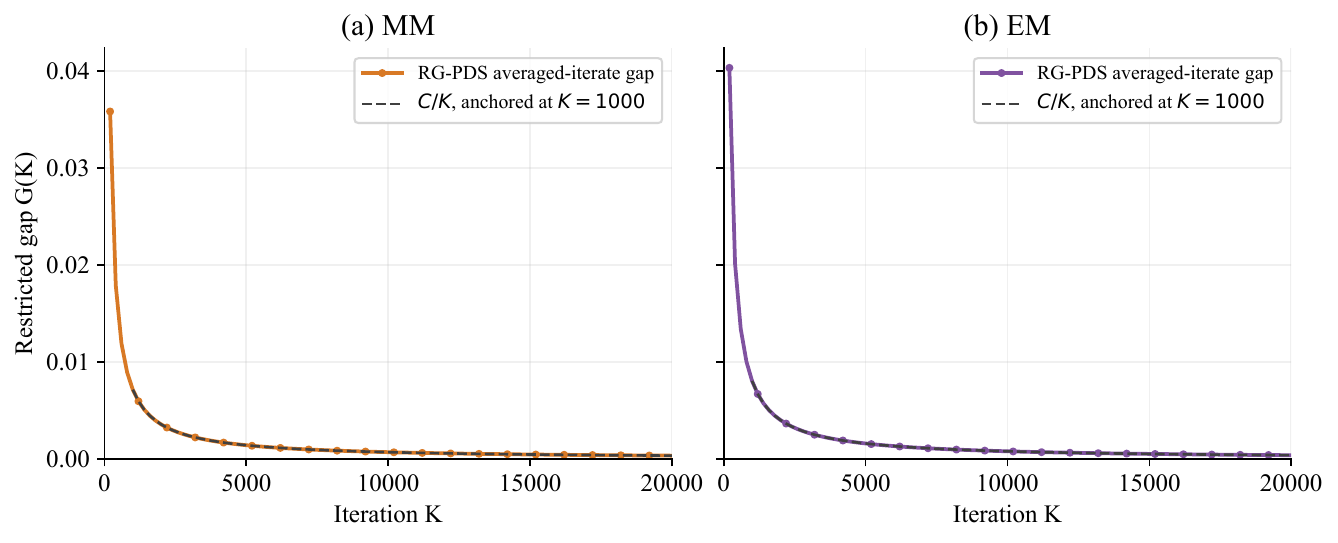}
\caption{\textbf{Ergodic gap of RG-PDS for $q=2$.} Solid curves connect values of the numerical upper bound on \ensuremath{G(K)} recorded every 200 iterations. Circles highlight every fifth point, starting at \ensuremath{K=200}. In each panel, the dashed \ensuremath{C/K} curve starts at the plotted value at \ensuremath{K=1{,}000}. Both experiments use \ensuremath{\varepsilon=0.2} and \ensuremath{\delta=0.01}.}\label{fig:r9_classification_ergodic_rate}
\end{figure}
\textit{Ergodic convergence.} We run RG-PDS for 20,000 iterations on two fixed problems, one for MM and one for EM, using the original 600 observations. The vertical axis shows a numerical upper bound on \ensuremath{G(K)=\mathcal G_{\mathcal C_{\mathcal B}}(\bar\zeta_K)}, the restricted primal--dual gap in \eqref{eq:rgpds_restricted_gap} evaluated at the average of the first $K$ accepted iterates. The comparison set $\mathcal C_{\mathcal B}$, defined in Corollary~\ref{ec:cor:rgpds_logistic_domain}, is bounded and contains a saddle point. Figure~\ref{fig:r9_classification_ergodic_rate} shows that doubling the iteration count approximately halves the plotted upper bound on the gap in both panels, consistent with the $\mathcal O(1/K)$ ergodic rate in Theorem~\ref{thm:smooth_global}.

\section{Conclusions}\label{sec:conclusion}
This paper studies composite DRO intersecting a Wasserstein ball with first-order moment constraints under both the Gaussian and empirical models. We establish out-of-sample optimality-gap bounds of \(\mathcal O_{\mathbb P}(N^{-1/2})\) in the Gaussian model and \(\tilde{\mathcal O}(N^{-1/2})\) in the empirical model, and show that the \(N^{-1/2}\) rate is tight, up to logarithmic factors in the empirical model. Furthermore, two infimal-convolution representations clarify how moment constraints reshape worst-case distributions and sharpen regularization bounds. A central implication is that the value of moment information depends jointly on the robustness cost ratio and the geometry of the loss function. In the Gaussian \ensuremath{2}-Wasserstein model and the empirical \(1\)-Wasserstein model, the MGE index characterizes when composite optimality-gap bounds strictly improve upon their Wasserstein counterparts, revealing that sufficiently loose moment constraints or losses with balanced maximal gradients yield no bound improvement.

Computationally, first-order moment constraints preserve the finite-recession saddle-point structure of the empirical \(1\)-Wasserstein model, for which we develop Anderson-accelerated RG-PDS with saddle-point convergence and an \(\mathcal O(1/K)\) ergodic restricted primal--dual gap rate. Portfolio and classification experiments confirm that moment constraints can tighten risk bounds and improve out-of-sample performance relative to standard Wasserstein DRO, while RG-PDS attains the lowest mean solution time across all tested benchmarks. Future research could incorporate higher-order moment constraints while preserving computational tractability, and extend the analysis and splitting algorithms to nonconvex losses and general \(p\)-Wasserstein metrics. In addition, generalizing composite Wasserstein--moment DRO to multistage decision problems would accommodate sequential optimization under evolving distributional and moment information.

\section*{Funding}
This research was supported by the National Natural Science Foundation of China [Grants 72394363/72394360].

\section*{Code and Data Disclosure}
The ZIP archive submitted separately through ScholarOne contains the RG-PDS and benchmark code, the scripts generating the synthetic data and running the numerical experiments, and the archived results. The accompanying README documents the software and solver requirements and provides instructions for replicating all numerical figures and tables in the main paper and electronic companion. Because the historical equity prices used in the portfolio selection experiments are obtained from a third-party source and are not redistributed in the archive, the README also provides instructions for obtaining them from Nasdaq Historical Quotes (\url{https://www.nasdaq.com/market-activity/quotes/historical}).

\bibliographystyle{abbrvnat}
\renewcommand{\bibsection}{\section*{\refname}\addcontentsline{toc}{section}{\refname}}
\bibliography{references}

\clearpage
\appendix
\section*{Electronic Companion}
\addcontentsline{toc}{section}{Electronic Companion}

\setcounter{equation}{0}
\setcounter{table}{0}
\setcounter{lemma}{0}
\setcounter{proposition}{0}
\setcounter{corollary}{0}
\renewcommand{\theequation}{EC.\arabic{equation}}
\renewcommand{\thetable}{EC.\arabic{table}}
\renewcommand{\thelemma}{EC.\arabic{lemma}}
\renewcommand{\theproposition}{EC.\arabic{proposition}}
\renewcommand{\thecorollary}{EC.\arabic{corollary}}
\renewcommand{\theHequation}{EC.\arabic{equation}}
\renewcommand{\theHtable}{EC.\arabic{table}}
\renewcommand{\theHlemma}{EC.\arabic{lemma}}
\renewcommand{\theHproposition}{EC.\arabic{proposition}}
\renewcommand{\theHcorollary}{EC.\arabic{corollary}}

\section{Proofs for Section~\ref{sec:robust_regularization_and_guarantee}}\label{ec:sec:section2_proofs}
\subsection{Proofs for Section~\ref{subsec:unified_regularization}}\label{ec:sec:unified_regularization_proofs}

\subsubsection{Proof of Proposition~\ref{prop:regularization bound}}
\begin{proof}
Fix \ensuremath{\mathfrak m\in\{\mathrm C,\mathrm G\}}, \ensuremath{\mathbb P\in\mathcal A_{\mathfrak m}}, \ensuremath{\beta\in\mathbb R^d}, and \ensuremath{x\in\mathcal X}. Decompose the loss into a linear term and a Lipschitz residual. Kantorovich--Rubinstein duality and the dual-norm inequality yield
\[ \begin{aligned} \mathbb E_{\mathbb P}[f_x]-\mathbb E_{\mathbb Q}[f_x] &=\mathbb E_{\mathbb P}[f_x-\langle\beta,\cdot\rangle]-\mathbb E_{\mathbb Q}[f_x-\langle\beta,\cdot\rangle]+\langle\beta,\Delta\rangle\\ &\le\rho(\beta;f_x)W_1(\mathbb P,\mathbb Q)+\omega_g(\beta)g(\Delta)\\ &\le\varepsilon\|f_x-\langle\beta,\cdot\rangle\|_{\rm Lip}+\delta\omega_g(\beta). \end{aligned} \]
Here, \ensuremath{W_1\le W_p\le\varepsilon} and \ensuremath{g(\Delta)\le\delta}. Taking the supremum over \ensuremath{\mathbb P\in\mathcal A_{\mathfrak m}}, dividing by \ensuremath{\varepsilon}, and minimizing over \ensuremath{\beta} gives
\[ \bar{\mathcal R}^{\mathfrak m}_{\mathbb Q,p}(\varepsilon,\delta;f_x)\le\inf_{\beta\in\mathbb R^d}\{\rho(\beta;f_x)+\gamma\omega_g(\beta)\}=B_g(f_x,\gamma). \]
Nominal feasibility, \ensuremath{\mathbb Q\in\mathcal A_{\mathfrak m}}, gives nonnegativity. Choosing \ensuremath{\beta=0} yields \ensuremath{B_g(f_x,\gamma)\le\rho(0;f_x)=B_{\mathrm W}(f_x)}.

For MM, \ensuremath{\ell_\infty}/\ensuremath{\ell_1} duality gives \ensuremath{\omega_g(\beta)=\|\beta\|_1}. For EM, substituting \ensuremath{u=\hat\Sigma^{1/2}z} in the dual-norm definition gives \ensuremath{\omega_g(\beta)=\|\hat\Sigma^{1/2}\beta\|_2}.
Finally, \ensuremath{\rho(\beta;-f_x)=\rho(-\beta;f_x)} and the evenness of \ensuremath{\omega_g} imply \ensuremath{B_g(-f_x,\gamma)=B_g(f_x,\gamma)} by the substitution \ensuremath{\beta\mapsto-\beta}.
\end{proof}

\subsubsection{Proof of Corollary~\ref{cor:exact_w1_regularization}}
\paragraph{General budget duality.}
Let $\mathfrak P$ be a convex set of admissible probability models. Let $\mathcal L:\mathfrak P\to\mathbb R$ and $M:\mathfrak P\to\mathbb R^r$ be affine, let $c:\mathfrak P\to\mathbb R_+$ be convex, and let $\mathcal B\subseteq\mathbb R^r$ be nonempty, compact, and convex. Write $\sigma_{\mathcal B}(v):=\sup_{b\in\mathcal B}\langle v,b\rangle$ for its support function, and define the perturbation value function
\begin{equation}\label{ec:eq:general_budget_perturbation}
\Phi(s,z):=\sup\{\mathcal L(\mathbb P):\mathbb P\in\mathfrak P,\ c(\mathbb P)\le s,\ M(\mathbb P)-z\in\mathcal B\}.
\end{equation}

\begin{proposition}[Budget duality under affine moment restrictions]\label{prop:recession_budget_duality}
Fix \ensuremath{\varepsilon>0} and let \ensuremath{V:=\Phi(\varepsilon,0)} denote the original constrained value. If the perturbation value function \ensuremath{\Phi} is finite on a neighborhood of \ensuremath{(\varepsilon,0)}, then the exact dual representation is
\begin{equation}\label{ec:eq:general_budget_dual}
V=\min_{\lambda\ge0,\,v\in\mathbb R^r}\Biggl\{\varepsilon\lambda+\sigma_{\mathcal B}(v)+\sup_{\mathbb P\in\mathfrak P}\bigl[\mathcal L(\mathbb P)-\lambda c(\mathbb P)-\langle v,M(\mathbb P)\rangle\bigr]\Biggr\}.
\end{equation}
The minimum is attained at finite multipliers. The first dual variable corresponds to the transportation budget and the second to the affine moment restriction.
\end{proposition}

\begin{proof}[Proof of Proposition~\ref{prop:recession_budget_duality}]
Convexity of $\mathfrak P$, affinity of $\mathcal L$ and $M$, convexity of $c$, and convexity of $\mathcal B$ show that $\Phi$ is concave. Since it is finite on a neighborhood of $(\varepsilon,0)$, it has a finite supergradient $(\lambda,v)$ there. Monotonicity in the transportation budget gives $\lambda\ge0$. Thus
\begin{equation}\label{ec:eq:recession_budget_supergradient}
\Phi(s,z)\le V+\lambda(s-\varepsilon)+\langle v,z\rangle
\end{equation}
throughout the effective domain. For any $\mathbb P\in\mathfrak P$ and $b\in\mathcal B$, the model $\mathbb P$ is feasible in \eqref{ec:eq:general_budget_perturbation} at $(s,z)=(c(\mathbb P),M(\mathbb P)-b)$. Hence \eqref{ec:eq:recession_budget_supergradient} implies
\begin{equation*}
\varepsilon\lambda+\langle v,b\rangle+\mathcal L(\mathbb P)-\lambda c(\mathbb P)-\langle v,M(\mathbb P)\rangle\le V.
\end{equation*}
Taking the supremum over $\mathbb P$ and $b\in\mathcal B$  shows that the displayed dual objective evaluated at the supergradient does not exceed the primal value. Weak duality shows that every feasible multiplier pair gives a dual value no smaller than the primal value. Therefore equality holds at the supergradient, which proves both strong duality and finite multiplier attainment.
\end{proof}
\begin{proof}[Proof of Corollary~\ref{cor:exact_w1_regularization}]
For a fixed \(x\), Assumptions~\ref{ass:smoothness} and~\ref{ass:convex_uncertainty} make \(f_x\) finite, convex, and Lipschitz. Under the remaining conditions of the corollary, the upper bound in Proposition~\ref{prop:regularization bound} is exact for \ensuremath{\mathfrak m=\mathrm C}.
\begin{equation}\label{eq:exact_convex_robust_regularization}
\bar{\mathcal R}^{\mathrm C}_{\mathbb Q,1}(\varepsilon,\delta;f_x)=B_g(f_x,\gamma).
\end{equation}
Set \ensuremath{\mathfrak P=\mathcal P_1(\mathbb R^d)}, \ensuremath{c(\mathbb P)=W_1(\mathbb P,\mathbb Q)}, \ensuremath{\mathcal L(\mathbb P)=V_{\mathbb P}(x)}, \ensuremath{M(\mathbb P)=\mathbb E_{\mathbb P}\xi-\mathbb E_{\mathbb Q}\xi} and \ensuremath{\mathcal B_\delta=\{u:g(u)\le\delta\}}. Translating \ensuremath{\mathbb Q} by \ensuremath{z} gives a feasible law in~\eqref{ec:eq:general_budget_perturbation} whenever \ensuremath{\|z\|<s}. The Lipschitz bound gives \ensuremath{\Phi(s,z)\le V_{\mathbb Q}(x)+s\|f_x\|_{\rm Lip}}. Since mixing couplings proves convexity of \ensuremath{c}, Proposition~\ref{prop:recession_budget_duality} applies even at \ensuremath{\delta=0}.

Fix $\beta\in\mathbb R^d$ and set $h_{\beta}=f_x-\langle \beta,\cdot\rangle$. The residual \ensuremath{h_\beta} is convex and Lipschitz with modulus \ensuremath{\rho(\beta;f_x)}. For \ensuremath{\lambda\ge0}, define the penalized residual gain
\[
S_{\lambda,\beta}(\xi):=\sup_{z\in\mathbb R^d}\{h_{\beta}(z)-h_{\beta}(\xi)-\lambda\|z-\xi\|\}.
\]
For \ensuremath{\lambda\ge\rho(\beta;f_x)}, the pointwise supremum is zero by Lipschitz continuity and equality at \ensuremath{z=\xi}. Coupling gives the same distributional supremum at \ensuremath{\mathbb Q}.

Otherwise choose \ensuremath{q\in\partial h_\beta(z_0)} and a unit vector \ensuremath{u} with \ensuremath{q^\top u=\|q\|_*>\lambda}. Such a pair exists because the subgradient inequality in both directions identifies the Lipschitz modulus with the supremum of the dual subgradient norms. At \ensuremath{z=z_0+tu} the gain is at least \ensuremath{h_\beta(z_0)-h_\beta(\xi)-\lambda\|z_0-\xi\|+t(\|q\|_*-\lambda)}. This diverges pointwise and in expectation, using \ensuremath{\mathbb P=\delta_{z_0+tu}} and \ensuremath{\mathbb Q\in\mathcal P_1(\Xi)}. Thus
\[ \begin{aligned} \sup_{\mathbb P\in\mathcal P_1(\mathbb R^d)} \{\mathbb E_{\mathbb P}[h_\beta]-\mathbb E_{\mathbb Q}[h_\beta]-\lambda W_1(\mathbb P,\mathbb Q)\} =\mathbb E_{\mathbb Q}[S_{\lambda,\beta}(\xi)] =\begin{cases} 0,&\lambda\ge\rho(\beta;f_x),\\ +\infty,&0\le\lambda<\rho(\beta;f_x). \end{cases} \end{aligned} \]

The support of \ensuremath{\mathcal B_\delta} contributes \ensuremath{\delta\omega_g(\beta)}. Minimizing first over \ensuremath{\lambda} gives \ensuremath{\lambda=\rho(\beta;f_x)}, and minimizing over \ensuremath{\beta} yields the composite identity.  For \ensuremath{\mathbb Q=\mathbb P_N}, the standard WDRO formula is given by \citet{gao2024wasserstein}.
\end{proof}

\subsection{Proofs for Section~\ref{subsec:Gaussian}}\label{ec:sec:Proofs of Sec 3.1} Throughout this subsection, the loss \ensuremath{f_x(\xi)=f(x,\xi)} satisfies Assumption~\ref{ass:smoothness}, and the ground norm is Euclidean.
\subsubsection[Reformulation of the Gaussian model]{Reformulation of the Gaussian model}
\begin{proof} For every \ensuremath{\Sigma\succeq0}, the random vector \ensuremath{\hat\mu+\Delta+\Sigma^{1/2}Z}, where \ensuremath{Z\sim\mathcal N(0,I_d)}, has distribution \ensuremath{\mathcal N(\hat\mu+\Delta,\Sigma)}. Lipschitz continuity gives \ensuremath{|f(x,\xi)|\le |f(x,0)|+L_{\mathcal F}\|\xi\|_2}, so its expected loss is finite and equals \ensuremath{\Phi_f(x;\hat\mu+\Delta,\Sigma)}. The Gaussian Wasserstein formula in Section~\ref{subsec:Gaussian} and the mean constraint identify its feasibility exactly with the constraints in~\eqref{eq:gaussian_reformulation_value}. Taking the supremum over all Gaussian means and covariances proves the reformulation.
\end{proof}

\subsubsection{Proof of Proposition~\ref{prop:gaussian_pointwise_guarantee}}\label{sec:ec_gaussian_radius_calibration}
\begin{proof} Set $n:=N-1$ and $t:=\sqrt{2\log(2/\eta_W)}$. Since \ensuremath{N\ge d+1}, we have \ensuremath{n\ge d}. The sample covariance has the law of \ensuremath{\Sigma_0^{1/2}C\Sigma_0^{1/2}} with \ensuremath{C=H^\top H/N} for an \ensuremath{n\times d} standard Gaussian matrix \ensuremath{H}. By \citet[Corollary~5.35]{vershynin2012introduction}, with probability at least \ensuremath{1-\eta_W} all singular values of \ensuremath{H} differ from \ensuremath{\sqrt n} by at most \ensuremath{\sqrt d+t}. Since \ensuremath{1-\sqrt{1-1/N}\le1/N}, we obtain \ensuremath{\|C^{1/2}-I_d\|\le a_N:=(\sqrt d+t)/\sqrt N+1/N}. Coupling \ensuremath{U=\Sigma_0^{1/2}Z} and \ensuremath{V=\Sigma_0^{1/2}C^{1/2}Z} through \ensuremath{Z\sim\mathcal N(0,I_d)} yields
\[
\begin{aligned}d_{\rm B}(\Sigma_0^{1/2}C\Sigma_0^{1/2},\Sigma_0)\le\bigl(\mathbb E\|V-U\|_2^2\bigr)^{1/2}
=\|\Sigma_0^{1/2}(C^{1/2}-I_d)\|_{\rm F}
\le\bar\sigma\sqrt d\,a_N=s_N.\end{aligned}
\]
For MM, the Gaussian tail bound and a union bound over the \ensuremath{d} coordinates give \ensuremath{\Pr\{g(\hat\mu-\mu_0)>\delta_N\}\le\eta_M}. For EM, \ensuremath{Z_0=\sqrt N\,\Sigma_0^{-1/2}(\hat\mu-\mu_0)} is standard Gaussian. With probability at least \ensuremath{1-\eta_M}, Gaussian concentration \citep[Proposition~5.34]{vershynin2012introduction} gives \ensuremath{\|Z_0\|_2\le\sqrt d+\sqrt{2\log(1/\eta_M)}} and hence \ensuremath{g(\hat\mu-\mu_0)\le\bar\sigma\|Z_0\|_2/\sqrt{N\lambda_{\min}(\hat\Sigma)}\le\delta_N}. Thus \ensuremath{\mathcal E_N=\{d_{\rm B}(\hat\Sigma,\Sigma_0)\le s_N,\ g(\hat\mu-\mu_0)\le\delta_N\}} has probability at least \ensuremath{1-\eta_W-\eta_M}. On this event \ensuremath{W_2^2(\mathbb Q,\mathbb P_0)\le s_N^2+\kappa_g^2\delta_N^2=\varepsilon_N^2}.
Using the same realized norm \ensuremath{g} at both centers gives mutual feasibility. Feasibility of \ensuremath{\mathbb Q} at \ensuremath{\mathbb P_0}, Proposition~\ref{prop:regularization bound}, and \ensuremath{B_g(-f_x,\gamma_N)=B_g(f_x,\gamma_N)} yield both inequalities for every \ensuremath{x} on \ensuremath{\mathcal E_N}.
\end{proof}

\subsubsection{Proof of Theorem~\ref{thm:unified_gaussian_guarantee}}
\begin{proof} The proof of Proposition~\ref{prop:gaussian_pointwise_guarantee} establishes both inequalities simultaneously for all \ensuremath{x\in\mathcal X} on \ensuremath{\mathcal E_N}, with probability at least \ensuremath{1-\eta_W-\eta_M}. Applying the same argument to \ensuremath{-f_x} gives \ensuremath{V_{\mathbb Q}(x)-V_0(x)\le\varepsilon_N B_g(f_x,\gamma_N)}. Feasibility of \ensuremath{\mathbb P_0} at \ensuremath{\mathbb Q} and Proposition~\ref{prop:regularization bound} now give \ensuremath{0\le V_{\mathbb Q}^{\mathrm G}(x)-V_0(x)\le [V_{\mathbb Q}^{\mathrm G}(x)-V_{\mathbb Q}(x)]+\varepsilon_N B_g(f_x,\gamma_N)\le2\varepsilon_N B_g(f_x,\gamma_N)} on this event. For existence of minimizers, assume additionally that \ensuremath{\mathcal X} is nonempty and compact and \ensuremath{f(\cdot,\xi)} is continuous for every \ensuremath{\xi}. Then \ensuremath{M:=\max_{x\in\mathcal X}|f(x,0)|<\infty}, and \ensuremath{|f(x,\xi)|\le M+L_{\mathcal F}\|\xi\|_2}. Dominated convergence makes \ensuremath{V_0} and every \ensuremath{V_{\mathbb P}} continuous in \ensuremath{x}. The Gaussian ambiguity set is nonempty and its first moments are uniformly bounded by \ensuremath{\mathbb E_{\mathbb Q}\|\xi\|_2+\varepsilon_N}. Hence \ensuremath{V_{\mathbb Q}^{\mathrm G}} is finite and lower semicontinuous as a supremum of continuous functions. Compactness now gives a minimizer for each objective.

On the event \ensuremath{\mathcal E_N} from the preceding proof, the uniform loss bound and optimality of the solution to the Gaussian model give
\[
\begin{aligned}
V_0(x_{\mathbb Q}^{\mathrm G})\le V_{\mathbb Q}^{\mathrm G}(x_{\mathbb Q}^{\mathrm G})\le V_{\mathbb Q}^{\mathrm G}(x_0)\le V_0(x_0)+2\varepsilon_NB_g(f_{x_0},\gamma_N).
\end{aligned}
\]
Subtracting \ensuremath{V_0(x_0)} proves the composite gap bound.

For the stochastic order, define \ensuremath{C_{\mathrm W}(\mathcal X):=\sup_{x\in\mathcal X}B_{\mathrm W}(f_x)\le L_{\mathcal F}}. Lipschitz continuity, nominal feasibility, optimality, and the composite regularization bound give the pathwise inequality
\[
V_0(x_{\mathbb Q}^{\mathrm G})-V_0(x_0)
\le C_{\mathrm W}(\mathcal X)\big[2W_2(\mathbb Q,\mathbb P_0)+\varepsilon_N\big].
\]
The covariance square-root map is locally Lipschitz at \ensuremath{\Sigma_0\succ0}. Together with the Gaussian distance formula, mean and covariance concentration therefore give \ensuremath{W_2(\mathbb Q,\mathbb P_0)=\mathcal O_{\mathbb P}(N^{-1/2})}. Thus \ensuremath{\varepsilon_N=\mathcal O_{\mathbb P}(N^{-1/2})} implies the asserted rate. For the explicit mean radius and \ensuremath{\varepsilon_N=(\kappa_g^2\delta_N^2+s_N^2)^{1/2}}, this order holds for MM with fixed \ensuremath{d,\bar\sigma,\eta_W,\eta_M}. For EM,
\[
\begin{aligned}
\kappa_g=\sqrt{\lambda_{\max}(\hat\Sigma)},\quad\sup_{\|u\|_2\le1}g(u)&=\frac1{\sqrt{\lambda_{\min}(\hat\Sigma)}}.
\end{aligned}
\]
Since \ensuremath{\hat\Sigma\to\Sigma_0\succ0} almost surely at fixed dimension, both quantities converge to finite positive limits. Thus \ensuremath{\delta_N=\mathcal O_{\mathbb P}(N^{-1/2})} and the displayed choice of \ensuremath{\varepsilon_N} has the required order.
\end{proof}

\subsubsection[A Two-Point Lower Bound for Both Models]{A Two-Point Lower Bound for Both Models}\label{ec:subsec:statistical_order_sharpness}
We apply Le Cam's two-point method \citep[see][Lemma~1]{yu1997assouad}. Fix \ensuremath{a>0} and \ensuremath{N\ge2}, and consider \ensuremath{\mathcal X=[-1,1]}, \ensuremath{f(x,\xi)=-x\xi}, and the Gaussian alternatives \ensuremath{\mathbb P_{s,N}=\mathcal N\!\left(\frac{sa}{\sqrt N},1\right),\qquad s\in\{-1,1\}.} Then
\[
V_{s,N}(x)=-\frac{sa}{\sqrt N}x,\qquad
x_s^*=s,\qquad
\min_{x\in\mathcal X}V_{s,N}(x)=-\frac a{\sqrt N}.
\] Let \ensuremath{\mathcal D_N} be the class of measurable rules \ensuremath{\hat x_N:\mathbb R^N\to[-1,1]} based solely on the observations. For \ensuremath{\hat x_N\in\mathcal D_N}, the gap is \ensuremath{\Delta_{s,N}:=V_{s,N}(\hat x_N)-V_{s,N}(x_s^*)=\frac a{\sqrt N}(1-s\hat x_N).} Let \ensuremath{\Phi} denote the standard normal distribution function.

\begin{lemma}\label{ec:lem:two_point_gap}
For every \ensuremath{a>0}, \ensuremath{N\ge2}, and \ensuremath{\hat x_N\in\mathcal D_N}, there exists \ensuremath{s\in\{-1,1\}} such that
\[
\mathbb P_{s,N}^{\otimes N}\left\{\Delta_{s,N}\ge\frac{a}{\sqrt N}\right\}\ge\Phi(-a)>0.
\]
\end{lemma}
\begin{proof}
Define \ensuremath{\hat s_N=1} if \ensuremath{\hat x_N>0} and \ensuremath{\hat s_N=-1} otherwise. Then \ensuremath{\{\hat s_N\ne s\}\subseteq\{s\hat x_N\le0\}=\left\{\Delta_{s,N}\ge\frac a{\sqrt N}\right\}.}

The log-likelihood ratio is \ensuremath{2a\sqrt N\,\bar\xi_N}, where \ensuremath{\bar\xi_N=N^{-1}\sum_{i=1}^N\hat\xi_i}. The likelihood-ratio test chooses the sign of \ensuremath{\bar\xi_N}. Since \ensuremath{\sqrt N\,\bar\xi_N\sim\mathcal N(sa,1)}, both error probabilities equal \ensuremath{\Phi(-a)}. The minimum sum of errors over all measurable tests \ensuremath{\psi_N:\mathbb R^N\to\{-1,1\}} is therefore \ensuremath{2\Phi(-a)}. The event inclusion yields
\[
\begin{aligned}
\inf_{\hat x_N\in\mathcal D_N}\max_{s\in\{-1,1\}}\mathbb P_{s,N}^{\otimes N}\left\{\Delta_{s,N}\ge\frac a{\sqrt N}\right\}
\ge\frac12\inf_{\psi_N}\sum_{s\in\{-1,1\}}\mathbb P_{s,N}^{\otimes N}\{\psi_N\ne s\}
=\Phi(-a)>0.
\end{aligned}
\qedhere\]
\end{proof}

\begin{proof}[Proof of Corollary~\ref{cor:gaussian_rate_tightness}]
These Gaussian alternatives and linear losses satisfy the assumptions of the Gaussian model.  Both laws have unit variance, so we may take \ensuremath{\bar\sigma=1}, and the sample variance is positive almost surely for \ensuremath{N\ge2}.
Measurable Gaussian solution rules belong to \ensuremath{\mathcal D_N} when based solely on the same observations. For \ensuremath{\hat x_N=x_{\mathbb Q}^{\mathrm G}}, the gap in Theorem~\ref{thm:unified_gaussian_guarantee} equals \ensuremath{\Delta_{s,N}} when \ensuremath{\mathbb P_0=\mathbb P_{s,N}} and \ensuremath{x_0=s}. Although the alternatives vary with \ensuremath{N}, the probability bound \ensuremath{\Phi(-a)} in Lemma~\ref{ec:lem:two_point_gap} is independent of \ensuremath{N}. Thus no sample-based decision rule can attain an optimality gap of order \ensuremath{o_{\mathbb P}(N^{-1/2})} uniformly over these instances. For any fixed failure probability \ensuremath{\eta_W+\eta_M<1/2}, we can choose \ensuremath{a>0} so that \ensuremath{\Phi(-a)>\eta_W+\eta_M}. The resulting lower bound matches the Gaussian rate.
\end{proof}

\subsection{Proofs for Section~\ref{subsec:Empirical}}
\label{ec:sec:Proofs of Sec 3.2}

For Section~\ref{subsec:Empirical}, the concentration results below cover $1\le p\le2$. Write \ensuremath{\mu_0:=\mathbb E_{\mathbb P_0}[\xi]} for the true mean.

\subsubsection{Proof of Proposition~\ref{pro:general_guarantee}}\label{ec:subsec:empirical_pointwise}\leavevmode\par\nobreak
Under Assumption~\ref{ass: growth and sub-ex}(i)--(ii), fix a decision $x\in\mathcal X$ independently of the sample.  As required for the expectations in the proposition, we take the loss \ensuremath{f_x} to be Borel measurable in \ensuremath{\xi}. The growth bound then ensures integrability under each law in \ensuremath{\mathcal P_p(\Xi)}. For the concentration calculations below, write \ensuremath{L_{\rm MM}:=\max_{j\in[d]}\|e_j\|_*} and \ensuremath{L_{\rm EM}:=\sup_{\|u\|_2\le1}\|\hat\Sigma^{-1/2}u\|_*}.

\begin{lemma}
\label{lemma:moment_concentration_appendix}
Under Assumption~\ref{ass: growth and sub-ex}(i), the moment radii in \eqref{eq:empirical_radii} satisfy the following bounds for any confidence level $\alpha\in(0,1)$:
\begin{itemize}
    \item [(i)] For the MM constraint, with probability at least $1-\alpha$,
    \begin{equation}
    \label{eq:delta_mm_appendix}
    \|\hat{\mu}-\mu_0\|_\infty\;\le\;\delta_N^{\rm MM}(\alpha),
    \end{equation}
    \item [(ii)] For the EM constraint,  with probability at least $1-\alpha$,
\begin{equation}
\label{eq:em_final_appendix}
\|\hat\Sigma^{-1/2}(\hat{\mu}-\mu_0)\|_2
\;\le\;
\delta_N^{\rm EM}(\alpha).
\end{equation}
\end{itemize}
\end{lemma}
\begin{proof}
The assumption $T_p(\tau)$ implies $T_1(\tau)$. For an $L_h$-Lipschitz function $h:\mathbb R^d\to\mathbb R$, entropy duality gives, for all $s\in\mathbb R$,
\[
\log\mathbb E_{\mathbb P_0}\!\left[e^{s(h-\mathbb E_{\mathbb P_0}[h])}\right]\le\sup_{q\ge0}\{|s|L_h\sqrt{\tau q}-q\}=\tau L_h^2s^2/4.
\]
 Independence and the Chernoff bound therefore yield
\begin{equation}
\label{eq:bg_ineq_appendix}
\mathbb{P}\!\left(
\left|\frac1N\sum_{i=1}^Nh(\hat\xi_i)-\mathbb{E}[h(\xi)]\right|\ge t\right)\le 2\exp\!\left(-\frac{N t^2}{\tau L_h^2}\right).
\end{equation}

\textbf{(i)} The coordinate projection $h_j(\xi)=e_j^\top\xi$ is $\|e_j\|_*$-Lipschitz under the ground norm. Applying \eqref{eq:bg_ineq_appendix} and a union bound over the coordinates gives
\[
\mathbb{P}(\|\hat\mu-\mu_0\|_\infty\ge t) \le 2d\exp\!\left(-\frac{Nt^2}{\tau L_{\rm MM}^2}\right).
\]
Setting \ensuremath{t=\delta_N^{\rm MM}(\alpha)} from \eqref{eq:empirical_radii} proves part (i).

\textbf{(ii)} Let \ensuremath{v:=\hat\mu-\mu_0} and choose a \ensuremath{1/2}-net \ensuremath{\mathcal U} of the dual-norm unit ball in the dual norm, with \ensuremath{|\mathcal U|\le5^d}. Norm duality gives \ensuremath{\|v\|\le2\max_{u\in\mathcal U}|u^\top v|}. Each fixed function \ensuremath{h_u(\xi)=u^\top\xi} is \ensuremath{1}-Lipschitz. Thus, by \eqref{eq:bg_ineq_appendix} and a union bound,
\[
\mathbb P\!\left(\max_{u\in\mathcal U}|u^\top v|\ge a\right)
\le2\cdot5^d\exp\!\left(-\frac{Na^2}{\tau}\right).
\]
Taking $a=\sqrt{\tau[d\log5+\log(2/\alpha)]/N}$ gives \ensuremath{\|v\|\le b_N(\alpha):=2a} with probability at least \ensuremath{1-\alpha}. On this event, \ensuremath{\|\hat\Sigma^{-1/2}v\|_2\le L_{\rm EM}\|v\|\le L_{\rm EM}b_N(\alpha)}, proving \eqref{eq:em_final_appendix}.
\end{proof}

\medskip
\begin{lemma}
\label{lemma:penalized_conc} Let \ensuremath{A} be a measurable sample event with probability \ensuremath{\pi_A>0}. Write \ensuremath{L_A} for the joint law conditional on \ensuremath{A} and \ensuremath{\bar Q=N^{-1}\sum_{i=1}^N L_{A,i}} for the average of its marginal laws. Under Assumption~\ref{ass: growth and sub-ex}(i), \ensuremath{N H(\bar Q\Vert\mathbb P_0)\le\log(1/\pi_A)}.
\end{lemma}

\begin{proof} The domination \ensuremath{\bar Q\le\mathbb P_0/\pi_A} ensures a finite \ensuremath{p}th moment and a bounded density \ensuremath{h=d\bar Q/d\mathbb P_0}. Hence \ensuremath{\int h|\log h|\,d\mathbb P_0<\infty}, with \ensuremath{0\log0=0}. Jensen's inequality and independence under the original law give
\[
\parbox{0.98\linewidth}{\centering \ensuremath{\exp\{NH(\bar Q\Vert\mathbb P_0)\}=\exp\!\left\{\mathbb E_{L_A}\sum_i\log h(\hat\xi_i)\right\}\le\mathbb E_{L_A}\prod_i h(\hat\xi_i)\le\pi_A^{-1}.}}
\]
For the last inequality write the conditional expectation as \ensuremath{\pi_A^{-1}\mathbb E[\mathbf1_A\prod_i h(\hat\xi_i)]}, drop the indicator and use \ensuremath{\mathbb E_{\mathbb P_0}h=1}.
\end{proof}

\medskip
\begin{proof}[Proof of Proposition~\ref{pro:general_guarantee}] Following the comparison in \citet[Theorem~1]{gao2023finite}, we bound the sampling error by a population regularizer. Fix a deterministic norm \ensuremath{g} and radius \ensuremath{\delta_N}. Put \ensuremath{\mathcal A_M=\{g(\hat\mu-\mu_0)\le\delta_N\}} and \ensuremath{R=\varepsilon_N\bar{\mathcal R}^{\mathrm C}_{\mathbb P_0,p}(\varepsilon_N,\delta_N;-f_x)}. Suppose \ensuremath{A=\{V_0(x)-V_N(x)>R\}\cap\mathcal A_M} has probability \ensuremath{\pi_A>\eta_W}. For the average conditional law in Lemma~\ref{lemma:penalized_conc}, the transport inequality and convexity of \ensuremath{g} give
\begin{equation}
    \label{eq:dual_functional}
\parbox{.87\linewidth}{\centering \ensuremath{W_p(\bar Q,\mathbb P_0)\le\sqrt{\tau\log(1/\pi_A)/N}\le\varepsilon_N,\quad g(\mathbb E_{\bar Q}\xi-\mu_0)\le\mathbb E_{L_A}g(\hat\mu-\mu_0)\le\delta_N.}}
\end{equation}
Thus \ensuremath{\bar Q} is feasible by~\eqref{eq:dual_functional}, contradicting \ensuremath{\mathbb E_{\bar Q}[-f_x]-\mathbb E_{\mathbb P_0}[-f_x]=\mathbb E_{L_A}[V_0(x)-V_N(x)]>R}. Hence \ensuremath{\Pr(A)\le\eta_W}. For MM, Lemma~\ref{lemma:moment_concentration_appendix} gives \ensuremath{\Pr(\mathcal A_M^c)\le\eta_M}, proving the claim.
For EM the same lemma controls \ensuremath{\mathcal A_M=\{\|\hat\mu-\mu_0\|\le b_N(\eta_M)\}}. Apply this fixed-norm argument with \ensuremath{g_0(u)=\|u\|} and \ensuremath{b_N=b_N(\eta_M)} to the auxiliary sets
\[
\mathcal C_0(s,z):=\left\{\mathbb P\in\mathcal P_p(\Xi):
W_p^p(\mathbb P,\mathbb P_0)\le s,
\|\mathbb E_{\mathbb P}[\xi]-\mu_0-z\|\le b_N\right\}.
\]
At \ensuremath{s=\varepsilon_N^p} and \ensuremath{z=0} the same intersection estimate applies. For almost every sample, the inequality \ensuremath{\|\hat\Sigma^{-1/2}u\|_2\le L_{\rm EM}\|u\|} and the identity \ensuremath{\delta_N^{\rm EM}=L_{\rm EM}b_N} imply \ensuremath{\mathcal C_0(\varepsilon_N^p,0)\subseteq\mathcal P_{\varepsilon_N,\delta_N^{\rm EM}}(\mathbb P_0)}. Enlarging the set can only increase the regularization term, which proves the EM bound.
\end{proof}

\medskip
\subsubsection{Proof of Theorem~\ref{thm:unified_empirical_uniform}}
\begin{proof}
To establish the uniform guarantee, use Assumptions~\ref{ass:smoothness} and~\ref{ass: growth and sub-ex} and the radii of Theorem~\ref{thm:unified_empirical_uniform}.
Set \ensuremath{\iota=1/N}. Let $\mathcal X_\iota$ be a minimal $\iota$-cover of $\mathcal X$ with cardinality $\mathcal N_N$. Set $\alpha_W:=\frac{\eta_W}{3\mathcal N_N}$.
For any integrable $h$, use the unnormalized shorthand for the excess loss over the original composite ambiguity set \ensuremath{\mathscr R_{\mathbb Q}(h):= \bar\varepsilon_N\bar{\mathcal R}^{\mathrm C}_{\mathbb Q,p} (\bar\varepsilon_N,\bar\delta_N;h).} For EM, use the fixed auxiliary set \ensuremath{\mathcal C_0} with \ensuremath{g_0(u)=\|u\|} and \ensuremath{b_N=b_N(\eta_M)} from the pointwise proof. Set
\[
\mathscr R^{\rm aux}_{\mathbb P_0}(h):=
\begin{cases}
\mathscr R_{\mathbb P_0}(h),&\text{MM},\\
\sup_{\mathbb P\in\mathcal C_0(\bar\varepsilon_N^p,0)}\mathbb E_{\mathbb P}[h]-\mathbb E_{\mathbb P_0}[h],&\text{EM}.
\end{cases}
\]
Use $\mathcal A_M$ from the pointwise argument in Section~\ref{ec:subsec:empirical_pointwise} with the radius $\bar\delta_N$ for MM and the auxiliary radius for EM, and let \ensuremath{\mathcal E_{\tilde x}:=\{V_0(\tilde x)-V_N(\tilde x)>\mathscr R^{\rm aux}_{\mathbb P_0}(-f_{\tilde x})\}.} The same pointwise argument with failure levels \ensuremath{\alpha_W} and \ensuremath{\eta_M} gives
\[
\begin{aligned}
\mathbb P\!\left(\bigcup_{\tilde x\in\mathcal X_\iota}\mathcal E_{\tilde x}\right)
\le \mathbb P(\mathcal A_M^c)
+\sum_{\tilde x\in\mathcal X_\iota}\mathbb P(\mathcal E_{\tilde x}\cap\mathcal A_M)\le \eta_M+\mathcal N_N\alpha_W=\eta_M+\eta_W/3.
\end{aligned}
\]
With \ensuremath{\Delta_\kappa} and \ensuremath{\bar\kappa} defined after~\eqref{eq:covering_remainder}, Bernstein's inequality also gives
\[
\begin{aligned}
\mathbb P\!\left(\mathbb E_{\mathbb P_N}[\kappa]>
\mathbb E_{\mathbb P_0}[\kappa]+\Delta_\kappa\right)
\le \eta_W/3.
\end{aligned}
\]
Intersect the grid and envelope events:
\[
\begin{aligned}
\mathcal E_U:=\left(\bigcap_{\tilde x\in\mathcal X_\iota}\mathcal E_{\tilde x}^c\right)\cap\{\mathbb E_{\mathbb P_N}[\kappa]\le\mathbb E_{\mathbb P_0}[\kappa]+\Delta_\kappa\},\quad
\mathbb P(\mathcal E_U)\ge1-\eta_M-2\eta_W/3.
\end{aligned}
\]

The growth envelope and a coupling with $\mathbb P_0$ give the following bound over the original composite ambiguity set, which also bounds the auxiliary set in the EM case:
\[
\begin{aligned}
\bar\kappa\le\kappa_M+\kappa_T\left(\mathbb E_{\mathbb P_0}[\|\xi\|]+\bar\varepsilon_N\right)
+2^{p-1}\kappa_L\left(\mathbb E_{\mathbb P_0}[\|\xi\|^p]+\bar\varepsilon_N^p\right).
\end{aligned}
\]
Use the covering remainder in~\eqref{eq:covering_remainder}.
On \ensuremath{\mathcal E_U}, choose for each $x\in\mathcal X$ a point $\tilde x\in\mathcal X_\iota$ within distance $\iota$. The envelope bound implies
\[
\mathscr R^{\rm aux}_{\mathbb P_0}(-f_{\tilde x})
\le
\mathscr R^{\rm aux}_{\mathbb P_0}(-f_x)
+\iota\left(\mathbb E_{\mathbb P_0}[\kappa]+\bar\kappa\right),
\]
and hence, simultaneously for all $x\in\mathcal X$,
\[
\begin{aligned}
V_0(x)-V_N(x)
&\le V_0(\tilde x)-V_N(\tilde x)
+\iota\left(\mathbb E_{\mathbb P_0}[\kappa]+\mathbb E_{\mathbb P_N}[\kappa]\right)\le\mathscr R^{\rm aux}_{\mathbb P_0}(-f_{\tilde x})
+\iota\left(\mathbb E_{\mathbb P_0}[\kappa]+\mathbb E_{\mathbb P_N}[\kappa]\right)\\
&\le\mathscr R^{\rm aux}_{\mathbb P_0}(-f_x)
+\iota\left(2\mathbb E_{\mathbb P_0}[\kappa]+\mathbb E_{\mathbb P_N}[\kappa]+\bar\kappa\right)\le\mathscr R^{\rm aux}_{\mathbb P_0}(-f_x)+\epsilon_N^\dagger.
\end{aligned}
\]
The auxiliary and original sets coincide for MM, and the former is contained in the latter for EM. Using Proposition~\ref{prop:regularization bound} and sign symmetry gives
\[
\begin{aligned}
\mathscr R^{\rm aux}_{\mathbb P_0}(-f_x)\le\mathscr R_{\mathbb P_0}(-f_x)=\bar\varepsilon_N\bar{\mathcal R}^{\mathrm C}_{\mathbb P_0,p}(\bar\varepsilon_N,\bar\delta_N;-f_x)
\le\bar\varepsilon_N B_g(-f_x,\bar\gamma_N)=\bar\varepsilon_N B_g(f_x,\bar\gamma_N).
\end{aligned}
\]
Thus Proposition~\ref{prop:regularization bound} yields the uniform guarantee on \ensuremath{\mathcal E_U}. For any minimizer \ensuremath{x_N^{\mathrm C}} of the empirical model that exists, use \ensuremath{\mathscr R_{\mathbb P_N}(f_{x_N^{\mathrm C}})\ge0} and optimality in~\eqref{eq:obj of DRO} to obtain
\[
\begin{aligned}
V_0(x_N^{\mathrm C})
&\le V_N(x_N^{\mathrm C})
+\bar\varepsilon_N B_g(f_{x_N^{\mathrm C}},\bar\gamma_N)+\epsilon_N^\dagger\\
&\le V_N(x_N^{\mathrm C})+\mathscr R_{\mathbb P_N}(f_{x_N^{\mathrm C}})
+\bar\varepsilon_N B_g(f_{x_N^{\mathrm C}},\bar\gamma_N)+\epsilon_N^\dagger\\
&\le V_N(x_0)+\mathscr R_{\mathbb P_N}(f_{x_0})
+\bar\varepsilon_N B_g(f_{x_N^{\mathrm C}},\bar\gamma_N)+\epsilon_N^\dagger\\
&\le V_N(x_0)+\bar\varepsilon_N B_g(f_{x_0},\bar\gamma_N)
+\bar\varepsilon_N B_g(f_{x_N^{\mathrm C}},\bar\gamma_N)+\epsilon_N^\dagger.
\end{aligned}
\]
Because $x_0$ is deterministic and $f_{x_0}$ is $L_{\mathcal F}$-Lipschitz, the $T_1(\tau)$ consequence of $T_p(\tau)$ gives an event \ensuremath{\mathcal E_0} of probability at least $1-\eta_W/3$ on which
\[
V_N(x_0)-V_0(x_0)
\le L_{\mathcal F}\sqrt{\frac{\tau\log(3/\eta_W)}{N}}.
\]
On the common event
\[
\mathcal E_N:=\mathcal E_U\cap\mathcal E_0,\qquad
\mathbb P(\mathcal E_N)\ge1-\mathbb P(\mathcal E_U^c)-\mathbb P(\mathcal E_0^c)\ge1-\eta_W-\eta_M,
\]
subtracting \ensuremath{V_0(x_0)} from the preceding estimate proves the stated gap for every minimizer of the empirical model that exists. For the rate, let \ensuremath{m} be the dimension of the ambient decision space and  \ensuremath{D_{\mathcal X}<\infty} be the diameter of \ensuremath{\mathcal X}. A maximal \ensuremath{1/N}-separated subset covers \ensuremath{\mathcal X}. Its disjoint radius-\ensuremath{1/(2N)} balls lie in a ball of radius \ensuremath{D_{\mathcal X}+1/(2N)}, so volume comparison gives
\[
\mathcal N_N\le(1+2D_{\mathcal X}N)^m,\qquad
\log\mathcal N_N=\mathcal O(\log N).
\]
Finally, \ensuremath{B_g(f_x,\bar\gamma_N)\le B_{\mathrm W}(f_x)\le L_{\mathcal F}}. The radius calibration and envelope estimate yield
\[
\bar\varepsilon_N=\tilde{\mathcal O}(N^{-1/2}),\qquad
\bar\kappa=\mathcal O(1),\qquad
\epsilon_N^\dagger=\mathcal O(N^{-1}),
\]
which give the asserted rate.
\end{proof}

\medskip
\subsubsection{Proof of Corollary~\ref{cor:w1_empirical_gap_comparison}}
\begin{proof} On the event \ensuremath{\mathcal E_N} from the proof of Theorem~\ref{thm:unified_empirical_uniform}, the uniform guarantee and comparator concentration bound hold jointly with probability at least \ensuremath{1-\eta_W-\eta_M}. Set \ensuremath{b_{\mathrm C}(x)=B_g(f_x,\bar\gamma_N)} and \ensuremath{b_{\mathrm W}(x)=B_{\mathrm W}(f_x)}. Whenever the corresponding minimizers exist, Corollary~\ref{cor:exact_w1_regularization} ,  \citet[Theorem~6.3]{mohajerin2018data}, \ensuremath{b_{\mathrm C}(x)\le b_{\mathrm W}(x)}, and optimality give, for \ensuremath{\mathfrak m\in\{\mathrm C,\mathrm W\}},
\[
\begin{aligned}
V_0(x_N^{\mathfrak m})&\le V_N^{\mathfrak m}(x_N^{\mathfrak m})+\epsilon_N^\dagger\le V_N^{\mathfrak m}(x_0)+\epsilon_N^\dagger\\
&=V_N(x_0)+\bar\varepsilon_N b_{\mathfrak m}(x_0)+\epsilon_N^\dagger\\
&\le V_0(x_0)+\bar\varepsilon_Nb_{\mathfrak m}(x_0)+a_N.
\end{aligned}
\] Subtracting \ensuremath{V_0(x_0)} proves the composite bound in Corollary~\ref{cor:w1_empirical_gap_comparison} and the Wasserstein benchmark for the empirical model in Section~\ref{subsec:mge_value} on the same event.
\end{proof}

\subsubsection[Proof of Corollary~\ref{cor:empirical_rate_tightness}]{Proof of Corollary~\ref{cor:empirical_rate_tightness}}
\begin{proof} The two alternatives in Lemma~\ref{ec:lem:two_point_gap} satisfy \ensuremath{T_2(2)} by Talagrand's Gaussian transport inequality and hence \ensuremath{T_p(2)} for \ensuremath{1\le p\le2}. The sample variance is positive almost surely for \ensuremath{N\ge2}. The linear loss is convex and \ensuremath{1}-Lipschitz in \ensuremath{\xi}, with \ensuremath{|x\xi|\le1+|\xi|^p} and decision modulus \ensuremath{|\xi|} uniformly sub-exponential for fixed \ensuremath{a}. For any measurable empirical solution rule, the gap equals \ensuremath{\Delta_{s,N}}. The lower bound \ensuremath{\Phi(-a)} is independent of \ensuremath{N}, matching the power of \ensuremath{N} in the empirical upper bounds up to logarithmic factors.
\end{proof}

\medskip

\section{Proofs for Section~\ref{subsec:strict_improvement_condition}}\label{ec:sec:section3_proofs}
\subsection{Proofs for Section~\ref{subsec:convolution_representations}}
\subsubsection{Proof of Proposition~\ref{prop:moment_duality}}
\begin{proof}
\textup{(i)} \textbf{Gaussian model.} We use the mean-shift convolution \ensuremath{\rho_g(v;r,\gamma)} and the conjugate \ensuremath{q_{x,\Sigma}^*} defined in Section~\ref{subsec:convolution_representations}. First consider \ensuremath{r,\gamma>0}. The indicators of the Euclidean ball \ensuremath{\{w:\|w\|_2\le r\}} and the moment ball \ensuremath{\{w:g(w)\le\gamma\}} are both finite on a neighborhood of the origin. Conjugacy of their sum therefore gives the exact support identity
\[
\max_{w\in C_g(r,\gamma)}v^\top w=\rho_g(v;r,\gamma)=\inf_{\beta\in\mathbb R^d}\{r\|v-\beta\|_2+\gamma\omega_g(\beta)\}.
\]
If \ensuremath{r=0} or \ensuremath{\gamma=0}, the intersection is \ensuremath{\{0\}}. The infimum is also zero, by taking \ensuremath{\beta=0} or \ensuremath{\beta=v}, respectively, so the identity extends to these boundary cases. For \ensuremath{r>0}, the Lipschitz modulus of \ensuremath{\ell_v-\ell_\beta} is \ensuremath{\|v-\beta\|_2}. Factoring out \ensuremath{r} gives \ensuremath{\rho_g(v;r,\gamma)=rB_g(\ell_v,\gamma/r)}. Since \ensuremath{r\le1}, we have \ensuremath{C_g(r,\gamma)\subseteq C_g(1,\gamma)} and hence \ensuremath{\rho_g(v;r,\gamma)\le B_g(\ell_v,\gamma)}.

For each fixed \ensuremath{\Sigma\succeq0}, the function \ensuremath{q_{x,\Sigma}} is finite, convex, and Lipschitz by the corresponding assumptions on \ensuremath{f_x}. Hence it equals its biconjugate. At any covariance with \ensuremath{d_{\rm B}(\Sigma,\hat\Sigma)\le\varepsilon}, the mean feasibility conditions in~\eqref{eq:gaussian_reformulation_value} are equivalent to \ensuremath{u\in\varepsilon C_g(r_\Sigma,\gamma)}. Thus
\[
\begin{aligned}
\sup_{u\in\varepsilon C_g(r_\Sigma,\gamma)}q_{x,\Sigma}(u)
=\sup_{u\in\varepsilon C_g(r_\Sigma,\gamma)}\sup_{v\in\mathbb R^d}\{v^\top u-q_{x,\Sigma}^*(v)\}
=\sup_{v\in\mathbb R^d}\{\varepsilon\rho_g(v;r_\Sigma,\gamma)-q_{x,\Sigma}^*(v)\}.
\end{aligned}
\]
The second equality interchanges two suprema. Substituting the support identity and taking the supremum over feasible covariance matrices gives the asserted value identity. To establish attainment, first consider the primal Gaussian problem in~\eqref{eq:gaussian_reformulation_value}. Its feasible set is nonempty and closed. Moreover, \ensuremath{\|\Delta\|_2\le\varepsilon}, and the covariance constraint implies \ensuremath{\sqrt{\operatorname{tr}\Sigma}\le\sqrt{\operatorname{tr}\hat\Sigma}+\varepsilon}. The latter inequality follows from the reverse triangle inequality in \ensuremath{L^2} for any coupling of the centered Gaussian distributions. Thus the feasible set is compact. Coupling through a common standard Gaussian and using the Lipschitz property of \ensuremath{f_x} shows that \ensuremath{\Phi_f(x;\hat\mu+\Delta,\Sigma)} is continuous in \ensuremath{(\Delta,\Sigma)}. Hence a primal optimizer \ensuremath{(\Delta^*,\Sigma^*)} exists.

Since \ensuremath{q_{x,\Sigma^*}} is finite and convex on \ensuremath{\mathbb R^d}, choose \ensuremath{v^*\in\partial q_{x,\Sigma^*}(\Delta^*)}. For every \ensuremath{u\in\varepsilon C_g(r_{\Sigma^*},\gamma)}, primal optimality and the subgradient inequality give
\[
(v^*)^\top(u-\Delta^*)\le q_{x,\Sigma^*}(u)-q_{x,\Sigma^*}(\Delta^*)\le0.
\]
Therefore \ensuremath{\Delta^*} maximizes the support in direction \ensuremath{v^*}. Fenchel equality yields
\[
\varepsilon\rho_g(v^*;r_{\Sigma^*},\gamma)-q_{x,\Sigma^*}^*(v^*)
=q_{x,\Sigma^*}(\Delta^*)=V_{\mathbb Q}^{\mathrm G}(x;\varepsilon,\delta).
\]
Consequently, the joint maximum in~\eqref{eq:gaussian_worstcase_radius} is attained. The upper bound follows from Proposition~\ref{prop:regularization bound}. If \ensuremath{f_x=\ell_v}, its expectation depends only on the mean. Taking \ensuremath{\Sigma=\hat\Sigma} allows every shift in \ensuremath{\varepsilon C_g(1,\gamma)}. Thus \ensuremath{V_{\mathbb Q}^{\mathrm G}(x;\varepsilon,\delta)-V_{\mathbb Q}(x)=\varepsilon\rho_g(v;1,\gamma)=\varepsilon B_g(f_x,\gamma)}.

\textup{(ii)} \textbf{Empirical model.} Fix \ensuremath{x} and let \ensuremath{\mu_{\mathbb Q}=\mathbb E_{\mathbb Q}\xi}. Apply Proposition~\ref{prop:recession_budget_duality} on \ensuremath{\mathcal P_p(\Xi)} with \ensuremath{c=W_p^p(\cdot,\mathbb Q)}, budget \ensuremath{\varepsilon^p}, objective \ensuremath{V_{\mathbb P}(x)}, mean shift \ensuremath{M} and \ensuremath{\mathcal B=\{u:g(u)\le\delta\}}. Mixing couplings proves convexity of \ensuremath{c}. For \ensuremath{s>\|z\|^p}, translation by \ensuremath{z} gives feasibility and \ensuremath{\Phi(s,z)\le V_{\mathbb Q}(x)+s^{1/p}\|f_x\|_{\rm Lip}}. At an optimal multiplier pair \ensuremath{(\lambda,\beta)}, restrict the inner supremum to \ensuremath{c\le\varepsilon^p} and drop the nonnegative term \ensuremath{\lambda(\varepsilon^p-c)}. This bounds the resulting expression above by the primal value. Weak duality gives the reverse inequality for every \ensuremath{\beta}. Hence
\begin{equation}\label{eq:moment_dual_reformulation}
\begin{aligned}
V_{\mathbb Q}^{\mathrm C}(x;\varepsilon,\delta)=\inf_{\beta\in\mathbb R^d}\Big\{\langle\beta,\mu_{\mathbb Q}\rangle+\delta\omega_g(\beta)
+\sup_{\mathbb P\in\mathbb B_\varepsilon(\mathbb Q)}\mathbb E_{\mathbb P}[f_x-\langle\beta,\cdot\rangle]\Big\}.
\end{aligned}
\end{equation}
Subtracting \ensuremath{V_{\mathbb Q}(x)} and dividing by \ensuremath{\varepsilon} gives
\[
\frac{V_{\mathbb Q}^{\mathrm C}(x;\varepsilon,\delta)-V_{\mathbb Q}(x)}{\varepsilon}=\inf_{\beta\in\mathbb R^d}\{H_{\mathbb Q,p}(\beta;\varepsilon,f_x)+\gamma\omega_g(\beta)\}.
\]
By the definition of \ensuremath{H_{\mathbb Q,p}} and the evenness of \ensuremath{\omega_g}, the infimum equals \ensuremath{[H_{\mathbb Q,p}(\cdot;\varepsilon,f_x)\mathbin{\square}(\gamma\omega_g)](0)}, which gives the equality for \ensuremath{\mathbb Q=\mathbb P_N} in~\eqref{eq:objective_infimal_convolution}. Applying the Wasserstein Lipschitz bound \citep[Theorem~5]{kuhn2019wasserstein} to \ensuremath{f_x-\ell_\beta} gives \ensuremath{H_{\mathbb Q,p}(\beta;\varepsilon,f_x)\le\rho(\beta;f_x)}. Minimizing after adding \ensuremath{\gamma\omega_g(\beta)} gives the upper bound. For convex \ensuremath{f_x} and \ensuremath{p=1}, exactness follows from Corollary~\ref{cor:exact_w1_regularization}.
\end{proof}

\subsection{Proofs for Section~\ref{subsec:gaussian_value}}
\subsubsection{Proof of Lemma~\ref{ec:lem:gaussian_joint_attainment}}
\begin{proof}
The proof of Proposition~\ref{prop:moment_duality}\textup{(i)} establishes attainment. Let \ensuremath{(\Sigma_g^*,v_g^*)} be any joint maximizer and \ensuremath{w_g^*} any corresponding support maximizer. The shift \ensuremath{u_g^*:=\varepsilon w_g^*} is feasible at \ensuremath{\Sigma_g^*}, and Fenchel's inequality gives
\[
q_{x,\Sigma_g^*}(u_g^*)\ge(v_g^*)^\top u_g^*-q_{x,\Sigma_g^*}^*(v_g^*)
=V_{\mathbb Q}^{\mathrm G}(x;\varepsilon,\delta).
\]
Feasibility gives the reverse inequality. Thus \ensuremath{\mathcal N(\hat\mu+u_g^*,\Sigma_g^*)} attains the Gaussian worst-case value.
\end{proof}

\subsubsection{Proof of Corollary~\ref{cor:closed-form of MM}}
\begin{proof}
The zero shift suffices if \ensuremath{v=0}, \ensuremath{r=0}, or \ensuremath{\gamma=0}. Otherwise align signs with \ensuremath{v} and optimize over magnitudes \ensuremath{a_i\in[0,\gamma]} with \ensuremath{\sum_i a_i^2\le r^2}. The index \ensuremath{k=K_v(r,\gamma)} in Definition~\ref{def:mm_saturation_index} exists because \ensuremath{\min\{d,\lfloor r^2/\gamma^2\rfloor\}} satisfies the defining inequalities. Fix \ensuremath{a_i=\gamma} for \ensuremath{i\le k}. If \ensuremath{S=\sum_{i>k}v_i^2=0}, setting the tail to zero attains the box optimum. For \ensuremath{S>0} set \ensuremath{t=\sqrt{(r^2-k\gamma^2)/S}}. When \ensuremath{k>0}, failure of the defining test at \ensuremath{k-1} implies \ensuremath{(r^2-k\gamma^2)v_k^2>\gamma^2 S}. Hence \ensuremath{t>0} and \ensuremath{t|v_i|>\gamma} for \ensuremath{i\le k}. When \ensuremath{k=0}, positivity follows from \ensuremath{r>0}. In both cases the test at \ensuremath{k} gives \ensuremath{t|v_i|\le\gamma} for \ensuremath{i>k}, allowing equality. Thus \ensuremath{a_i=\min\{\gamma,t|v_i|\}} exhausts the Euclidean budget and maximizes \ensuremath{\sum_i(|v_i|a_i-a_i^2/(2t))} over the box. It therefore maximizes the linear objective on the intersection. Restoring signs gives \ensuremath{(w_{\rm MM}(v;r,\gamma))_i=\sgn({v}_i){a}_i}, including zero tail coordinates, as stated.
\end{proof}

\subsubsection{Proof of Corollary~\ref{cor:closed-form of EM}}
\begin{proof}
If \ensuremath{v=0}, \ensuremath{r=0} or \ensuremath{\gamma=0}, take \ensuremath{w=0}. Otherwise let \ensuremath{A=\hat\Sigma^{-1}}. The Euclidean maximizer \ensuremath{rv/\|v\|_2} is feasible exactly when \ensuremath{\gamma/r\ge\gamma_{\rm high}(v)}. The ellipsoidal maximizer \ensuremath{\gamma\hat\Sigma v/\sqrt{v^\top\hat\Sigma v}} is feasible exactly when \ensuremath{\gamma/r\le\gamma_{\rm low}(v)}, by substitution into the Euclidean constraint. In either case the feasible maximizer is optimal on the intersection. In the intermediate regime, zero is strictly feasible and neither individual maximizer is feasible. Both KKT multipliers must therefore be positive. Stationarity gives \ensuremath{v=2\eta w+2\theta A w} and both constraints bind. Taking \ensuremath{\tau=\eta/\theta} yields \ensuremath{w=rB_v(\tau)/\|B_v(\tau)\|_2} and~\eqref{eq:em_support_multiplier}.
 To verify monotonicity, write $A=U\operatorname{diag}(a_1,\ldots,a_d)U^\top$, set $c_i=(U^\top {v})_i^2$ and $S(\tau)=\sum_i c_i/(\tau+a_i)^2$, and denote the Rayleigh quotient in that equation by $Q(\tau)$. Differentiation gives
\[
Q'(\tau)=\frac{2}{S(\tau)^2}\sum_{i<j}\frac{c_ic_j(a_i-a_j)^2}{(\tau+a_i)^3(\tau+a_j)^3}\ge0.
\]
The derivative is strictly positive whenever two distinct eigenvalues have positive weights. Otherwise the quotient is constant and the two thresholds coincide. As $\tau$ ranges from $0$ to $\infty$, this Rayleigh quotient moves continuously from
$\gamma_{\rm low}^2({v})$ to $\gamma_{\rm high}^2({v})$ and is strictly monotone except in the degenerate case where the two thresholds coincide. Hence there is a unique solution $\tau^*>0$ in the intermediate regime, and the support value is \ensuremath{r\frac{{v}^\top B_{v}(\tau^*)}{\|B_{v}(\tau^*)\|_2}.} These three regimes give \ensuremath{w_{\rm EM}(v;r,\gamma)} and \ensuremath{\rho_{\rm EM}({v};r,\gamma)={v}^\top w_{\rm EM}(v;r,\gamma)}. In Example~\ref{ex:gaussian_worstcase_geometry}, the sets \ensuremath{C_g(r,\gamma)} expand with \ensuremath{r}, so the projection \ensuremath{\bar x^\top w_g} is nondecreasing even when an individual coordinate falls.
\end{proof}

\medskip

\subsection{Proofs for Section~\ref{subsec:mge_value}}

\subsubsection[Wasserstein benchmarks]{Wasserstein benchmarks}\label{ec:subsec:wdro_benchmarks}
\begin{proof}[Verification] In the Gaussian case, work on the event \ensuremath{\mathcal E_N} in the proof of Proposition~\ref{prop:gaussian_pointwise_guarantee} and use the Wasserstein model defined in Section~\ref{subsec:unified_regularization}.
Inclusion of the composite ambiguity set gives \ensuremath{V_0(x)\le V_{\mathbb Q}^{\mathrm W}(x)} on the same event. The Wasserstein regularization bound \citep[Theorem~5]{kuhn2019wasserstein} and the nominal error estimate yield
\[
\begin{aligned}
V_0(x_{\mathbb Q}^{\mathrm W})&\le V_{\mathbb Q}^{\mathrm W}(x_0)\le V_{\mathbb Q}(x_0)+\varepsilon_N B_{\mathrm W}(f_{x_0})\\
&\le V_0(x_0)+\varepsilon_N[B_g(f_{x_0},\gamma_N)+B_{\mathrm W}(f_{x_0})]\\
&\le V_0(x_0)+2\varepsilon_N B_{\mathrm W}(f_{x_0}).
\end{aligned}
\]
The Wasserstein objective is finite by the uniform first-moment bound and lower semicontinuous as a supremum of continuous expected losses. Compactness therefore yields a minimizer.
Subtracting \ensuremath{V_0(x_0)} proves the Wasserstein bound in the Gaussian setting. The corresponding bound in the empirical setting with \ensuremath{p=1} follows by taking \ensuremath{\mathfrak m=\mathrm W} in the proof of Corollary~\ref{cor:w1_empirical_gap_comparison} whenever the Wasserstein minimum is attained. Both verifications use the same event as the corresponding composite bound.
\end{proof}

\subsubsection{Proof of Theorem~\ref{prop:Strictly improvement condition}}
\begin{proof}
By definition, \ensuremath{B_g(f_x,\gamma)<B_{\mathrm W}(f_x)} holds exactly when some \ensuremath{\beta\ne0} satisfies \ensuremath{[B_{\mathrm W}(f_x)-\rho(\beta;f_x)]/\omega_g(\beta)>\gamma}. Taking the supremum over \ensuremath{\beta\ne0} gives the MGE criterion. In the comparison for the Gaussian model in Section~\ref{subsec:mge_value}, the difference of the stated bounds is \ensuremath{2\varepsilon_N[B_{\mathrm W}(f_{x_0})-B_g(f_{x_0},\gamma_N)]}, and \ensuremath{\varepsilon_N>0}. In the \hyperref[subsec:mge_value]{comparison for the empirical 1-Wasserstein model}, this criterion applies at \ensuremath{(f_{x_0},\bar\gamma_N)}, since \ensuremath{\bar\varepsilon_N>0}.

For the maximal-gradient corollary and the table calculations below, we also establish an auxiliary subgradient identity.

\textbf{Auxiliary MGE identity.}
Write \ensuremath{R=\rho(0;f_x)=B_{\mathrm W}(f_x)}. The finite convex function \ensuremath{\rho(\cdot;f_x)} has a nonempty compact subdifferential at zero. For \ensuremath{\gamma\ge0}, the convex optimality condition gives
\[
\begin{aligned}
B_g(f_x,\gamma) =R\Longleftrightarrow 0\in\partial_\beta\rho(0;f_x)+\gamma\partial\omega_g(0).
\end{aligned}
\]
Since \ensuremath{\partial\omega_g(0)=\{u:g(u)\le1\}}, the inclusion is equivalent to \ensuremath{\min_{u\in\partial_\beta\rho(0;f_x)}g(u)\le\gamma}. Hence, for every \ensuremath{\gamma\ge0},
\[
\begin{aligned}
\eta_g(f_x)>\gamma \Longleftrightarrow B_g(f_x,\gamma)<R\Longleftrightarrow\gamma<\min_{u\in\partial_\beta\rho(0;f_x)}g(u).
\end{aligned}
\] Consequently, \ensuremath{\max\{\eta_g(f_x),0\}=\min_{u\in\partial_\beta\rho(0;f_x)}g(u)}.
\end{proof}

\subsubsection{Proof of Corollary~\ref{cor:mge_maximal_gradients}}
\begin{proof} Set \ensuremath{r=q/(q-1)}, \ensuremath{R=B_{\mathrm W}(f_x)}, and \ensuremath{J_r(v)=\nabla\|\cdot\|_r(v)} for \ensuremath{v\ne0}. Global Lipschitz continuity makes \ensuremath{\mathcal G_{f_x}} nonempty and compact. Nonconstancy gives \ensuremath{R>0}, so \ensuremath{\mathcal A_{f_x}} is also nonempty and compact.

The mean-value theorem for differentiable losses and the subgradient inequality for convex losses bound the residual modulus by the supremum of the dual norms of the residual gradients or subgradients. Testing unit directions at each point gives the converse. Let \ensuremath{\mathcal K_{f_x}=\operatorname{conv}\{J_r(\zeta):\zeta\in\mathcal A_{f_x}\}}. Apply the directional maximum rule to \ensuremath{\rho(\beta;f_x)=\max_{\zeta\in\mathcal G_{f_x}}\|\zeta-\beta\|_r}. Since the dual norm is differentiable at every \ensuremath{\zeta\in\mathcal A_{f_x}},\[\rho'(0;v)=\max_{\zeta\in\mathcal A_{f_x}}\{-J_r(\zeta)^\top v\}=\max_{u\in-\mathcal K_{f_x}}u^\top v.\]Thus \ensuremath{\partial_\beta\rho(0;f_x)=-\mathcal K_{f_x}}. The MGE subgradient formula and symmetry of \ensuremath{g} give \ensuremath{\max\{\eta_g(f_x),0\}=\min_{u\in\mathcal K_{f_x}}g(u)}.

If \ensuremath{\mathcal A_{f_x}=\{\zeta^*\}}, then \ensuremath{\mathcal K_{f_x}=\{J_r(\zeta^*)\}} with \ensuremath{J_r(\zeta^*)\ne0}, proving (I). Compactness and strict separation give \ensuremath{0\notin\mathcal K_{f_x}} if and only if some \ensuremath{v} satisfies \ensuremath{\min_{\zeta\in\mathcal A_{f_x}}J_r(\zeta)^\top v>0}. This is the common-direction condition in (II), and \ensuremath{\min_{u\in\mathcal K_{f_x}}g(u)>0} proves its conclusion.

Finally, compactness of \ensuremath{\mathcal K_{f_x}} and the MGE formula give \ensuremath{0\in\mathcal K_{f_x}} if and only if \ensuremath{\eta_g(f_x)\le0}. Then \ensuremath{0\in\partial_\beta\rho(0;f_x)}, so \ensuremath{\rho(\beta;f_x)\ge R} and \ensuremath{\beta=0} attains \ensuremath{B_g(f_x,\gamma)=R} for all \ensuremath{\gamma\ge0}, proving (III). A singleton maximal-gradient set excludes (III), and strict separation partitions the remaining configurations into (II) and (III).\end{proof}

\subsubsection{MGE formulas in Table~\ref{tab:mge_applications_mm_em}}\label{ec:subsec:mge_applications}
Table~\ref{tab:mge_applications_mm_em} reports geometric classes and MGE values under MM and EM for representative nonconstant Lipschitz losses on \ensuremath{\mathbb R^d}, with decisions and loss parameters held fixed.

\begingroup
\newdimen\mgebasewidth
\mgebasewidth=\textwidth
\begin{table}[!htbp]
\centering
\caption{Representative losses and MGE under MM and EM.}\label{tab:mge_applications_mm_em}
\footnotesize%
\setlength{\tabcolsep}{3pt}%
\renewcommand{\arraystretch}{1.10}%
\resizebox{\linewidth}{!}{\begin{tabular}{@{}p{0.21\mgebasewidth}p{0.17\mgebasewidth}p{0.27\mgebasewidth}p{0.065\mgebasewidth}>{\raggedright\arraybackslash}p{\dimexpr0.285\mgebasewidth-8\tabcolsep\relax}>{\raggedright\arraybackslash}p{0.14\mgebasewidth}>{\raggedright\arraybackslash}p{0.165\mgebasewidth}@{}}
\toprule
\textbf{Domain} & \textbf{Representative loss} & \textbf{Loss form} & \textbf{Class} & \ensuremath{\bm{\eta_g}} & \ensuremath{\bm\eta_{\rm MM}} & \ensuremath{\bm\eta_{\rm EM}}\\
\midrule
\raggedright\textbf{Machine learning}\newline\scriptsize Projection losses: \ensuremath{z=a^\top\xi+b}, \ensuremath{a\in\mathbb R^d\setminus\{0\}}, \ensuremath{b\in\mathbb R}. Label-signed features for binary classification. Componentwise losses: fixed target \ensuremath{s\in\mathbb R^d}, \ensuremath{j\in[d]}. \ensuremath{\psi}: absolute, insensitive, or Huber.  & \multicolumn{6}{l@{}}{\begin{tabular}[t]{@{}p{0.17\mgebasewidth}p{0.27\mgebasewidth}p{0.065\mgebasewidth}>{\raggedright\arraybackslash}p{\dimexpr0.285\mgebasewidth-8\tabcolsep\relax}>{\raggedright\arraybackslash}p{0.14\mgebasewidth}>{\raggedright\arraybackslash}p{0.165\mgebasewidth}@{}}
\raggedright Hinge / logistic & \ensuremath{(1-z)_+}, \ensuremath{\log(1+e^{-z})} & I & \ensuremath{g(J_r(a))} & \ensuremath{\Phi_{\rm MM}(a)} & \ensuremath{\Phi_{\rm EM}(a)}\\
\raggedright Absolute / insensitive regression & \ensuremath{|z|}, \ensuremath{(|z|-\nu)_+}, \ensuremath{\nu>0} & III & \ensuremath{-\frac{\mathbf1_{\{d=1\}}}{\omega_g(e_1)}} & \ensuremath{-\mathbf1_{\{d=1\}}} & \ensuremath{-\mathbf1_{\{d=1\}}/\sigma_1}\\
\raggedright Huber regression & \ensuremath{\frac12[z^2-(|z|-\nu)_+^2]}, \ensuremath{\nu>0} & III & \ensuremath{-\frac{\mathbf1_{\{d=1\}}}{\omega_g(e_1)}} & \ensuremath{-\mathbf1_{\{d=1\}}} & \ensuremath{-\mathbf1_{\{d=1\}}/\sigma_1}\\
\raggedright Quantile regression & \ensuremath{\tau z_++(1-\tau)(-z)_+}, \ensuremath{0<\tau<1} & I / III & \ensuremath{g(J_r(a))} if \ensuremath{\tau\ne1/2}\newline \ensuremath{-\frac{\mathbf1_{\{d=1\}}}{\omega_g(e_1)}} if \ensuremath{\tau=1/2} & \ensuremath{\Phi_{\rm MM}(a)\ \text{if }\tau\ne\tfrac12}\newline\ensuremath{-\mathbf1_{\{d=1\}}\ \text{if }\tau=\tfrac12} & \ensuremath{\Phi_{\rm EM}(a)\ \text{if }\tau\ne\tfrac12}\newline\ensuremath{-\mathbf1_{\{d=1\}}/\sigma_1\ \text{if }\tau=\tfrac12}\\
\raggedright Separable softplus & \ensuremath{\sum_j\log(1+e^{\theta_j\xi_j})}, \ensuremath{\theta\ne0} & I & \ensuremath{g(J_r(\theta))} & \ensuremath{\Phi_{\rm MM}(\theta)} & \ensuremath{\Phi_{\rm EM}(\theta)}\\
\raggedright Multivariate symmetric residuals & \ensuremath{\sum_j\psi(\xi_j-s_j)}  & III & \ensuremath{-\frac{d^{-1/q}}{\max_{j\in[d]}\omega_g(e_j)}} & \ensuremath{-d^{-1/q}} & \ensuremath{-d^{-1/q}/\sigma_{\max}}\\
\raggedright Multiclass softmax & \ensuremath{\log\sum_k e^{w_k^\top\xi+c_k}}\newline \ensuremath{{}-(w_y^\top\xi+c_y)}, fixed \ensuremath{y} & I/II/III &  \ensuremath{\max\limits_{\omega_g(v)=1}\min\limits_{k\in I}\allowbreak J_r(w_k-w_y)^\top v} & \ensuremath{S_{\rm MM}(V_{\rm sm})} & \ensuremath{S_{\rm EM}(V_{\rm sm})}\\
\end{tabular}}\\
\midrule
\raggedright\textbf{Portfolio}\newline\scriptsize \ensuremath{z=-x^\top\xi}, with portfolio vector \ensuremath{0\ne x\in\mathbb R^d}. & \multicolumn{6}{l@{}}{\begin{tabular}[t]{@{}p{0.17\mgebasewidth}p{0.27\mgebasewidth}p{0.065\mgebasewidth}>{\raggedright\arraybackslash}p{\dimexpr0.285\mgebasewidth-8\tabcolsep\relax}>{\raggedright\arraybackslash}p{0.14\mgebasewidth}>{\raggedright\arraybackslash}p{0.165\mgebasewidth}@{}}
\raggedright CVaR integrand & \ensuremath{t+(z-t)_+/(1-\alpha)}, \mbox{\ensuremath{0<\alpha<1}}, \ensuremath{t\in\mathbb R} & I & \ensuremath{g(J_r(x))} & \ensuremath{\Phi_{\rm MM}(x)} & \ensuremath{\Phi_{\rm EM}(x)}\\
\raggedright Mean--CVaR & \raggedright\ensuremath{z+\rho_{\mathrm R}t+\frac{\rho_{\mathrm R}}{1-\alpha}(z-t)_+}, \ensuremath{\rho_{\mathrm R}\ge0}, \mbox{\ensuremath{0<\alpha<1}}, \ensuremath{t\in\mathbb R} & I & \ensuremath{g(J_r(x))} & \ensuremath{\Phi_{\rm MM}(x)} & \ensuremath{\Phi_{\rm EM}(x)}\\
\end{tabular}}\\
\midrule
\raggedright\textbf{Inventory}\newline\scriptsize Fixed target/order vector \ensuremath{s\in\mathbb R^d}, \ensuremath{j\in[d]}. Newsvendor: \ensuremath{c_j^+,c_j^->0} and \ensuremath{\{\zeta_k\}_{k=1}^K=\prod_{j=1}^d\{-c_j^-,c_j^+\}}. & \multicolumn{6}{l@{}}{\begin{tabular}[t]{@{}p{0.17\mgebasewidth}p{0.27\mgebasewidth}p{0.065\mgebasewidth}>{\raggedright\arraybackslash}p{\dimexpr0.285\mgebasewidth-8\tabcolsep\relax}>{\raggedright\arraybackslash}p{0.14\mgebasewidth}>{\raggedright\arraybackslash}p{0.165\mgebasewidth}@{}}
\raggedright Multi-item newsvendor & \ensuremath{\sum_j c_j^+(\xi_j-s_j)_++\sum_j c_j^-(s_j-\xi_j)_+} & I/II/III &  \ensuremath{\max\limits_{\omega_g(v)=1}\min\limits_{k\in I}\allowbreak J_r(\zeta_k)^\top v} & \ensuremath{S_{\rm MM}(V_c)} & \ensuremath{S_{\rm EM}(V_c)}\\
\raggedright Maximum component shortfall & \ensuremath{\max\{0,\max\limits_j(\xi_j-s_j)\}}, \ensuremath{d\ge2} & II & \ensuremath{\min\limits_{\lambda\in\mathbb R_+^d:\mathbf1^\top\lambda=1}g(\lambda)}  & \ensuremath{1/d} & \ensuremath{\Psi_{\rm EM}(E_d)}\\
\end{tabular}}\\
\midrule
\raggedright\textbf{Stochastic programming}\newline\scriptsize \ensuremath{\zeta_k\in\mathbb R^d}, \ensuremath{b_k\in\mathbb R}, \ensuremath{k\in[K]}. & \multicolumn{6}{l@{}}{\begin{tabular}[t]{@{}p{0.17\mgebasewidth}p{0.27\mgebasewidth}p{0.065\mgebasewidth}>{\raggedright\arraybackslash}p{\dimexpr0.285\mgebasewidth-8\tabcolsep\relax}>{\raggedright\arraybackslash}p{0.14\mgebasewidth}>{\raggedright\arraybackslash}p{0.165\mgebasewidth}@{}}
\raggedright Finite polyhedral recourse & \ensuremath{\max_k\{\zeta_k^\top\xi+b_k\}} & I/II/III &  \ensuremath{\max\limits_{\omega_g(v)=1}\min\limits_{k\in I}\allowbreak J_r(\zeta_k)^\top v} & \ensuremath{S_{\rm MM}(V_{\rm rec})} & \ensuremath{S_{\rm EM}(V_{\rm rec})}\\
\end{tabular}}\\
\bottomrule
\end{tabular}}
\end{table}
\endgroup

The indicator \ensuremath{\mathbf1_{\{d=1\}}} equals one in dimension one and zero otherwise. Write \ensuremath{\sigma_j=\sqrt{\hat\Sigma_{jj}}} and \ensuremath{\sigma_{\max}=\max_j\sigma_j}. For the \ensuremath{\ell_q} ground norm with \ensuremath{1<q<\infty} and \ensuremath{r=q/(q-1)}, define
\[
J_r(v)=\frac{(\sgn(v_j)|v_j|^{r-1})_{j=1}^d}{\|v\|_r^{r-1}},~ v\ne0,\qquad \Phi_{\rm MM}(v)=\|J_r(v)\|_\infty,\qquad
\Phi_{\rm EM}(v)=\|\hat\Sigma^{-1/2}J_r(v)\|_2.
\]

For a slope tuple \ensuremath{V=(v_k)_{k=1}^K} in \ensuremath{\mathbb R^d} with \ensuremath{L_r(V)=\max_{k\in[K]}\|v_k\|_r>0}, set \ensuremath{I=I(V)=\{k\in[K]:\|v_k\|_r=L_r(V)\}} and define
\[
S_{\rm MM}(V)=\max_{\|u\|_1=1}\min_{k\in I(V)}J_r(v_k)^\top u,\qquad
S_{\rm EM}(V)=\max_{\|\hat\Sigma^{1/2}u\|_2=1}\min_{k\in I(V)}J_r(v_k)^\top u.
\]
Use \ensuremath{V_{\rm sm}=(w_k-w_y)_{k=1}^K} and \ensuremath{V_{\rm rec}=(\zeta_k)_{k=1}^K} for softmax and polyhedral recourse, respectively. For newsvendor, \ensuremath{V_c} enumerates \ensuremath{\prod_{j=1}^d\{-c_j^-,c_j^+\}}. For component shortfall, set \ensuremath{E_d=(e_1,\ldots,e_d)}, and define
\[
\Psi_{\rm EM}(E_d)=\min_{\lambda\in\mathbb R_+^d:\mathbf1^\top\lambda=1}\|\hat\Sigma^{-1/2}\lambda\|_2,
\]
where \ensuremath{\mathbf1=(1,\ldots,1)^\top}.

Under the assumptions of Corollary~\ref{cor:mge_maximal_gradients}, monotonicity of convex secant slopes and the directional maximum rule give the signed identity
\[
\eta_g(f_x)=\max_{\omega_g(v)=1}[-\rho'(0;v)]
=\max_{\omega_g(v)=1}\min_{\zeta\in\mathcal A_{f_x}}J_r(\zeta)^\top v.
\]
This identity also covers negative MGE values. Norm duality gives the class I entries. The entries for symmetric losses follow from the maximal-gradient images \ensuremath{\{\pm J_r(a)\}} for symmetric projection losses and \ensuremath{d^{-1/q}\{\pm1\}^d} for symmetric component losses. For the pair \ensuremath{\{\pm J_r(a)\}}, a nonzero orthogonal direction gives a zero maximum when \ensuremath{d>1}. In dimension one the only directions are \ensuremath{\pm e_1/\omega_g(e_1)}, giving \ensuremath{-1/\omega_g(e_1)}. For symmetric component losses, \ensuremath{\omega_g(u)\le\|u\|_1\max_j\omega_g(e_j)} with equality on a maximizing coordinate axis.

For a finite set of slopes, strict convexity of the dual norm makes each maximal-norm slope an exposed point. Along an exposing ray, its affine piece eventually dominates all pieces with different slopes. Their total softmax weight tends to zero. This gives the claimed gradients or gradient limits and hence \ensuremath{S_{\rm MM}} and \ensuremath{S_{\rm EM}}. For component shortfall, the simplex generated by \ensuremath{e_1,\ldots,e_d} excludes zero, so minimizing \ensuremath{g} over it gives the MM and EM entries.

\section[Algorithmic Details and Proofs for Section~\ref{sec:recession_algorithm}]{Algorithmic Details and Proofs for Section~\ref{sec:recession_algorithm}}\label{ec:sec:recession_proofs}
For the $p=1$ empirical model of Section~\ref{sec:recession_algorithm}, this section establishes the saddle-point reformulation, then presents the implementation, stopping rule, and convergence proof for RG-PDS.

\subsection[Proof of Proposition~\ref{prop:recession_shared}]{Proof of Proposition~\ref{prop:recession_shared}}\label{ec:subsec:recession_shared}
We combine Corollary~\ref{cor:exact_w1_regularization} with the recession representation to prove Proposition~\ref{prop:recession_shared}.

\begin{proof}[Proof of Proposition~\ref{prop:recession_shared}]
\textit{Recession reduction.}
For a set $\mathcal D$, let $I_{\mathcal D}$ be zero on the set and $+\infty$ otherwise. Let $\mathcal C_{\rm rec}$ denote the shared constraint set
\begin{equation*}
\mathcal C_{\rm rec}=\{w:\|a_j(x)-\beta\|_{*}\le\lambda,\ j\in[J]\}.
\end{equation*}
Convexity and the finite recession representation give the residual Lipschitz modulus $\rho(\beta;f_x)$ as
\begin{equation*}
\rho(\beta;f_x)=\sup_{\|v\|_q\le1}\{f_x^\infty(v)-\beta^\top v\}=\max_{j\in[J]}\|a_j(x)-\beta\|_{*}.
\end{equation*}
Indeed, increments are bounded by recession growth, and the reverse bound follows by taking recession limits. The finite recession representation makes \ensuremath{f_x} globally Lipschitz. Corollary~\ref{cor:exact_w1_regularization}, applied on the singleton decision set \ensuremath{\{x\}} with \ensuremath{\mathbb Q=\mathbb P_N}, gives \ensuremath{V_N^{\mathrm C}(x)=V_N(x)+\inf_{\beta\in\mathbb R^d}\{\varepsilon\rho(\beta;f_x)+\delta\omega_g(\beta)\}}. Introducing \ensuremath{\lambda\ge\rho(\beta;f_x)} and taking the infimum over \ensuremath{x} yields the shared constraints. Set \ensuremath{\mathcal W_0=\mathcal X\times\mathbb R_+\times\mathbb R^d}.
Consequently, the empirical model is exactly represented by
\begin{equation*}
\inf_{w\in\mathcal W_0}\{V_N(x)+\varepsilon\lambda+\delta\omega_g(\beta)+I_{\mathcal C_{\rm rec}}(w)\}.
\end{equation*}

\textit{Saddle-point splitting.}
The empirical objective admits the computational splitting
\begin{equation*}
V_N(x)=r_N(x)+H(Aw+b),\qquad
H(z)=\frac1N\sum_{i=1}^N\ell_i(z_i),\qquad
w=(x,\lambda,\beta).
\end{equation*}
Here \ensuremath{(Aw+b)_i=A_i x+b_i} for \ensuremath{i\in[N]}, and the columns of \ensuremath{A} corresponding to \ensuremath{\lambda} and \ensuremath{\beta} are zero.  The reformulation \eqref{eq:smooth_saddle} follows by conjugating the empirical and geometric terms.

The recession-constraint indicator has the norm-cone representation for any $a\in\mathbb R^d$
\begin{equation*}
\mathcal Q_q=\{(d,s):\|d\|_q\le s\},\qquad
I_{\{\|a\|_{*}\le\lambda\}}=\sup_{(d,s)\in\mathcal Q_q}\{d^\top a-\lambda s\}.
\end{equation*}
 The variables $(d,s)$ represent recession directions and their scales.
For the selected moment specification, let $M_g$ be a fixed linear map and $\mathcal B_g$ a nonempty compact convex set such that
\begin{equation}\label{eq:recession_moment_split}
\delta\omega_g(\beta)=\sup_{r\in\mathcal B_g}r^\top M_g\beta.
\end{equation}
The two moment specifications are specialized below.

With loss dual $\nu$, recession pairs $u=((d_j,s_j))_{j=1}^J$, and moment dual $r$, these representations give the exact splitting
\begin{equation*}
\begin{gathered}
\varphi(w)=0,\qquad g_s(w)=r_N(x)+\varepsilon\lambda+I_{\mathcal W_0}(w),\\
K_sw+d_s=\bigl(Aw+b,\ (B_jx+c_j-\beta,-\lambda)_{j=1}^J,\ M_g\beta\bigr),\qquad h^*(y)=H^*(\nu)+I_{\mathcal Q_q^J}(u)+I_{\mathcal B_g}(r),
\end{gathered}
\end{equation*} where $y=(\nu,u,r)$ and $H^*$ is the convex conjugate of $H$.

If $H(Aw+b)$ satisfies the curvature condition in Assumption~\ref{ass:smooth_splitting}, set $\varphi(w)=H(Aw+b)$ and remove the empirical-loss block \ensuremath{Aw+b}, $H^*(\nu)$, and $\nu$ from $K_sw+d_s$, $h^*$, and $y$, respectively.
The subscript on $\mathcal B_g,M_g$ indexes the moment specification.
\end{proof}

\paragraph{MM and EM specializations.} The two specifications are
\begin{equation*}
\begin{aligned}
\mathrm{MM}:\quad & M_g=I,\quad \mathcal B_g=[-\delta,\delta]^d,\\
\mathrm{EM}:\quad & M_g=\hat\Sigma^{1/2},\quad \mathcal B_g=\{r:\|r\|_2\le\delta\}.
\end{aligned}
\end{equation*}
The EM matrix is fixed. Both moment sets are nonempty, compact, and convex, including at $\delta=0$. Their support functions give the corresponding moment penalties.

\subsection[Step Sizes and Anderson Acceleration]{Step Sizes and Anderson Acceleration}\label{ec:subsec:rgpds_implementation}
\textit{Step sizes.} For \ensuremath{0<\theta<1}, we construct diagonal matrices with entries \ensuremath{(T_0)_{jj}=\theta/\sum_i|(K_s)_{ij}|} and \ensuremath{(S_0)_{ii}=\theta/\sum_j|(K_s)_{ij}|}. For zero rows or columns, choose arbitrary positive step sizes. Within each coupled Euclidean projection block, the minimum of the corresponding step sizes is used. The resulting matrices satisfy \ensuremath{\|S_0^{1/2}K_sT_0^{1/2}\|\le\theta<1}. To obtain the diagonal majorizer, fix positive weights \(v_j>0\) and set \ensuremath{(H_s)_{jj}=\bigl(\sum_\ell|(Q_s)_{j\ell}|v_\ell\bigr)/v_j}. This yields \ensuremath{H_s\succeq Q_s}.

\textit{Anderson candidates.} Anderson acceleration is applied with a limited history of iterates and residuals. Fix a positive integer memory depth \ensuremath{\bar\ell}, and let \ensuremath{\mathcal K_{\rm a}\subseteq\mathbb N} index acceleration iterations. For \ensuremath{k\in\mathcal K_{\rm a}}, store \ensuremath{(\zeta^{k-1},r_k^0)} and retain at most the \ensuremath{\bar\ell+1} most recent pairs. Index them by \ensuremath{\mathcal I_k=\{i_0,\ldots,i_{\ell_k}\}} and define
\begin{equation}\label{eq:rgpds_history}
\Delta Z_k=[\zeta^{i_j-1}-\zeta^{i_{j-1}-1}]_{j=1}^{\ell_k},\qquad
\Delta R_k=[r_{i_j}^0-r_{i_{j-1}}^0]_{j=1}^{\ell_k}.
\end{equation}
If fewer than two pairs are available or if \(r_k^0=0\), retain \(v_k^0\). Otherwise, with regularization parameter \(\eta_k\) and Euclidean projection \(\Pi\), compute the Anderson coefficients and the projected candidate
\begin{equation}\label{eq:rgpds_anderson_proposal}
c_k=(\Delta R_k^\top P\Delta R_k+\eta_k I)^{-1}\Delta R_k^\top P r_k^0,\qquad
\widehat\zeta_k=\Pi_{\mathcal D}\bigl(v_k^0-(\Delta Z_k-\Delta R_k)c_k\bigr).
\end{equation}

To evaluate the extrapolated candidate, compute \ensuremath{\widehat v_k=\mathcal R\widehat\zeta_k} and \ensuremath{\widehat r_k=\widehat\zeta_k-\widehat v_k}. With residual reduction factor \ensuremath{c_r} and perturbation tolerance \ensuremath{e_k}, select \(\widehat\zeta_k\) whenever \ensuremath{\|\widehat r_k\|_{P}\le c_r\|r_k^0\|_{P}} and \ensuremath{\|\widehat\zeta_k-v_k^0\|_{P}\le e_k}. If this test fails, a halfspace correction is attempted with the same extrapolated candidate. Set \ensuremath{\psi_k=\langle P\widehat r_k,\zeta^{k-1}-\widehat v_k\rangle-(\chi/4)\|\widehat r_k\|_{P}^2}. Let \ensuremath{s_0} be the acceptance threshold for the halfspace correction and \ensuremath{\vartheta} its relaxation parameter. If \ensuremath{\widehat r_k\ne0}, \ensuremath{\psi_k>0}, and \ensuremath{\psi_k\ge s_0\|r_k^0\|_{P}\|\widehat r_k\|_{P}}, select the corrected candidate
\begin{equation}\label{eq:rgpds_halfspace_correction}
\Pi_{\mathcal D}\left(\zeta^{k-1}-\vartheta\frac{\psi_k}{\|\widehat r_k\|_{P}^2}\widehat r_k\right).
\end{equation}
If neither test succeeds, the candidate is set to \(v_k^0\). The accepted iterate \(\zeta^k\) is set to the selected candidate whenever it belongs to \(\mathcal A_k\). Otherwise, or if acceleration is skipped, set \(\zeta^k=v_k^0\).

\subsection{Primal--Dual Bounds and Stopping}\label{ec:subsec:rgpds_bounds_and_stopping}
The bounds below certify the returned decision and justify the stopping rule~\eqref{eq:recession_stop}.

Using the splitting from Section~\ref{ec:subsec:recession_shared}, introduce $z=Aw+b$ with multiplier $\nu$. For the complete dual vector $y=(\nu,(d_j,s_j)_{j=1}^J,r)$, set
\begin{equation}\label{eq:recession_operator}
\setlength{\jot}{0pt}\begin{aligned}
G(w,z)&=r_N(x)+\varepsilon\lambda+H(z)+I_{\mathcal W_0}(w),\\
\mathbf K(w,z)+d_0&=\bigl(Aw+b-z,\ (a_j(x)-\beta,-\lambda)_{j=1}^J,\ M_g\beta\bigr),\\
d_0&=\bigl(b,(c_j,0)_{j=1}^J,0\bigr),\\
\mathcal Y_0&=\mathbb R^{\dim z}\times\mathcal Q_q^J\times\mathcal B_g.
\end{aligned}
\end{equation}
Write $\mathbf K_w$ for the columns of the linear map $\mathbf K$ associated with $w$ and $\mathscr L(w,z,y)=G(w,z)+\langle\mathbf K(w,z)+d_0,y\rangle$.

\begin{proposition}[Original-model primal and dual bounds]\label{prop:rgpds_primal_dual_bounds}
Under the conditions of Proposition~\ref{prop:recession_shared}, assume that \ensuremath{F_N^{\mathrm C}} is finite. Then the following bounds hold.
\begin{itemize}
\item[(i)] For any $\bar w_K=(\bar x_K,\bar\lambda_K,\bar\beta_K)\in\mathcal W_0$ with $r_N(\bar x_K)<\infty$, define
\begin{equation*}
\lambda_K^+=\max\{\bar\lambda_K,\max_{j\in[J]}\|a_j(\bar x_K)-\bar\beta_K\|_{*}\},
~U(\bar w_K)=V_N(\bar x_K)+\varepsilon\lambda_K^++\delta\omega_g(\bar\beta_K).
\end{equation*}
Then $V_N^{\mathrm C}(\bar x_K)\le U(\bar w_K)$.
\item[(ii)] For any $\widehat y=(\widehat\nu,(\widehat d_j,\widehat s_j)_{j=1}^J,\widehat r)\in\mathcal Y_0$ with $H^*(\widehat\nu)<\infty$, define
\begin{equation*}
D(\widehat y)=\inf_{w\in\mathcal W_0}
\bigl\{r_N(x)+\varepsilon\lambda+(\mathbf K_w^\top\widehat y)^\top w\bigr\}
+d_0^\top\widehat y-H^*(\widehat\nu).
\end{equation*}
Then $D(\widehat y)\le F_N^{\mathrm C}$, with $D(\widehat y)=-\infty$ allowed.
\end{itemize}
Consequently, whenever $D(\widehat y)>-\infty$, the returned decision satisfies
\begin{equation}\label{ec:eq:rgpds_bound_gap}
D(\widehat y)\le F_N^{\mathrm C}\le V_N^{\mathrm C}(\bar x_K)\le U(\bar w_K),\qquad
0\le V_N^{\mathrm C}(\bar x_K)-F_N^{\mathrm C}\le U(\bar w_K)-D(\widehat y).
\end{equation}
\end{proposition}

\begin{proof}[Proof of Proposition~\ref{prop:rgpds_primal_dual_bounds}]
The repair \ensuremath{\lambda_K^+} satisfies every shared constraint, giving \ensuremath{F_N^{\mathrm C}\le V_N^{\mathrm C}(\bar x_K)\le U(\bar w_K)} with \ensuremath{x_{\rm f}(\bar w_K)=\bar x_K}.

For part (ii), eliminating \ensuremath{z} gives \ensuremath{\inf_z\{H(z)-\langle z,\widehat\nu\rangle\}=-H^*(\widehat\nu)}. The exact splitting and weak duality imply
\begin{equation*}
D(\widehat y)=\inf_{w,z}\mathscr L(w,z,\widehat y)
\le\inf_{w,z}\sup_{y\in\mathcal Y_0}\mathscr L(w,z,y)=F_N^{\mathrm C}.
\end{equation*}
Combining the two bounds proves \eqref{ec:eq:rgpds_bound_gap}.
\end{proof}

\begin{proposition}[Finite certificates on optimizer-containing domains]\label{ec:prop:rgpds_compact_certificate}
Under Proposition~\ref{prop:rgpds_primal_dual_bounds}, let \ensuremath{\mathcal B\subseteq\mathcal W_0} be compact and convex and contain an optimizer \ensuremath{w^*}. Restriction preserves the value. If the original splitting admits a saddle point, so does the restriction. For every feasible complete dual vector \ensuremath{\widehat y},
\begin{equation}\label{ec:eq:rgpds_compact_lower}
D_{\mathcal B}(\widehat y)=\min_{w\in\mathcal B}\{r_N(x)+\varepsilon\lambda+(\mathbf K_w^\top\widehat y)^\top w\}+d_0^\top\widehat y-H^*(\widehat\nu)
\end{equation}
is finite and satisfies \ensuremath{D_{\mathcal B}(\widehat y)\le F_N^{\mathrm C}}. The upper repair remains valid in the original domain, and the bound updates apply with \ensuremath{D_{\mathcal B}} in place of \ensuremath{D}.
\end{proposition}
\begin{proof}
An optimizer in \ensuremath{\mathcal B} preserves the value. Lower semicontinuity and compactness give a finite attained minimum, and weak duality gives the lower bound. An original optimal dual component and \ensuremath{w^*} satisfy the saddle inequalities on \ensuremath{\mathcal B}.
\end{proof}

Evaluate bounds in the original coordinates. For a fully proximal candidate \ensuremath{v}, use \ensuremath{\widehat y(v)=v_y}. For the smooth splitting, set \ensuremath{\widehat y(v)=(\nu(v),v_y)} with \ensuremath{\nu(v)\in\partial H(Av_w+b)}, which exists and satisfies \ensuremath{H^*(\nu(v))<\infty}. Use \ensuremath{D_{\mathcal B}} on a compact optimizer-containing domain. Otherwise \ensuremath{D} may equal \ensuremath{-\infty}, and an approximate infimum must itself be a valid lower bound.

\textit{Bound updates and stopping.} For \ensuremath{w=(x,\lambda,\beta)}, the upper bound repairs only \ensuremath{\lambda}, so the associated feasible decision is \ensuremath{x_{\rm f}(w)=x}. Let \ensuremath{\bar\zeta_k=k^{-1}\sum_{j=1}^k\zeta^j} denote the average of the accepted iterates. The smallest upper bound \(\overline U_k\) and the largest lower bound \(\underline D_k\) obtained so far are retained, together with the feasible decision \(\widetilde x_k\) associated with \(\overline U_k\). Weak duality for the composite optimal value \(F_N^{\mathrm C}\) yields
\begin{equation*}
0\le V_N^{\mathrm C}(\widetilde x_k)-F_N^{\mathrm C}\le\overline U_k-\underline D_k.
\end{equation*}
At each bound-evaluation iteration \ensuremath{k\in\mathcal K_{\rm b}\subseteq\mathbb N}, set \ensuremath{\mathcal V_k=\{\zeta^k,\bar\zeta_k,v_k^0\}} and choose \ensuremath{v_k^U\in\arg\min_{v\in\mathcal V_k}U(v_w)}. Update the historical bounds and the associated feasible decision by
\begin{equation}\label{eq:rgpds_bound_update}
\begin{aligned}
(\overline U_k,\widetilde x_k)&=\begin{cases}
(U((v_k^U)_w),x_{\rm f}((v_k^U)_w)),&\text{if }U((v_k^U)_w)<\overline U_{k-1},\\
(\overline U_{k-1},\widetilde x_{k-1}),&\text{otherwise},
\end{cases}\\
\underline D_k&=\max\{\underline D_{k-1},\max_{v\in\mathcal V_k}D(\widehat y(v))\}.
\end{aligned}
\end{equation} On other iterations retain all three quantities. Given prescribed absolute and relative tolerances \(e_{\rm abs},e_{\rm rel}\ge0\), the algorithm terminates once both bounds are finite and
\begin{equation}\label{eq:recession_stop}
\overline U_k-\underline D_k\le e_{\rm abs}+e_{\rm rel}\max\{1,|\overline U_k|,|\underline D_k|\},
\end{equation}
returning \ensuremath{\widetilde x_k} together with \ensuremath{(\underline D_k,\overline U_k)}. The bounds in~\eqref{ec:eq:rgpds_bound_gap} give the stated objective tolerance whenever both historical bounds are finite and~\eqref{eq:recession_stop} holds. For the compact-domain formulation, Corollary~\ref{ec:cor:rgpds_eventual_certificate} provides sufficient conditions under which the bound gap tends to zero and the stopping criterion is met after finitely many bound evaluations for any positive tolerance.

\begin{corollary}[Eventual original-model certification]\label{ec:cor:rgpds_eventual_certificate}
For either splitting in Appendix~\ref{ec:subsec:recession_shared}, replace $\mathcal W_0$ by a domain $\mathcal B$ satisfying Proposition~\ref{ec:prop:rgpds_compact_certificate}. Suppose the resulting splitting and execution satisfy the assumptions of Theorem~\ref{thm:smooth_global}, and $\mathcal K_{\rm b}$ is infinite. With $U$, $D_{\mathcal B}$, and the complete dual input above, the historical updates satisfy
\begin{equation*}
\overline U_k\to F_N^{\mathrm C},\qquad \underline D_k\to F_N^{\mathrm C},\qquad \overline U_k-\underline D_k\to0,\qquad k\in\mathcal K_{\rm b}.
\end{equation*}
If $e_{\rm abs}+e_{\rm rel}>0$, the stopping condition holds after finitely many bound evaluations.
\end{corollary}
\begin{proof}
For the sequence generated without stopping, Theorem~\ref{thm:smooth_global} gives $\zeta^k\to\zeta^\infty=(w^\infty,y^\infty)\in Z_s^*$. The acceptance test gives \ensuremath{\|\zeta^k-v_k^0\|_P\le e_k\to0}, so \ensuremath{v_k^0} has the same limit. The proximal inclusion~\eqref{ec:eq:smooth_fb_inclusion} provides bounded subgradients of $g_s$ and $h^*$ at $v_k^0$. Their subgradient inequalities and lower semicontinuity imply convergence of both function values there. The final acceptance condition then bounds $\limsup_k\mathcal F_s(\zeta^k)$ by $\mathcal F_s(\zeta^\infty)$. Continuity of $\varphi$ and lower semicontinuity of the two nonsmooth terms yield $g_s(w^k)\to g_s(w^\infty)$ and $h^*(y^k)\to h^*(y^\infty)$. Since $g_s(w)=r_N(x)+\varepsilon\lambda+I_{\mathcal B}(w)$, also $r_N(x^k)\to r_N(x^\infty)$. Continuity of $H$, the repair $\lambda^+$, and the moment penalty, with $\lambda^+(w^\infty)=\lambda^\infty$, gives $U(w^k)\to F_N^{\mathrm C}$.

Define $m(a)=\min_{v\in\mathcal B}\{r_N(v_x)+\varepsilon v_\lambda+\langle a,v\rangle\}$. Comparing its minimizers gives $|m(a)-m(a')|\le R_{\mathcal B}\|a-a'\|_2$, where $R_{\mathcal B}=\sup_{v\in\mathcal B}\|v\|_2<\infty$. For either splitting,
\begin{equation*}
\begin{aligned}
D_{\mathcal B}(\widehat y(w,y))
=\varphi(w)-\langle\nabla\varphi(w),w\rangle+m(\nabla\varphi(w)+K_s^\top y)+\langle d_s,y\rangle-h^*(y).
\end{aligned}
\end{equation*}
For the fully proximal splitting, $\varphi=0$ and $\widehat y=y$. For the smooth splitting, $\nu\in\partial H(Aw+b)$ gives $A^\top\nu=\nabla\varphi(w)$ and $\langle b,\nu\rangle-H^*(\nu)=\varphi(w)-\langle\nabla\varphi(w),w\rangle$ by the chain rule and Fenchel equality. Continuity of $\varphi,\nabla\varphi,m$ and convergence of $h^*(y^k)$ give the limit of the displayed expression. Stationarity at $\zeta^\infty$ makes $w^\infty$ a minimizer defining $m(\nabla\varphi(w^\infty)+K_s^\top y^\infty)$, so $D_{\mathcal B}(\widehat y(\zeta^k))\to F_N^{\mathrm C}$. As the candidate sets include the accepted iterates,
\begin{equation*}
0\le\overline U_k-\underline D_k\le U(w^k)-D_{\mathcal B}(\widehat y(\zeta^k))\to0,\qquad k\in\mathcal K_{\rm b}.
\end{equation*}
The bounds enclose $F_N^{\mathrm C}$, proving both limits. The stopping threshold is at least $e_{\rm abs}+e_{\rm rel}>0$, which gives finite termination.
\end{proof}

The stopping gap converges asymptotically, whereas the rate in Theorem~\ref{thm:smooth_global} applies to the averaged restricted gap.

\begin{corollary}[Logistic computational domain and comparison set]\label{ec:cor:rgpds_logistic_domain}
Consider the signed augmented logistic model of dimension $d_z$ in Section~\ref{subsec:smooth_reproduction_computation}, with Euclidean ground norm, $\varepsilon>0$, $\delta\ge0$, and MM or EM. Its exact primal objective is $J(x,\lambda,\beta)=V_N(x)+\varepsilon\lambda+\delta\omega_g(\beta)$, subject to $\|\beta\|_2\le\lambda$ and $\|x+\beta\|_2\le\lambda$. With $\Lambda=\log(2)/\varepsilon$, an original optimizer exists and every optimizer belongs to
\begin{equation}\label{ec:eq:rgpds_logistic_box}
\mathcal B=[-2\Lambda,2\Lambda]^{d_z}\times[0,\Lambda]\times[-\Lambda,\Lambda]^{d_z}.
\end{equation}
For the smooth splitting, a bounded comparison set containing a saddle point is
\begin{equation}\label{ec:eq:rgpds_logistic_comparison}
\mathcal C_{\mathcal B}=\mathcal B\times\mathcal Q_2(\varepsilon)^2\times\mathcal B_g,\qquad
\mathcal Q_2(\varepsilon)=\{(d,s):\|d\|_2\le s\le\varepsilon\}.
\end{equation}
The cone caps are used only for gap evaluation. Iterations retain the full cone domains.
\end{corollary}
\begin{proof}
The feasible zero solution has objective $\log 2$. Nonnegativity of the objective terms and the norm constraints give $0\le\lambda\le\Lambda$, $\|\beta\|_2\le\lambda$, and $\|x\|_2\le\|x+\beta\|_2+\|\beta\|_2\le2\lambda$ throughout this sublevel. It is nonempty and compact, so the continuous objective attains its minimum, and every optimizer lies in $\mathcal B$. Strict positivity of the logistic loss gives $\lambda<\Lambda$ at each optimizer, making the upper $\lambda$ bound and all coordinate bounds on $x,\beta$ inactive. The point $x=\beta=0,\lambda=\Lambda/2$ lies in the box interior and strictly satisfies both norm constraints, so convex conic duality gives a saddle point. For its cone multipliers, stationarity yields $\varepsilon-s_1-s_2+n_\lambda=0$ with $n_\lambda\in N_{[0,\Lambda]}(\lambda)$ and $n_\lambda\le0$. Thus $s_1+s_2\le\varepsilon$, placing both cone pairs in $\mathcal Q_2(\varepsilon)$, while the moment dual lies in $\mathcal B_g$. For EM, the invertible change $\widetilde r=\hat\Sigma^{1/2}r$ replaces the moment block by $\beta$ and its dual domain by $\{\widetilde r:\|\hat\Sigma^{-1/2}\widetilde r\|_2\le\delta\}$, preserving saddle-point inclusion and the cone caps.
\end{proof}

Here $r_N=0$. For $a=\varepsilon e_\lambda+\mathbf K_w^\top\widehat y$ and $\mathcal B=\prod_j[l_j,u_j]$, the minimum in~\eqref{ec:eq:rgpds_compact_lower} equals $\sum_j\min\{a_jl_j,a_ju_j\}$. The conjugate of $H(z)=N^{-1}\sum_i\log(1+\exp z_i)$ is
\begin{equation*}
H^*(\nu)=N^{-1}\sum_i\{t_i\log t_i+(1-t_i)\log(1-t_i)\},\qquad t_i=N\nu_i\in[0,1],
\end{equation*}
with $0\log0=0$. These formulas give finite lower bounds for every feasible complete dual input. For smooth iterates use $\nu=\nabla H(Aw+b)$, undoing the moment-coordinate change before certificate evaluation.

\subsection{Proof of Theorem~\ref{thm:smooth_global}}\label{ec:subsec:smooth_base}
We first establish an averagedness inequality for the basic update. This auxiliary result controls the residuals in the proof of Theorem~\ref{thm:smooth_global}, where a fixed metric and summable acceleration errors lead to the stated ergodic gap bound.
\begin{lemma}[Averagedness of the basic update]\label{lem:rgpds_averaged_map}
Under Assumptions~\ref{ass:smooth_splitting} and~\ref{ass:rgpds_execution}, the base map is $\alpha_s=2/(4-\chi)$-averaged in the $P$-metric. Specifically, for all $\zeta,\zeta'$,
\begin{equation*}
\|\mathcal R\zeta-\mathcal R\zeta'\|_{P}^2
\le\|\zeta-\zeta'\|_{P}^2-(1-\chi/2)\|(I-\mathcal R)\zeta-(I-\mathcal R)\zeta'\|_{P}^2.
\end{equation*}
\end{lemma}
\begin{proof}[Proof of Lemma~\ref{lem:rgpds_averaged_map}] \textbf{The curvature-loaded metric.} Write
\begin{equation*}
P^{\rm geo}=
\begin{pmatrix}T_0^{-1}&-K_s^\top\\-K_s&S_0^{-1}\end{pmatrix},\qquad P=P^{\rm geo}+\operatorname{diag}(H_s/\chi,0).
\end{equation*}
By Assumption~\ref{ass:rgpds_execution}, the norm of the normalized coupling is strictly below one. The Schur complement then gives \ensuremath{P^{\rm geo}\succ0}. For the diagonal construction in Appendix~\ref{ec:subsec:rgpds_implementation}, weighted Cauchy--Schwarz gives \ensuremath{\|S_0^{1/2}K_sT_0^{1/2}\|\le\theta<1} by the row and column sums.
Taking blockwise minima multiplies the normalized coupling on either side by diagonal contractions. Reciprocal rescaling leaves it unchanged. For the positive weights defining \ensuremath{H_s}, symmetry and \ensuremath{2|u_j u_\ell|\le(v_\ell/v_j)u_j^2+(v_j/v_\ell)u_\ell^2} give \ensuremath{u^\top Q_su\le\sum_{j,\ell}|(Q_s)_{j\ell}|(v_\ell/v_j)u_j^2=u^\top H_su}. Thus \ensuremath{P\succ0} and \ensuremath{\operatorname{diag}(Q_s,0)\preceq\chi P}.
\textbf{The fixed-point map.} Define
\begin{equation*}
\mathcal A_s(w,y)=\begin{pmatrix}\partial g_s(w)+K_s^\top y\\\partial h^*(y)-K_sw-d_s\end{pmatrix},\qquad\mathcal B_s(w,y)=(\nabla\varphi(w),0).
\end{equation*}
The operator $\mathcal A_s$ is maximally monotone as the product of two subdifferentials plus a continuous full-domain skew-linear operator and a constant. The smooth operator is monotone, continuous and defined on the entire space, so $\mathcal A_s+\mathcal B_s$ is maximally monotone as well. Its zero set is the assumed nonempty saddle set $Z_s^*$. Write \ensuremath{d=\zeta-\zeta'}, \ensuremath{A_t=\operatorname{diag}(\nabla^2\varphi(w'+td_w),0)} and \ensuremath{E=\mathcal B_s\zeta-\mathcal B_s\zeta'=\int_0^1 A_t d\,dt}. Since \ensuremath{0\preceq A_t\preceq\chi P}, diagonalizing \ensuremath{P^{-1/2}A_tP^{-1/2}} gives \ensuremath{A_tP^{-1}A_t\preceq\chi A_t}. Jensen's inequality yields \ensuremath{\|E\|_{P^{-1}}^2\le\int_0^1d^\top A_tP^{-1}A_td\,dt\le\chi\langle d,E\rangle}, even for singular \ensuremath{Q_s}. Equivalently,
\begin{equation*}
\langle E,\zeta-\zeta'\rangle\ge\chi^{-1}\|E\|_{(P)^{-1}}^2.
\end{equation*}
The two proximal optimality conditions of the primal-first map give
\begin{equation}\label{ec:eq:smooth_fb_inclusion}
P(\zeta-\mathcal R\zeta)-\mathcal B_s\zeta\in\mathcal A_s(\mathcal R\zeta).
\end{equation}
Thus the fixed points of the base map are exactly $Z_s^*$. Set \ensuremath{v=\mathcal R\zeta-\mathcal R\zeta'} and \ensuremath{r=d-v}. Monotonicity in the two inclusions and completion of the square yield
\begin{equation}\label{ec:eq:smooth_averaged}
\begin{aligned}
\|v\|_{P}^2
&\le\|d\|_{P}^2-\|r\|_{P}^2-2\langle d,E\rangle+2\langle r,E\rangle\\
&\le\|d\|_{P}^2-\|r\|_{P}^2-\frac2\chi\|E\|_{(P)^{-1}}^2+2\langle r,E\rangle\\
&\le\|d\|_{P}^2-(1-\chi/2)\|r\|_{P}^2.
\end{aligned}
\end{equation}
This proves the stated averaged-map inequality.
\end{proof}

The candidate construction in Algorithm~\ref{alg:smooth_recession} uses the history matrices \eqref{eq:rgpds_history} and the final acceptance test \eqref{eq:rgpds_final_acceptance}. For \ensuremath{r=z-\mathcal Rz} and a fixed point \ensuremath{z^*}, expanding the inequality in Lemma~\ref{lem:rgpds_averaged_map} gives \ensuremath{\langle Pr,z^*-\mathcal Rz\rangle\le(\chi/4)\|r\|_P^2}. This yields the guard in~\eqref{eq:rgpds_halfspace_correction}, adapting the construction of \citet{themelis2016supermann}.

\begin{proof}[Proof of Theorem~\ref{thm:smooth_global}]
Consider the iteration with stopping disabled. The gap estimate applies to every completed prefix of a run with early stopping. Fix a saddle point $\zeta^*\in\mathcal C$. The Anderson coefficients are well defined because \ensuremath{\Delta R_k^\top P\Delta R_k+\eta_k I\succ0}. Projection onto the nonempty closed convex set \ensuremath{\mathcal D}, the final acceptance test, and the fallback \ensuremath{v_k^0\in\mathcal A_k} ensure \ensuremath{\zeta^k\in\mathcal A_k}. Set \ensuremath{E=\sum_{k\ge1}e_k<\infty} and \ensuremath{E_2=\sum_{k\ge1}e_k^2<\infty}.
      Set \ensuremath{\underline p=\lambda_{\min}(P)>0} and \ensuremath{\overline p=\lambda_{\max}(P)<\infty}.
Let \ensuremath{d_k=\|\zeta^{k-1}-\zeta^*\|_{P}} and \ensuremath{B=d_1+E}. Averagedness and the final acceptance condition yield
\begin{equation*}
d_{k+1}\le d_k+e_k,\qquad \max\{d_k,\|v_k^0-\zeta^*\|_P\}\le B.
\end{equation*}
Thus, with \ensuremath{c=1-\chi/2>0},
\begin{equation*}
d_{k+1}^2\le d_k^2-c\|r_k^0\|_{P}^2+2Be_k+e_k^2.
\end{equation*}
Here we used \ensuremath{\zeta^k=v_k^0+(\zeta^k-v_k^0)} and \eqref{ec:eq:smooth_averaged}. Telescoping gives
\begin{equation*}
\sum_{k=1}^{\infty}\|\zeta^{k-1}-\mathcal R\zeta^{k-1}\|_{P}^2=\sum_{k\ge1}\|r_k^0\|_{P}^2\le C_{\mathrm R},\qquad C_{\mathrm R}:=\frac1c(d_1^2+2BE+E_2)<\infty.
\end{equation*}
For every \ensuremath{z^*\in Z_s^*}, the same distance estimate gives
\begin{equation*}
\|\zeta^k-z^*\|_P+\sum_{j>k}e_j\le\|\zeta^{k-1}-z^*\|_P+\sum_{j\ge k}e_j.
\end{equation*}
Thus the distance to each saddle point converges. Boundedness, \ensuremath{r_k^0\to0}, and continuity of \ensuremath{\mathcal R} give a cluster point \ensuremath{\zeta^\infty\in\operatorname{Fix}\mathcal R=Z_s^*}. The distance to \ensuremath{\zeta^\infty} has a subsequence tending to zero, hence
\begin{equation*}
\zeta^k\to\zeta^\infty,\qquad v_k^0\to\zeta^\infty,\qquad\bar\zeta_K\to\zeta^\infty.
\end{equation*}
 For $\zeta=(w,y)\in\mathcal C$, put $\ell(v,\zeta)=\mathscr L_s(v_w,y)-\mathscr L_s(w,v_y)$. The inclusion in \eqref{ec:eq:smooth_fb_inclusion}, the subgradient inequalities, and the curvature bound give
\begin{equation}\label{ec:eq:rgpds_gap_step}
\begin{aligned}
\ell(v_k^0,\zeta)&\le\langle Pr_k^0,v_k^0-\zeta\rangle+\tfrac12\|(r_k^0)_w\|_{Q_s}^2,\\
2\ell(v_k^0,\zeta)&\le\|\zeta^{k-1}-\zeta\|_{P}^2-\|v_k^0-\zeta\|_{P}^2+(\chi-1)\|r_k^0\|_{P}^2.
\end{aligned}
\end{equation}
For the first inequality, convexity and smoothness give, with \ensuremath{u=\zeta^{k-1}} and \ensuremath{v=v_k^0},
\begin{equation*}
\varphi(v_w)-\varphi(w)\le\langle\nabla\varphi(u_w),v_w-w\rangle+\tfrac12\|v_w-u_w\|_{Q_s}^2.
\end{equation*}
The second follows by polarization and \ensuremath{\operatorname{diag}(Q_s,0)\preceq\chi P}.
The comparison-set constants
\begin{equation*}
B_{\mathcal C}=B+E+\sqrt{\overline p}\sup_{\zeta\in\mathcal C}\|\zeta-\zeta^*\|_2,\qquad L_{\mathcal C}=\underline p^{-1/2}\sup_{(w,y)\in\mathcal C}\|(K_s^\top y,-K_sw-d_s)\|_2
\end{equation*}
are finite because \ensuremath{\mathcal C} is bounded. With \ensuremath{\Delta_k=\zeta^k-v_k^0}, the final acceptance conditions give
\begin{equation*}
\ell(\zeta^k,\zeta)-\ell(v_k^0,\zeta)=\mathcal F_s(\zeta^k)-\mathcal F_s(v_k^0)+\langle K_s\Delta_{k,w},y\rangle-\langle K_sw+d_s,\Delta_{k,y}\rangle\le(1+L_{\mathcal C})e_k.
\end{equation*}
This uses \eqref{eq:rgpds_final_acceptance}. Also, the distance bounds imply \begin{equation*}
\|v_k^0-\zeta\|_P^2\ge\|\zeta^k-\zeta\|_P^2-2B_{\mathcal C}e_k-e_k^2.
\end{equation*}
Combining these bounds with \eqref{ec:eq:rgpds_gap_step} and setting \ensuremath{\mathcal E_k(\zeta)=\|\zeta^{k-1}-\zeta\|_P^2} yields
\begin{equation*}
2\ell(\zeta^k,\zeta)\le\mathcal E_k(\zeta)-\mathcal E_{k+1}(\zeta)+(\chi-1)_+\|r_k^0\|_{P}^2+2(1+B_{\mathcal C}+L_{\mathcal C})e_k+e_k^2.
\end{equation*}
 Summing over \ensuremath{k=1,\ldots,K} and using convexity and concavity gives
\begin{equation*}
2K\ell(\bar\zeta_{K},\zeta)\le2\sum_{k=1}^{K}\ell(\zeta^k,\zeta)\le2C_{\mathcal C},
\end{equation*}
where one admissible constant is
\begin{equation*}
C_{\mathcal C}=\frac12\Bigl[\sup_{\zeta\in\mathcal C}\|\zeta^0-\zeta\|_{P}^2+(\chi-1)_+C_{\mathrm R}+2(1+B_{\mathcal C}+L_{\mathcal C})E+E_2\Bigr].
\end{equation*}
Taking the supremum over $\mathcal C$ proves \eqref{eq:rgpds_ergodic_gap}. Nonnegativity follows from \ensuremath{\zeta^*\in\mathcal C}, and \ensuremath{C_{\mathcal C}<\infty} is independent of \ensuremath{K}.
\end{proof}

The admissible constant \ensuremath{C_{\mathcal C}} constructed in the proof combines the initial distance, a residual correction, and the effect of summable perturbations. If \ensuremath{e_k=0} and \ensuremath{0<\chi\le1}, the residual and perturbation contributions vanish.

For \(\epsilon>0\), any \(K\ge\max\{1,\lceil C_{\mathcal C}/\epsilon\rceil\}\) guarantees \(\mathcal G_{\mathcal C}(\bar\zeta_K)\le\epsilon\).

\end{document}